\documentclass[11pt,a4paper, reqno]{article}
\usepackage[utf8x]{inputenc}
\usepackage{ucs}
\usepackage{amsmath}
\usepackage{amsfonts}
\usepackage{amsthm}
\usepackage{amssymb}
\usepackage{geometry}
\usepackage{graphicx}
\usepackage{float}
\usepackage{color}
\usepackage{dsfont}
\usepackage{stackrel}
\usepackage[hidelinks]{hyperref}
\usepackage{mathrsfs}
\usepackage{tikz}
\usetikzlibrary{
    positioning,
    fit,
    arrows.meta,
    calc
}
\usepackage{perpage}
\MakePerPage{footnote}

\numberwithin{equation}{section}

\newtheorem{theorem}{Theorem}[section]
\newtheorem{lemma}[theorem]{Lemma}
\newtheorem{proposition}[theorem]{Proposition}
\newtheorem{corollary}[theorem]{Corollary}
\newtheorem{remark}[theorem]{Remark}
\theoremstyle{definition}
\newtheorem{definition}[theorem]{Definition}
\newcommand{\E}{\mathbb{E}}
\newcommand{\R}{\mathbb{R}}
\newcommand{\T}{\mathbb{T}}
\newcommand{\N}{\mathbb{N}}
\newcommand{\ep}{\varepsilon}
\renewcommand{\P}{\mathbb{P}}
\newcommand\dd{\mathrm{d}}
\newcommand\one{\mathds{1}}
\DeclareMathOperator\Vol{Vol}

\definecolor{darkgreen}{RGB}{0,120,70}

\title{Roots of random trigonometric polynomials \\ with heavy-tailed coefficients}
\author{J\"urgen Angst, Paul Mansanarez, Viet-Hung Pham, Guillaume Poly}

\date{}

\begin{document}

\maketitle

\begin{abstract}
    In this article, we consider random trigonometric polynomials with independent and identically distributed coefficients, whose common distribution is in the domain of attraction of a stable law. We establish the universality of both the expectation and the variance of the global nodal volume, as the degree of the polynomial goes to infinity. Our method of proof is efficient, using different normalizations depending on the task,  providing a seemingly effortless transition from local to global properties, and allowing to treat the asymptotics of the mean and the variance in a unified way. In sharp constrast with the case of coefficients admitting moments of high order, the asymptotic behaviours of both the expectation and the variance are universal. Moreover, the variance grows quadratically.
\end{abstract}

\setcounter{tocdepth}{2}
\tableofcontents

\section{Introduction and main results}

\subsection{Universality properties of nodal sets}\label{sec.uni}
Trigonometric polynomials with random coefficients provide a simple, yet rich model for studying nodal sets associated with smooth random functions with oscillatory structure. They offer in particular a concrete setting in which to investigate \emph{universality} phenomena: which geometric properties of nodal domains are shared by broad classes of coefficient distributions, and which retain information about the underlying randomness? 
In high dimensions, random trigonometric polynomials on the torus can serve as prototypes for random eigenfunctions of the Laplacian on compact manifolds. The study of their nodal sets then connects to longstanding conjectures in spectral geometry, including the behavior of nodal volumes and their fluctuations. 
\par
\bigskip
Universality can be studied at two complementary scales. At the \emph{microscopic scale}, one considers roots in domains whose volume shrinks to zero as the degree of the polynomial goes to infinity. One then asks whether the geometric local statistics converge after normalization to limits depending or not on the law of the coefficients: this is the so-called \emph{local universality} question. At the \emph{macroscopic scale}, one studies geometric observables over a fixed domain, such as the number of zeros over a full period in the one dimensional case. Similarly, one then asks if their asymptotics as the degree goes to infinity depends or not on the particular law of the coefficients: this the so-called \emph{global universality} question. These two questions require different information: local convergence of zero sets does not, by itself, determine for example global expectations or fluctuations. 
\par
\bigskip
There is a wealth of literature dealing with one dimensional trigonometric polynomials with random coefficients having a second moment, and thus are in the domain of attraction of the normal law. The global universality of the expected number of zeros is well known in this case, see for example \cite{Dunnage1966,AP2015,Flasche2017,AP2021,ADP2019,ANP2024} and the references therein. Indeed, for independent and identically distributed random coefficients, and even in the presence of strong dependence, the global expected number of zeros on a period then asymptotically grows linearly with the degree, with the famous universal scalar factor $2/\sqrt{3}$. In the case of Gaussian coefficients, the asymptotic behavior of the variance of the number of zeros on a period  was first established in \cite{SS2012} and later recovered by different methods in \cite{ADL2016}. For more general independent and identically distributed random coefficients, under some extra moment assumptions, it was subsequently shown in \cite{BCP2019}, that the variance surprisingly exhibits a non-universal asymptotic behavior. Namely, it also grows asymptotically linearly with the degree, which indicates a phenomenon of concentration, but this time the scalar growth factor is not universal since it depends on the fourth moment of the underlying distribution. This result was later extended in \cite{DNN2022} to a broader class of coefficient distributions, but still in the domain of attraction of the normal law. 
\par
\bigskip
If we now focus on local properties of nodal sets associated with random trigonometric polynomials, the local universality of the expected number of zeros  in shrinking intervals was established by Iksanov, Kabluchko, and Marynych in \cite{IKM2016}, both for finite-variance coefficients and for coefficients in the domain of attraction of a general stable law. As already noticed, such local convergence does not by itself imply convergence of the expected global number of zeros nor its variance. Passing from local to global requires some kind of uniform control of nodal moments, which is particularly challenging without assuming moments of the random coefficients of the polynomial\footnote{Flasche~\cite{Flasche2017} notes that an extension of the asymptotic to stable domains of
attraction was announced by Jamrom in 1972, without proof.}. 
To the best of our knowledge, no global asymptotic result is currently known for the expectation and the variance of the number of zeros (or nodal volume in higher dimension) of random trigonometric polynomial whose coefficients belong to the domain of attraction of a stable, non-Gaussian, distribution.\footnote{Some partial results hold for the expectation, in the case of other random polynomial models (see e.g. \cite{LS1968,IZ1997}).}
\par
\bigskip
The present work establishes both the local and global universality of the asymptotics of the nodal volume associated with random trigonometric polynomials whose coefficients belong to the domain of attraction of a stable law.
After suitable normalization, we exhibit indeed a universal local limit for our  random field and show that the expectation of the global nodal volume asymptotically grows linearly with the degree, with an universal scalar growth rate only depending of the index of the stable law. Similarly, in the non-Gaussian stable case, we show that the variance of the global nodal volume asymptotically grows quadratically with the degree, again with a scalar growth rate only depending of the index of the stable law. This contrasts of course drastically with the linear asymptotics mentioned above (under moment assumptions) where a cancellation occurs, and where the scalar growth rate is not universal.

\if{Random trigonometric polynomials provide a rich, yet simple model for studying nodal sets of random functions with oscillatory structure. These nodal sets arise naturally in harmonic analysis, probability theory and mathematical physics, and offer a concrete setting in which to investigate \emph{universality} phenomena: which geometric properties are shared by broad classes of coefficient distributions, and which retain information about the underlying randomness? 

In higher dimensions, random trigonometric polynomials on the torus serve as prototypes for random eigenfunctions of the Laplacian on compact manifolds. The study of their nodal sets connects to longstanding conjectures in spectral geometry, including the behavior of nodal volumes and their fluctuations. Recent advances have revealed deep links between these problems and tools from Gaussian fields, Wiener chaos, and geometric measure theory.

Universality can be studied at two complementary scales. At the \emph{microscopic scale}, one considers zeros in domains whose volume shrinks to zero and asks whether their local statistics converge to a common limit: this is the local universality. At the \emph{macroscopic scale}, one studies geometric quantities over a fixed domain, such as the number of zeros over a full period in the one dimensional case: this the global universality. These two questions require different information: local convergence of zero sets does not, by itself, determine global expectations or fluctuations.

The present work establishes global asymptotics for \textcolor{red}{both the expectation and the variance} of the nodal volume throughout
stable domains of attraction, including the normal domain. For non-Gaussian stable indices, we further show that the mean grows linearly with the degree while the variance grows quadratically, which contrasts with the asymptotic obtained in the Gaussian case.

In dimension one, consider
\begin{align*}
    f_n(t) = \sum_{k=1}^n a_k \cos(kt) +b_k\sin(kt)\, , \quad t \in [0,2\pi) \, ,
\end{align*}
where the coefficients $a_k,b_k$ are identically distributed and independent.
Classical work dating back to Dunnage~\cite{Dunnage1966} established the
asymptotic of the mean of the number of zeroes $\mathcal{N}(f_n,[0,2\pi))$ of $f_n$ over $[0,2\pi)$ when the coefficients are standard Gaussian, namely they prove
\begin{align*}
    \E[\mathcal{N}(f_n,[0,2\pi))]\sim \frac{2}{\sqrt{3}}\,n \, ,\qquad \text{ as } n \rightarrow +\infty \, .
\end{align*}
The result was progressively extended beyond the Gaussian setting. The first and fourth authors established in \cite{AP2015} this asymptotic for i.i.d.\ centered coefficients with unit variance, a finite fifth moment and satisfying a weak Cram\'er condition, covering both continuous and certain discrete distributions. Then, Flasche~\cite{Flasche2017} subsequently established the same asymptotic under the sole assumptions that the coefficients are independent, identically distributed, centered and have finite, nonzero variance. Further developments include almost sure asymptotics for the normalized zero count~\cite{AP2021}, as well as extensions to suitable classes of Gaussian and non-Gaussian dependent coefficients~\cite{ADP2019,ANP2024}.

Regarding the asymptotic behavior of the variance of the number of zeros, in the Gaussian setting, the asymptotic variance of the number of zeros was first established in \cite{SS2012} and later recovered by different methods in \cite{ADL2016}. This asymptotic behavior was originally predicted on heuristic grounds from a physics perspective in \cite{BBL1996}, and was later used by \cite{GW2011} in the proof of a central limit theorem. More generally, it was shown in \cite{BCP2019}, under suitable moment assumptions on the coefficients, that the variance exhibits a non-universal asymptotic behavior. This result was subsequently extended in \cite{DNN2022} to a broader class of coefficient distributions. Specifically, one has 
\begin{align*}
    \operatorname{Var}\bigl(\mathcal{N}(f_n,[0,2\pi))\bigr) \sim \left( c_G+\frac{2}{15}\bigl(\mathbb E[a_1^4]-3\bigr) \right)n \, , \qquad \text{ as } n\to +\infty\,.
\end{align*}
where $c_G$ denotes the asymptotic variance constant when the coefficients are standard Gaussian.

The global universality results recalled above provide answers under a finite variance assumption, or more in the variance case. The present work investigates what happens when the coefficients need not have a second moment. In that case stable domains of attraction provide a natural setting for understanding the influence of heavy tails on these geometric properties.  For symmetric coefficients, we assume that there is a sequence
$\beta_N>0$ such that
\begin{align*}
    \frac{a_1+\cdots+a_N}{\beta_N} \xrightarrow[N\to\infty]{\mathrm{law}}S_\alpha\,, \qquad \mathbb{E}[e^{itS_\alpha}]=e^{-|t|^\alpha}\,, \qquad 0<\alpha\leq 2 \,.
\end{align*}
The normalization can be chosen as $\beta_N=N^{1/\alpha}L(N)$, with
$L$ slowly varying. This includes two distinct situations with potentially
infinite variance: the normal domain of attraction at $\alpha=2$, and
non-Gaussian stable domains for $0<\alpha<2$. For a random variable in the domain of attraction of a stable non-Gaussian distribution with index $\alpha\in(0,2)$, the coefficients have infinite variance, and the local limits are stable rather than Gaussian (see e.g. \cite{NV2022} for a comprehensive treatment of the case with moment assumptions).

In the stable setting, local universality was established by Iksanov, Kabluchko, and Marynych \cite{IKM2016}, both for finite-variance coefficients and for coefficients in the domain of attraction of a stable law. Such local convergence does not by itself imply convergence of the expected number of zeros or of the expected nodal volume. Passing to global expectations requires uniform control of nodal moments without assuming finite second moments of the coefficients\footnote{Flasche~\cite{Flasche2017} notes that an extension of the asymptotic to stable domains of
attraction was announced by Jamrom in 1972, without proof.}. 

To the best of our knowledge, no global asymptotic result is currently known for the expectation and the variance when $\alpha<2$. Some partial results hold for the expectation, in the case of other random polynomial models (see e.g. \cite{LS1968,IZ1997}).

}\fi

\subsection{Main results}\label{sec.main}

Let us define the sets of indices $\Lambda:=\mathbb N_{\geq 1}^d$ and $\Lambda_n^d:=\{ k=(k_1,\ldots, k_d), \; 1\leq k_i \leq n, \; 1\leq i \leq d\}$. We consider collections of i.i.d. symmetric random variables $(a_k)_{k \in \Lambda}$ and $(b_k)_{k \in \Lambda}$ in the domain of attraction of stable law of index $\alpha \in (0,2]$ (see Section \ref{sec.stable} below for a precise definition), and such that $\P(a_k=0)=0$. For $t \in \mathbb{T}^d := [0,2\pi)^d$, we set 
\begin{align}\label{eq:def-pol-trigo}
    f_n(t):=\frac{1}{\beta_{n^d}}\sum_{k \in \Lambda_n^d}a_k \cos\left(k \cdot t \right) + b_k \sin\left(k \cdot t \right) \, ,
\end{align}
where the diverging normalizing constant $\beta_{n^d}$ depends on the distribution of the $a_{k}$ and will be specified later (see Section \ref{sec.stable} and the very beginning of Section \ref{sec.clt}). This defines the $d-$dimensional model of random trigonometric polynomials we will work with in all the sequel; see \cite{Kahane1960a,Kahane1960b,ORW2008,APP2018} for earlier works in the multivariate setting. Note that one could also replace the index set $\Lambda_n^d$ in
\eqref{eq:def-pol-trigo} by the Euclidean ball $\bigl\{ k \in \mathbb{Z}^d : k_1^2+\cdots+k_d^2 \leq n^2 \bigr\}$, so that adapting the normalizing constant $\beta_{n^d}$, analogous results would hold for this choice. We will denote by $\mathcal{H}^{d-1}$ the standard $(d-1)-$dimensional Hausdorff measure. The random observable we will focus on is the so-called global nodal volume associated with our random field, namely the Hausdorff measure of the set of zeros of $f_n$ on $\T^d$
\begin{align*}
    \mathcal{H}^{d-1}(\{t\in\T^d:f_n(t)=0\}), \;\; \textrm{sometimes just denoted by} \;\;\mathcal{H}^{d-1}(\{f_n=0\}).
\end{align*}
In dimension $d=1$, this is of course simply the number of distinct zeros of $f_n$ on a period. Of course, the nodal and its volume do not depend of the normalization of the field.

Our first main result describes the asymptotics as the degree goes to infinity of the expectation of the global nodal volume of $f_n$ on $\T^d$.
\begin{theorem}\label{thm:main_nodal}
There exists a universal constant $c_d(\alpha)$, i.e. which does not depend on the particular law of the entries, only on their domain of attraction, such that 
\begin{align}\label{eq:asymptotic.nodal}
\lim_{n \to +\infty} \frac{\mathbb{E}\left[ \mathcal{H}^{d-1} \left(\{ t \in \mathbb T^d, \; f_n(t) =0\}\right) \right]}{n} = c_d(\alpha) \, .
\end{align}
More precisely, one has
\begin{align*}
    c_d(\alpha) = \frac{(2\pi)^{d}\,\Gamma \left ( \frac{d+1}{2} \right )}{\alpha \, \pi^{\frac{d+3}{2}}} \int_{\mathbb{S}^{d-1}} \int_{0}^{+\infty} \log \left ( \int_{[0,1]^d} \left (1+\frac{(\omega \cdot v)^2}{s^2} \right )^{\frac{\alpha}{2}} \, \dd v \right ) \, \dd s \, \dd \omega \, ,
\end{align*}
where $\dd \omega$ denotes the integration with respect to the restriction of the $(d-1)-$dimensional Hausdorff measure $\mathcal{H}^{d-1}$ to $\mathbb{S}^{d-1}$. Furthermore, the function $\alpha \longmapsto c_d(\alpha)$ is continuous and strictly increasing.
\end{theorem}

\begin{remark}[Global universality]
In accordance with the nomenclature outlined above in Section \ref{sec.uni}, this first statement asserts the global universality of the expected nodal volume: the latter grows asymptotically linearly with the degree, with a scalar growth factor which does not depend on the particular law of the random coefficients, only their stability index.
\end{remark}

\begin{remark}[Estimation of the stability parameter $\alpha$]
The continuity and strict monotonicity of $\alpha \longmapsto c_d(\alpha)$ suggest a possible interesting statistical application: estimating the parameter $\alpha$ from nodal geometry. Given independent realizations of the field for large degree $n$, a Monte-Carlo average of the normalized nodal volumes would indeed lead to a consistent estimator of $c_d(\alpha)$ and thus by inversion to an estimator of the index of stability $\alpha$.
\end{remark}

\begin{figure}[H] 
\centering 
\includegraphics[width=0.7\textwidth]{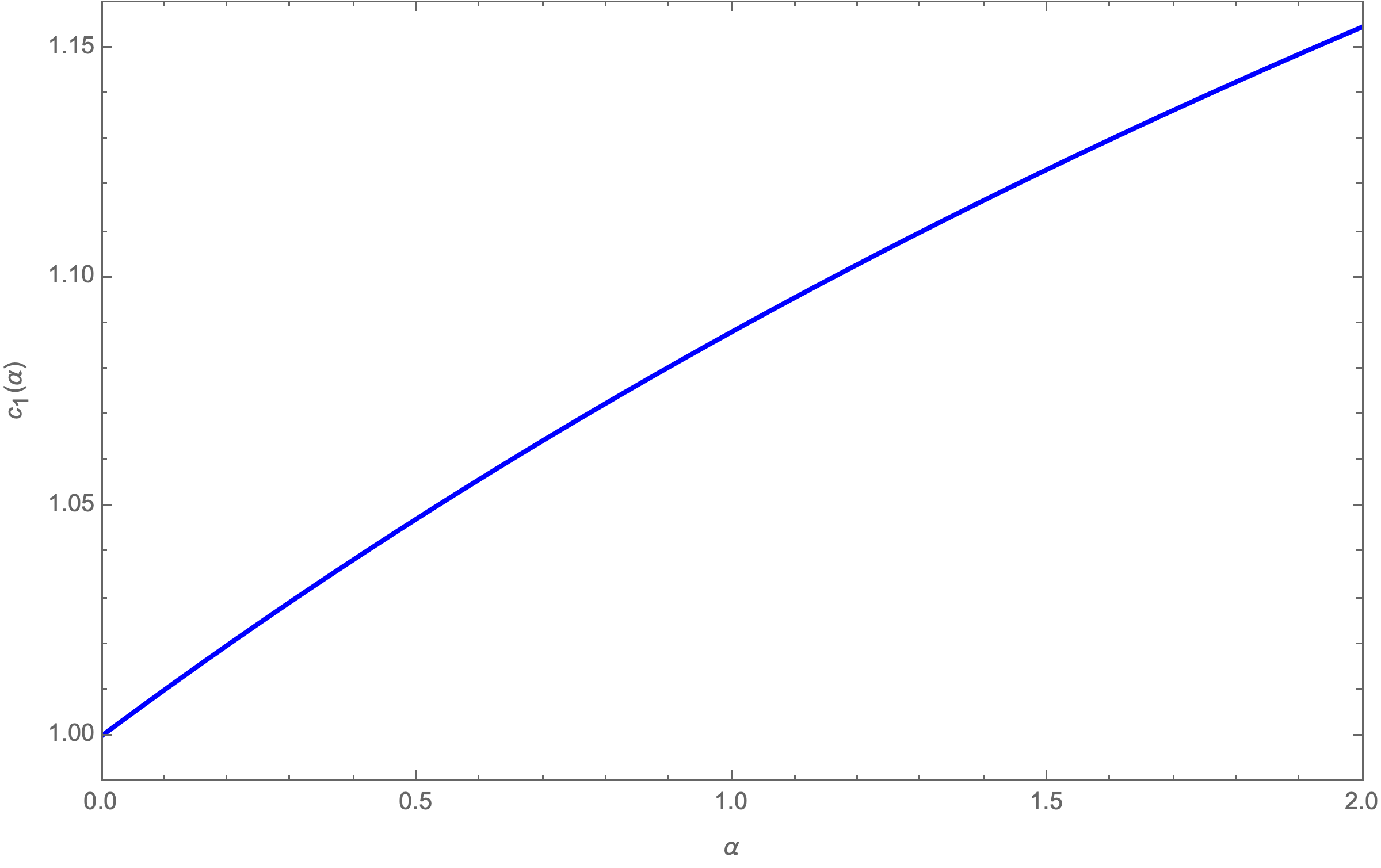} 
\caption{Graphic representation of $c_1$ using Mathematica} 
\label{fig:c_1} 
\end{figure}

\begin{remark}[Conjecture about the concavity of $c_d$]
The above Figure \ref{fig:c_1} could lead to think that the function $\alpha \longmapsto c_d(\alpha)$ is concave. We did not attempt to prove that fact. Note also that in the limit case $\alpha =2$, the function $c_1(\alpha)$ indeed tend towards the celebrated universal constant $2/\sqrt{3} \approx 1,1547$. 
\end{remark}

Our second main result deals with the second order asymptotics, namely the variance of the same global nodal volume, in the case of $\alpha \in (0,2)$.
\begin{theorem}\label{thm:variance-alpha}
    With the same assumptions as in Theorem \ref{thm:main_nodal}, for every $\alpha \in (0,2)$, and as $n$ goes to infinity, one has
    \begin{align}\label{conv-var-alpha}
        \frac{\operatorname{Var} \bigl ( \mathcal{H}^{d-1}(\{ t \in \T^d, \; f_n(t)=0 \}) \bigr ) }{n^2} \xrightarrow[n\to +\infty]{} \mathcal{V}_d(\alpha) \, ,
    \end{align}
    where $\mathcal{V}_d(\alpha)>0$ is a constant only depending on $d$ and $\alpha$.
\end{theorem}

\begin{remark}[Global universality again]
The stable (non-Gaussian) case where $0<\alpha<2$ thus differs from the stable Gaussian case $\alpha=2$ (+ extra moments) in two major ways: first, the variance grows quadratically here and no more linearly; second, the limit growth rate is here universal, it only depends on the particular law of the entries through the stability index. These differences are in fact the consequence of a decorrelation phenomenon which occurs in the Gaussian stable case, but not for indices $\alpha<2$.
\end{remark}

\begin{figure}[H] 
\centering 
\includegraphics[width=0.7\textwidth]{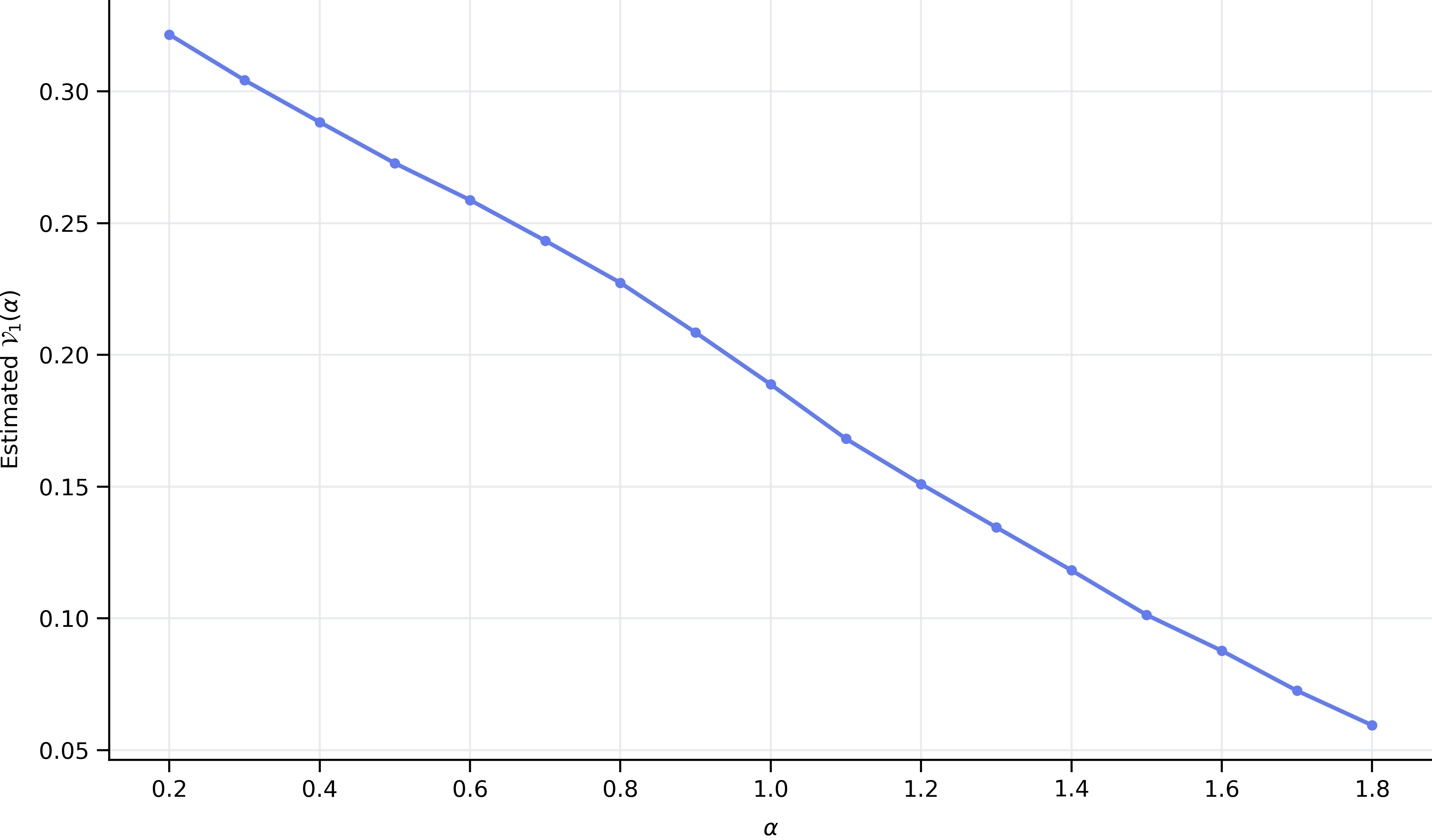} 
\caption{Numerical estimates of $\mathcal V_1(\alpha)$ for $0.2\leq \alpha \leq 1.8$} 
\label{fig1:variance} 
\end{figure}

\begin{remark}
The limit variance $\mathcal{V}_d(\alpha)$ is not as explicit as the limit expectation given in Theorem \ref{thm:main_nodal}. It can be expressed as the covariance of a scaling limit field, see Section \ref{sec.var} for details. We conjecture also that the function $\alpha\mapsto\mathcal{V}_d(\alpha)$ is decreasing, although we do not pursue a proof here. The numerical estimates obtained using Python and displayed in Figure~\ref{fig1:variance} support this conjecture for $d=1$.
\end{remark}

\begin{remark}
   Note that the convergence \eqref{conv-var-alpha} still holds in the case $\alpha =2$. However, one can show\footnote{See Remark \ref{vdzero}.} that $\mathcal{V}_d(2) = 0$, so that our argument only yields
   \begin{align*} 
   \operatorname{Var} \bigl (  \mathcal{H}^{d-1}(\lbrace t \in \T^d,\, f_n(t)=0  \rbrace) \bigr ) = o(n^2)\, , \qquad \text{ as } n \to +\infty \, . 
   \end{align*}
   Recall that in the Gaussian stable case $\alpha =2$, and for variables with enough finite moments, we know that the variance grows linearly, see \cite{BCP2019,DNN2022}. Therefore, a finer analysis is required to derive that asymptotic growth rate of the variance in the case where the underlying variables are in the domain of attraction of the gaussian but do not have moments of order greater that two.  Numerical investigations suggest that, this growth rate could interpolate between the linear and quadratic regimes, depending on the behaviour of the survival function of $a_1$.
\end{remark}

\begin{remark}
    When $\alpha=2$, the renormalised nodal volume converges almost surely to a constant under suitable moment assumptions (see \cite{AP2021}). By contrast, when $\alpha<2$, such convergence cannot hold in view of Proposition \ref{prop:conv-distrib-nodal}, which establishes convergence in distribution to a nondegenerate random variable.
\end{remark}

\subsection{Overview and novelty of the strategy of proof}

The global strategy behind our two main Theorems \ref{thm:main_nodal} and \ref{thm:variance-alpha} is a local to global approach, reminiscent of the strategy developed in  \cite{AP2021,Gass2023} and inspired by the celebrated almost sure Central Limit Theorem by Salem and Zygmund in \cite{SZ1954}. An additional and crucial ingredient here is the use of different normalizations during successive steps of the proof, allowing us to deal with uniform integrability estimates, even though the random coefficients of the polynomials may not integrable.

Our approach combines new stable local limits theorems and similar integral representation formulae for both the expectation and the variance of the nodal volume, allowing us to treat in a similar way the asymptotics of the expectation and the variance, whereas the latter is generally much more difficult to study

\medskip

The proof of Theorem \ref{thm:main_nodal} is divided into several steps. The schematic overview provided by Figure \ref{fig0:overview} below summarizes its structure. The starting point is the following identity
\begin{align}\label{eq:overview-formula}
    \frac{\mathcal{H}^{d-1}(\lbrace f_n =0 \rbrace )}{n} = \E_X [ \mathcal{H}^{d-1}(\lbrace g_n =0 \rbrace )] \, ,
\end{align}
relating the nodal volume of $f_n$ to the expected nodal volume, under $\P_X$, of the localized process 
\[
g_n(t) := f_n(X+\tfrac{t}{n}), \;\; \textrm{where $X$ is uniformly distributed on $\T^d$}.
\]
Taking expectations with respect to $\P$ on both sides of \eqref{eq:overview-formula}, it remains to establish the convergence of the right-hand side as $n$ tends to infinity. In Section \ref{sec.clt}, we first prove finite-dimensional convergence of the process $(g_n(t))_{t\in \T^d}$, under $\P\otimes \P_X$, to a non-degenerate process $g_{\infty, \, \alpha}$ on $\T^d$.

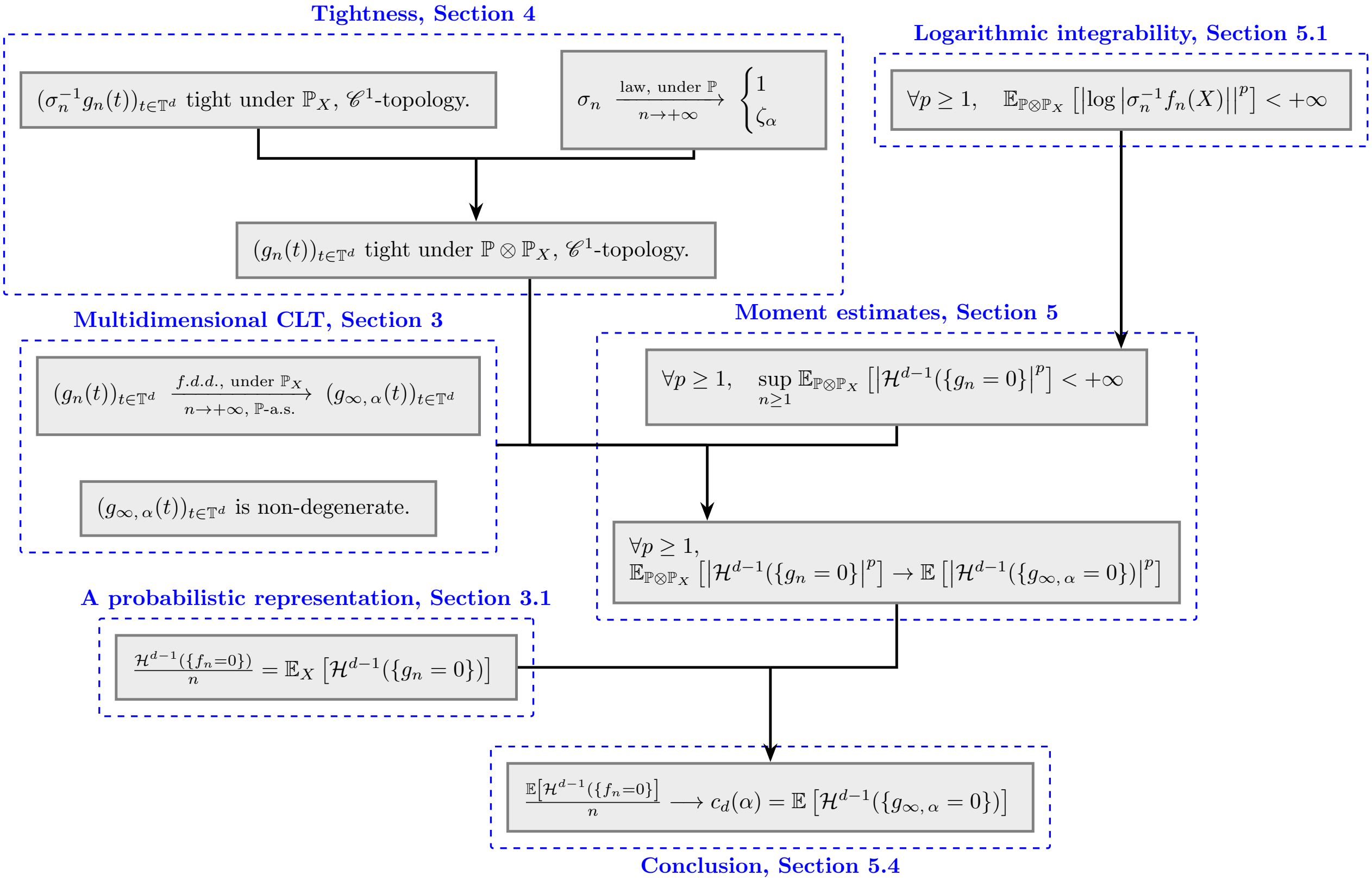
\begin{figure}[ht]
\centering
\resizebox{1.051\textwidth}{!}{
\begin{tikzpicture}[
    >=Stealth,
    every node/.style={font=\small},
    result/.style={
        draw = gray,
        rectangle,
        fill=gray!15,
        align=center,
        inner sep=7pt,
        very thick
    },
    sectionbox/.style={
        draw=blue,
        dashed,
        thick,
        inner sep=7pt,
        rounded corners=1pt
    },
    implication/.style={
        ->,
        thick
    }
]

\node[result] (tightsigma)
{
$(\sigma_n^{-1} g_n(t))_{t\in \T^d}$ tight under $\P_X$, $\mathscr{C}^1$-topology.
};

\node[result, right = 1 cm of tightsigma] (convsigma)
{
$\sigma_n \; \xrightarrow[n\rightarrow+\infty]{\text{law}, \text{ under } \P} \; \begin{cases}
    1  \\
    \zeta_\alpha
\end{cases}$
};

\coordinate (jointight) at ($(tightsigma.south)!0.5!(convsigma.south)-(0,0.3)$);

\node[result, below = 1cm of jointight] (tight)
{
$(g_n(t))_{t\in \T^d}$ tight under $\P\otimes \P_X$, $\mathscr{C}^1$-topology.
};

\node[result, below = 3.6cm of tightsigma] (CLT)
{
$(g_n(t))_{t\in\T^d} \;\xrightarrow[n\rightarrow+\infty, \; \P \text{-a.s.}]{f.d.d., \text{ under }\P_X} \;(g_{\infty,\,\alpha}(t))_{t\in\T^d}$
};

\node[result,below = 0.7cm of CLT] (NDG)
{
$(g_{\infty,\,\alpha}(t))_{t\in\T^d}$ is non-degenerate.
};

\node[sectionbox,
fit=(CLT)(NDG),
label={[blue]above:
{\bf Multidimensional CLT, Section \ref{sec.clt}}}
] (secclt) {};

\draw[very thick] (tightsigma.south) |- (jointight);
\draw[very thick] (convsigma.south) |- (jointight);
\draw[->,very thick] (jointight) -- (tight.north);

\node[sectionbox,
fit = (tightsigma)(convsigma)(tight) ,
label={[blue]above:
{\bf Tightness, Section \ref{sec.tightness}}}
] {};

\node[result, right = 1 cm of convsigma] (logmoment)
{
$\forall p \geq 1, \quad \E_{\P\otimes\P_X} \left[ \left | \log \left |\sigma_n^{-1}f_n(X) \right | \right |^p \right ] < +\infty$
};

\node[sectionbox,
fit = (logmoment),
label={[blue]above:
{\bf Logarithmic integrability, Section \ref{sec.logint}}}
] {};

\node (aux) at ($(convsigma.east)!0.9!(logmoment.west)+(0.2,0)$) {};

\node[result, below = 3.8 cm of aux] (moment)
{
$\forall p \geq 1, \quad \underset{n\geq 1}{\sup}\; \E_{\P\otimes\P_X} \left[ \left | \mathcal{H}^{d-1}(\lbrace g_n=0\rbrace \right |^p \right ] < +\infty$
};

\node[result, below = 1.5cm of moment, align = left] (uniform)
{
$\forall p \geq 1,$ \\
$\E_{\P\otimes\P_X} \left[ \left | \mathcal{H}^{d-1}(\lbrace g_n=0\rbrace \right |^p \right ] \rightarrow \E \left[ \left | \mathcal{H}^{d-1}(\{ g_{\infty,\,\alpha}=0\}) \right |^p \right ]$
};

\node[sectionbox,
fit = (moment)(uniform) ,
label={[blue]above:
{\bf Moment estimates, Section \ref{sec.moment}}}
] {};

\coordinate (joinmoment) at ($(moment.south)+(-3,-0.3)$);

\draw[very thick] ($(secclt.east)$) |- (joinmoment);
\draw[very thick] (moment.south) |- (joinmoment);
\draw[very thick] ($(tight.south)+(0.85,0)$) |- (joinmoment);
\draw[->,very thick] (joinmoment) -- ($(joinmoment)+(0,-1.2)$);

\draw[->, very thick] (logmoment.south)--($(logmoment.south)+(0,-3.4544445)$);

\coordinate (joinconclu) at ($(uniform.south)+(-2,-1)$);

\node[result, left = 4cm of joinconclu] (formula)
{
$\frac{\mathcal{H}^{d-1}(\lbrace f_n=0 \rbrace)}{n} = \E_X \left [ \mathcal{H}^{d-1}(\lbrace g_n=0 \rbrace) \right ]$
};

\node[sectionbox,
fit=(formula),
label={[blue]above:
{\bf A probabilistic representation, Section \ref{sec.formula}}}
]  {};

\node[result, below = 1.5cm of joinconclu] (conclu)
{
$\frac{\E\left[ \mathcal{H}^{d-1}(\lbrace f_n=0\rbrace  \right ]}{n} \longrightarrow c_d(\alpha) = \E\left[  \mathcal{H}^{d-1}(\lbrace g_{\infty,\,\alpha}=0\rbrace) \right ]$
};

\node[sectionbox,
fit = (conclu) ,
label={[blue]below:
{\bf Conclusion, Section \ref{sec.conclusion}}}
] (secconclu) {};

\draw[very thick] (formula.east) |- (joinconclu);
\draw[very thick] (uniform.south) |- (joinconclu);
\draw[->, very thick] (joinconclu) -- (conclu.north);

\end{tikzpicture}
}
\caption{Plan of the proof of Theorem \ref{thm:main_nodal}}
\label{fig0:overview}
\end{figure}

Passing from this local finite dimensional convergence to convergence of the expected nodal volumes requires two further ingredients:
\begin{itemize}
    \item convergence in distribution of the nodal volume of $g_n$ under $\P \otimes \P_X$;
    \item uniform integrability of the nodal volume of $g_n$ under $\P \otimes \P_X$.
\end{itemize}
For the first point, we establish tightness of the sequence $(g_n)_{n\geq 1}$ in the $\mathscr{C}^1$-topology. This upgrades the finite-dimensional convergence to functional convergence in a topology in which continuity of the nodal volume at the non-degenerate limiting field can be applied. For the second point, we derive uniform moment bounds for the nodal volume of $g_n$ by adaptating the estimates of \cite[Theorem 2.1]{NNS2013} to our multidimensional trigonometric setting. These two steps are carried out in Sections \ref{sec.tightness} and \ref{sec.moment}, respectively. The details of the adaptation of the proof of \cite[Theorem 2.1]{NNS2013} to our context are provided in Appendix \ref{s:nns_proof}.

\medskip

A key new ingredient needed here in the stable case for both the tightness argument and the moment estimates is the normalisation of $g_n$ by its exact standard deviation $\sigma_n$ with respect to $\P_X$. Although the random coefficients of the polynomial need not have finite variance, this quantity is finite for every realisation and strictly positive by our assumption on the coefficients. This alternative normalization preserves the nodal set, while orthogonality yields uniform Sobolev estimates that provide the required bounds for tightness. To control the moments of the local nodal volume, we combine these estimates with logarithmic moment bounds obtained from our adaptation of \cite[Theorem 2.1]{NNS2013}. This allows us to control arbitrarily high moments of the local nodal volume without imposing corresponding moment assumptions on the coefficients.

\medskip

For the proof of Theorem \ref{thm:variance-alpha} dealing with the second order asymptotics, we start by the similar approach using an analogue integral representation of the variance
\begin{align}\label{eq:overview-var}
    \frac{\operatorname{Var} \bigl ( \mathcal{H}^{d-1}(\{  f_n=0 \}) \bigr ) }{n^2} = \E_{X,Y} \left [ \operatorname{Cov}\bigl (\mathcal{H}^{d-1}(\{  g_{n,X}=0 \}),\mathcal{H}^{d-1}(\{  g_{n,Y}=0 \}) \bigr ) \right ]\,,
\end{align}
obtained using the latter \eqref{eq:overview-formula}, where $g_{n,X}(t) := f_n(X+\tfrac{t}{n})$ and $g_{n,Y}(t) := f_n(Y+\tfrac{t}{n})$, with $X,Y$ are i.i.d., uniformly distributed on $\T^d$. Then, the goal is the same: we prove the convergence of the right-hand side of \eqref{eq:overview-var} towards a limit $\mathcal{V}_d(\alpha)$. Finally, we prove that $\mathcal{V}_d(\alpha)$ is strictly positive when $\alpha \in (0,2)$. 

\medskip

To prove the convergence, we prove a functional limit theorem for the couple $(g_{n,X}, g_{n,Y})$ towards a nondegenerate limit process $(g_{\alpha,1}^\infty, g_{\alpha,2}^\infty)$, under $\P \otimes \P_{X,Y}$. Using the moment bounds established in Section~\ref{sec.moment}, we show that the variance of the nodal volume of $f_n$, normalized by $n^2$, converges to a constant $\mathcal{V}_d(\alpha)$, given as the covariance between the nodal volumes of the limiting fields $g_{\alpha,1}^\infty$ and $g_{\alpha,2}^\infty$.

\medskip

To prove the positivity of $\mathcal{V}_d(\alpha)$, we first use a LePage series representation for $\alpha$-stable processes to express it as the variance of a conditional expectation of the nodal volume of $g_{\alpha,1}^\infty$. We then express this conditional expectation as a functional of an underlying Poisson point process. Mecke's formula, combined with a limiting argument, shows that this functional is not almost surely constant, thereby establishing the positivity of $\mathcal{V}_d(\alpha)$.

\newpage
\section{Stable distributions and their domains of attraction}\label{sec.stable}

In this section, we recall some of the material on stable distributions and their domains of attraction that we will use in the rest of the article. We give some proofs for sake of clarity. For more details, we refer to the monographs \cite{GK1954,IL1971,ST1994} as well as \cite{BGT1987} for materials on slowly varying functions and such. To start off informally, stable distributions arise naturally as the possible non-degenerate limits of properly centered and normalized sums of independent and identically distributed
random variables. Let $(X_i)_{i\geq1}$ be i.i.d. real-valued random variables and
set $S_n=X_1+\cdots+X_n$.
A classical result, sometimes referred to as the generalized Central Limit Theorem,
states that if there exist constants $A_n>0$ and $B_n\in\mathbb R$ such that
\[
 \frac{S_n-B_n}{A_n} \xrightarrow[n\to+\infty]{\mathrm{law}} Z\, ,
\]
where $Z$ is non-degenerate, then the law of $Z$ is stable. Conversely, every
stable law can arise as such a limit, see \cite{GK1954,ST1994} for more details.
%\footnote{Note that such a sequence $(a_n)_{n\geq 1}$ verifies $\underset{n \to +\infty}{\lim} a_n = +\infty$ (see, e.g., \cite[Section 8.2]{BGT1987})}. 
More formally, given an index parameter $\alpha \in (0,2]$, a scale parameter $\sigma>0$, skewness parameter $\beta\in[-1,1]$, and a location parameter $\mu\in\mathbb R$, a real random variable $S$ is said to follow an $\alpha-$stable distribution, denoted $S \sim S_\alpha(\sigma,\beta,\mu)$, if its characteristic function $\varphi_S(t) = \E[e^{itS}]$ is given by
\[
\varphi_S(t) = \begin{cases}
\exp \left\{i\mu t-\sigma^\alpha|t|^\alpha\left(1-i \beta \operatorname{sgn}(t) \tan \left(\frac{\pi \alpha}{2}\right)\right) \right\} & \text { if } \alpha \neq 1 \, ; \\ \exp \left\{i\mu t-\sigma|t|\left(1+i \beta \frac{2}{\pi} \operatorname{sgn}(t) \log |t|\right) \right\} & \text { if } \alpha=1 \, .\end{cases}
\]
In particular, $S_\alpha(1,0,0)$ is the symmetric $\alpha$-stable law with the simple characteristic function  $\varphi_S(t) = e^{-|t|^\alpha}$.
A random variable $X$ is then said to belong to the domain of attraction of a stable distribution $S_\alpha$, if there exists two sequences $(B_n)_{n\geq 1}$ and $(B_n)_{n\geq 1}$ such that $B_n>0$ and
\begin{align}\label{eq:domain-stable}
\frac{X_1+\cdots+X_n-B_n}{A_n} \xrightarrow[n \rightarrow+\infty]{\mathrm{law}} S_\alpha\, ,
\end{align}
where $X_i$ are independent copies of $X$. There are alternative descriptions of domains of attraction of  stable laws. The following one can be found in \cite{Mijnheer1975,ST1994}; see also \cite{GdH2000}. It also follows from \cite[Theorem~2.6.1]{IL1971}. First recall the definition of a \emph{slowly varying} function. 
\begin{definition} 
A positive function $L$, defined on a neighborhood of infinity, is said to be \emph{slowly varying at infinity} if, for every $x>0$, 
\begin{align*} 
    \lim_{t \to +\infty} \frac{L(tx)}{L(t)} = 1\, . 
\end{align*} 
\end{definition} 
\noindent For more materials on slowly varying functions, we refer to the classical reference \cite{BGT1987}. The alternative characterization of domain of attraction then reads as follows.
\begin{theorem}\label{thm:domain_stable}
Let $X$ be a nondegenerate random variable with cdf $F_X$ and let $\alpha \in (0,2]$. Then $X$ belongs to the domain of attraction of $S_\alpha(1,\beta,0)$ if and only if either $\alpha = 2$ and the function
\begin{align*}
    x \longmapsto \E [ X^2 \one_{ \{ |X|\leq x \}} ]
\end{align*}
is slowly varying at infinity, or $\alpha < 2$ and the two following assertions hold:
\begin{enumerate}
\item The function $x\mapsto x^\alpha(F_X(-x)+1-F_X(x) )$ is slowly varying at infinity;
\item $\frac{F_X(-x)}{ F_X(-x)+1-F_X(x)} \; \xrightarrow[x\to+\infty]{}\; \frac{1-\beta}{2} \,$.
\end{enumerate}
\end{theorem}
\noindent As stated in Theorem \ref{thm:domain_stable}, the analysis naturally splits into two cases, according to whether $\alpha=2$ or $\alpha\in(0,2)$. The next results provide, respectively, an asymptotic expansion near the origin of the characteristic function of a random variable in the domain of attraction of a stable law, and a property of the square of such a random variable. Although these results are classical, we include proofs in Appendix \ref{proofs-sec.stable} for the sake of completeness. We begin with the case $\alpha\in(0,2)$.
    \begin{lemma}\label{lemma:funct_charac_stable}
        Let $\varphi$ be the characteristic function of a symmetric random variable $X$ in the domain of attraction of $S_\alpha(1,\beta,0)$, with $0 < \alpha < 2$. Then one has
        \begin{align*}
           1- \varphi(t) =  \ell_\alpha |t|^\alpha L\left (\frac{1}{|t|} \right ) + o \left ( |t|^\alpha L\left (\frac{1}{|t|} \right ) \right )\,, \quad  \text{ as } t\rightarrow 0 \, ,
        \end{align*}
        where 
        \begin{align*}
            \ell_\alpha := \frac{\pi}{2\Gamma(\alpha) \sin (\tfrac{\pi \alpha}{2})}= \begin{cases}
                \Gamma(1-\alpha) \cos (\tfrac{\pi \alpha}{2}) & \text{ if  } \quad  0 < \alpha < 1 \, ;\\ 
                \frac{\pi}{2} & \text{ if  } \quad \alpha = 1\, ; \\ 
                \frac{\Gamma(2-\alpha)}{\alpha-1} \left | \cos ( \tfrac{\pi \alpha}{2} ) \right | & \text{ if  } \quad  1 < \alpha < 2\,.
            \end{cases}
        \end{align*}
        and $L(x) := x^\alpha \, \bigl ( 1-\P(X\leq x)+\P(X\leq -x) \bigr )$ is a slowly varying function.
    \end{lemma}
\noindent Consequently, the sequence $\left(A_n\right)_{n \geq 1}$ satisfies
\[
\lim _{n \rightarrow+\infty} \frac{n L\left(A_n\right)}{A_n^\alpha}= \ell_\alpha^{-1}\,,
\]
and the sequence $\left(B_n\right)_{n \geq 1}$ can be chosen as follow:
\[
B_n= \begin{cases}0 & \text { if } 0<\alpha<1 \, ;\\
n A_n \int_{-\infty}^{+\infty} \sin \left(x / A_n\right) \mathrm{d} F_X(x) & \text { if } \alpha=1 \, ;\\ 
n \int_{-\infty}^{+\infty} x \mathrm{~d} F_X(x) & \text { if } 1<\alpha<2 \,.\end{cases}
\]
The following result -- and its counterpart for $\alpha=2$ -- plays a key role in our analysis.
\begin{proposition}\label{prop:domain-stable-square}
Let $\alpha \in (0,2)$ and let $X$ be a symmetric random variable in the domain of attraction of $S_\alpha(1,0,0)$. Then $X^2$ is in the domain of attraction of $S_{\tfrac{\alpha}{2}}(1,1,0)$.
\end{proposition}

\noindent In the case $\alpha=2$, we obtain the following analogue of Lemma \ref{lemma:funct_charac_stable}.
\begin{lemma}\label{lemma:funct_charac_normal}
Let $\varphi$ be the characteristic function of a symmetric random variable $X$ in the domain of attraction of $S_2(1,0,0)$. Then
\begin{align*}
    1-\varphi(t) = \frac{t^2}{2}L \left ( \frac{1}{|t|} \right ) + o \left ( t^2L \left ( \frac{1}{|t|} \right ) \right )\, , \quad \text{ as } t \to 0 \, ,
\end{align*}
where $L(x) := \E[X^2\one_{\{ |X| \leq x \}} ]$ is slowly varying.
\end{lemma}
\noindent As a consequence, the sequence $(A_n)_{n\geq 1}$ must verify
\begin{align*}
    \underset{n\rightarrow+\infty}{\lim} \, \frac{n L(A_n)}{A_n^2} = 2\,,
\end{align*}
where $L(x) = \E[X^2\one_{\{|X|\leq x \}}]$.
Finally, although $X^2$ does not generally belong to the domain of attraction of $S_1(1,1,0)$, its partial sums still exhibit relative stability when $X$ belongs to the domain of attraction of the standard normal distribution.
\begin{proposition}\label{prop:relative-stability-normal}
    Let $X$ be a symmetric random variable in the domain of attraction of the stable law $S_2(1,0,0)$. Then $X^2$ is \emph{relatively stable}, that is, if $X_1, \ldots, X_n$ are iid copies of $X$, then there exists a sequence $(B_n)_{n\geq1}$ such that 
    \begin{align}\label{eq:relative-stability-x2}
      \frac{1}{B_n}  \sum_{k=1}^n X_k^2 \xrightarrow[n\to +\infty]{\P} 1 \, .
    \end{align}
    Furthermore, one can choose $B_n = 2A_n^2$, where $a_n$ verifies \eqref{eq:domain-stable}.
\end{proposition}

\section{A multidimensional Central Limit Theorem}\label{sec.clt}

Let us recall the definition of $\Lambda:=\mathbb N_{\geq 1}^d$ and $\Lambda_n^d:=\{ k=(k_1,\ldots, k_d), \; 1\leq k_i \leq n, \; 1\leq i \leq d\}$. We consider collections of i.i.d. symmetric random variables $(a_k)_{k \in \Lambda}$ and $(b_k)_{k \in \Lambda}$ in the domain of attraction of stable law with index $\alpha$, and according to the last Section \ref{sec.stable}, we denote by $L$ the associated slow varying function, that is
\begin{align*}
    L(x) := \begin{cases}
        x^\alpha \, \bigl ( 1-\P(a_{k_0}\leq x)+\P(a_{k_0}\leq -x) \bigr ) & \text{ if } \alpha <2 \, ;\\
        \E[a_{k_0}^2 \one_{\{|a_{k_0}|\leq x\}}] & \text{ if } \alpha =2 \, ,
    \end{cases}
\end{align*}
for some fixed $k_0 \in \Lambda$. We then define the normalizing constant \begin{align*}
    \beta_{n} := \begin{cases}
        \left ( \frac{2\ell_{\alpha}}{\ell_{\alpha/2}} \right )^{\frac{1}{\alpha}}  A_n & \text{ if } \alpha <2 \, ; \vspace{2mm}\\
        \sqrt{2} \, A_n & \text{ if } \alpha =2 \, ,
    \end{cases}
\end{align*}
where $(A_n)_{n\geq 1}$ is a normalising sequence from \eqref{eq:domain-stable} (see also Lemmas \ref{lemma:conv_sigma}, \ref{lemma:conv_sigma_normal} and Remark \ref{rmk:norm} below). Finally, set
\[
    f_n(t):=\frac{1}{\beta_{n^d}}\sum_{k \in \Lambda_n^d}a_k \cos\left(k \cdot t \right) + b_k \sin\left(k \cdot t \right)\,.
\]
The goal of this section is to establish a finite dimensional Central Limit Theorem (CLT) for a localized version $g_n$ of field $f_n$ above, motivated by the following stochastic representation.

\subsection{A probabilistic representation}\label{sec.formula}
A key result for the proof of Theorem \ref{thm:main_nodal} is the following formula from \cite{AP2021}, and its generalization in \cite{Gass2023}, stating that the average number of zeros of a $2\pi$-periodic function $f$, in a random interval of length $h$ is equal to the total number of zeros multiplied by the length of that interval. The proof of the following can be found in \cite[Lemma 3]{AP2021}.
\begin{lemma}[Lemma 3, \cite{AP2021}]\label{lem.start}
If $f$ is a $2\pi-$periodic function with a finite number of zeros, then for any $0<h<2\pi$, we have  
\[
\frac{h}{2\pi} \times \mathcal N(f, [0,2\pi]) = \mathbb E_X \left[  \mathcal N\left(f, \left[X,X+h\right]\right)\right],
\]
where $X$ is a random variable, with uniform distribution in $[0, 2\pi]$.
\end{lemma}

% \begin{proof}
% Set $N=\mathcal N(f, [0,2\pi])$ which is finite by hypothesis, and denote by $x_1, \ldots, x_N$ the zeros of $f$ in $[0,2\pi]$ and $\mu_f$ the associated empirical measure 
% \[
% \mu_f := \frac{1}{N} \sum_{k=1}^N \delta_{x_k}.
% \]
% Naturally, we have for all $a < b$ such that $b-a \leq 2\pi$
% \[
% \mathcal N(f, [a,b]) = N \times \int_0^{2\pi} \mathds{1}_{[a,b] \, \mathrm{mod} \,2\pi}(t) \mu_f(dt).
% \]
% If $X$ is uniform in $[0,2\pi]$, we have then applying Fubini inversion of sums
% \begin{eqnarray*}
% && \mathbb E_X \left[  \mathcal N\left(f, \left[X,X+h\right]\right) \right]\\ \\
% && =\displaystyle{ \frac{1}{2\pi} \int_{0}^{2\pi} \mathcal N\left(f, \left[x,x+h\right]\right)\,  \dd x}  =\displaystyle{ \frac{N}{2\pi} \int_{0}^{2\pi} \left( \int_{0}^{2\pi}  \mathds{1}_{[x,x+h] \, \mathrm{mod} \,2\pi}(t) \, \dd x\right) \, \mu_f( \dd t)}\\
% \\
% && =\displaystyle{ \frac{N}{2\pi} \int_{0}^{2\pi} \left( \int_{0}^{2\pi}  \mathds{1}_{[t-h,t]\, \mathrm{mod} \,2\pi}(x) \, \dd x\right)\,\mu_f(\dd t)}= \displaystyle{ \frac{N}{2\pi} \times h \times \int_{0}^{2\pi}\, \mu_f(\dd t) = \frac{N}{2\pi} \times h.}
% \end{eqnarray*}
% \end{proof}
Taking $h = \tfrac{2\pi}{n}$ in Lemma \ref{lem.start} and $X$ a uniformly distributed random variable on $[0,2\pi]$, independent of the coefficients $(a_k)_{k\geq 1}$ and $(b_k)_{k\geq1}$, yields
\begin{align*}
   \frac{\mathcal N(f_n, [0,2\pi])}{n} = \mathbb E_X \left[  \mathcal N\left(g_n, \left[0,2\pi \right ] \right)\right],
\end{align*}
where $g_n(t) := f_n\left (X+\frac{t}{n} \right )$.

For the multivariate case, let us first introduce some notations. For $x \in \mathbb{T}^d$ and $\lambda >0$, let us denote by $Q_\pm(x,\lambda)$ the box 
\begin{align*}
    x \pm \left [ 0,\frac{2\pi}{\lambda}\right]^d = \left \{ x \pm u \; ; \; u \in \left [ 0,\frac{2\pi}{\lambda}\right]^d \right \}.
\end{align*} 
Then we have the following formula, which follows from the proof of \cite[Lemma 3.1]{Gass2023} in our simpler setting. 
\begin{lemma}
\label{lemma:general_local_nodal_volume}
Let $f:\T^d \rightarrow\mathbb{R}$ a continuous function such that $\mathcal{H}^{d-1}(\lbrace f = 0\rbrace)<+\infty$. Then
\begin{align*}
\forall \lambda\geq 1, \quad \E_X\left[ \mathcal{H}^{d-1}\left(\lbrace f = 0\rbrace\cap Q_+ \left ( X, \lambda \right )\right)\right] = \frac{\mathcal{H}^{d-1}(\lbrace f = 0\rbrace)}{\lambda^d}.
\end{align*}
\end{lemma}
\begin{proof}
Using Fubini's theorem, we have
\begin{eqnarray*}
&& \E_X\left[ \mathcal{H}^{d-1}\left(\lbrace f = 0\rbrace\cap Q_+(X,\lambda) \right )\right] = \int_{\T^d} \mathcal{H}^{d-1}\left(\lbrace f = 0\rbrace\cap Q_+\left(x,\lambda \right) \right )\,\frac{\dd x}{(2\pi)^d} \\
&& =\int_{\mathbb{T}^d}\int_{\lbrace f=0\rbrace}\one_{Q_+\left(x,\lambda\right)}(y) \,\mathcal{H}^{d-1}( \dd y)\frac{\dd x}{(2\pi)^d}= \int_{\lbrace f=0\rbrace}\left(\int_{Q_-\left(y,\lambda \right)}\frac{\dd x}{(2\pi)^d}\right)\,\mathcal{H}^{d-1}(\dd y)\\
&&= \frac{\mathcal{H}^{d-1}(\lbrace f = 0\rbrace)}{\lambda^d}.
\end{eqnarray*}
\end{proof}
Similarly, taking $X$ to be a random variable uniformly distributed on $\T^d$, independent of the coefficients $(a_k)_{k \in \Lambda}$ and $(b_k)_{k\in\Lambda}$, one has the following result.
\begin{corollary}\label{cor:prob_rep_nodal_d}
For every $n \in \N \setminus \lbrace 0 \rbrace$, one has
\begin{align}\label{eq:stochastic_nodal_representation_d}
\frac{\mathcal{H}^{d-1}(\lbrace f_n = 0\rbrace)}{n} =\E_X\left[ \mathcal{H}^{d-1}\left(\lbrace g_n = 0\rbrace\right)\right],  
\end{align}
where $g_n(t) := f_n \left ( X + \frac{t}{n} \right )$.
\end{corollary}
\begin{proof}
    Fix $n \in \N\setminus \lbrace 0 \rbrace$. Using the change of variable $y = X+\frac{u}{n}$, $u\in\T^d$, one has
    \begin{align*}
        \mathcal{H}^{d-1}\left(\lbrace f_n = 0\rbrace\cap Q_+ \left ( X, n \right )\right) & = \int_{\lbrace f_n=0\rbrace } \one_{Q_+(X,n)}(y) \,\mathcal{H}^{d-1}(\dd y) \\
        & = \int_{\lbrace g_n = 0 \rbrace \cap \T^d} n^{-d+1} \, \mathcal{H}^{d-1} (\dd u) = n^{-d+1} \mathcal{H}^{d-1} \left ( \lbrace g_n = 0 \rbrace  \right ).
    \end{align*}
    Then \eqref{eq:stochastic_nodal_representation_d} follows from Lemma \ref{lemma:general_local_nodal_volume} applied to $f_n$ with $\lambda = n$.
\end{proof}

\subsection{Finite dimensional convergence}\label{sec.fdc}
Motivated by the stochastic representation formula of the last Section \ref{sec.formula}, let us consider the localized field $(g_n(t))_{t \in \mathbb{T}^d}$ defined by
\[
g_n(t):= \frac{1}{\beta_{n^d}} \sum_{k \in \Lambda_n^d}a_k \cos\left(k \cdot \left(X +\frac{t}{n}\right)\right) + b_k \sin\left(k \cdot \left(X+\frac{t}{n}\right)\right).
\]
\begin{proposition}\label{prop:fdd_conv}
As $n$ goes to infinity, the process $(g_n(t))_{t \in \mathbb T^d}$ converges in the sense of finite marginals towards a stochastic process $(g_{\infty, \, \alpha}(t))_{t \in \mathbb T^d}$ given by 
\begin{align*}
    g_{\infty, \, \alpha}(t) := \kappa_\alpha^{\frac{1}{\alpha}} \int_{[0,1]^d \times [0,2\pi)} \cos( u + t\cdot v) \, M_\alpha( \dd v, \dd u) \, ,
\end{align*}
where 
\begin{align*}
    \kappa_\alpha = \begin{cases}
        1  & \text{ if } \alpha =2\, , \\
        \frac{\sqrt{\pi}}{2^\alpha \Gamma \left( \frac{\alpha+1}{2} \right )\cos \left  (\frac{\pi \alpha}{4}\right )} & \text{ if } \alpha \in (0,2) \, ,
    \end{cases}
\end{align*}
and where $M_\alpha$ is a real symmetric $\alpha$-stable random measure on $[0,1]^d \times [0,2\pi)$ with control measure $\nu (\dd v, \dd u) := \dd v \, \dd u /(2\pi)$.
\end{proposition}

\begin{proof}
As classically done, we will prove the convergence using characteristic functions. We only consider the case $\alpha <2$ in this proof, as the case $\alpha=2$ can be handled analogously. 
For an integer $p\geq 1$, fix $t=(t_1, \ldots, t_p) \in (\mathbb T^d)^p$ and $\lambda=(\lambda_1,\ldots, \lambda_p) \in \mathbb R^p$. We then set
\[
\begin{array}{ll}
\displaystyle{S_n(\lambda,t)}&:=\displaystyle{\sum_{j=1}^p \lambda_j g_n(t_j)}\\
\\
& =\displaystyle{\frac{1}{\beta_{n^d}}\sum_{k \in \Lambda_n^d} a_k \left(\sum_{j=1}^p \lambda_j \cos\left(k \cdot \left(X +\frac{t_j}{n}\right)\right)\right) + b_k \left(\sum_{j=1}^p \lambda_j \sin\left(k \cdot \left(X+\frac{t_j}{n}\right)\right)\right)}.
\end{array}
\]
By independence of the entries, we have
\[
\mathbb E\left[e^{i S_n(\lambda,t)} \right] = \prod_{k \in \Lambda_n^d} \varphi \left(\frac{1}{\beta_{n^d}} \sum_{j=1}^p \lambda_j\cos\left(k \cdot \left(X+\frac{t_j}{n}\right)\right) \right )\varphi \left(\frac{1}{\beta_{n^d}} \sum_{j=1}^p \lambda_j \sin\left(k \cdot \left(X+\frac{t_j}{n}\right)\right) \right )
\]
Let us put
\[u_{n,k} :=\sum_{j=1}^p \lambda_j\cos\left(k \cdot \left(X+\frac{t_j}{n}\right)\right ), \quad  v_{n,k} := \sum_{j=1}^p \lambda_j \sin\left(k \cdot \left(X+\frac{t_j}{n}\right) \right ) \, .
\]
Notice that both $u_{n,k}$ and $v_{n,k}$ are uniformly bounded in $n,k$. Let us fix $K = K_p>1$ such that 
\[
\forall n \in \N_{\geq1}, \; \forall k \in \Lambda_n^d, \quad |u_{n,k}|+|v_{n,k}| \leq K \,.
\]
Then, by Lemma \ref{lemma:funct_charac_stable}, one has 
\begin{align*}
    \varphi \left ( \frac{u_{n,k}}{\beta_{n^d}} \right ) = 1 - \ell_\alpha\left | \frac{u_{n,k}}{\beta_{n^d}} \right |^\alpha L \left ( \frac{\beta_{n^d}}{|u_{n,k}|} \right ) + o \left ( \left | \frac{u_{n,k}}{\beta_{n^d}} \right |^\alpha L \left ( \frac{\beta_{n^d}}{|u_{n,k}|} \right ) \right ) \, \text{ as } n \rightarrow +\infty.
\end{align*}
By Potter's theorem (see, e.g., \cite[Theorem 1.5.6]{BGT1987}), there exists $C_\alpha>0$ such that for $n$ large enough, one has
\begin{align*}
    \left | \frac{u_{n,k}}{\beta_{n^d}} \right |^\alpha L \left ( \frac{\beta_{n^d}}{|u_{n,k}|} \right )  = \left | u_{n,k} \right |^\alpha \frac{L \left ( \frac{\beta_{n^d}}{|u_{n,k}|} \right )}{L(\beta_{n^d})}\frac{ n^d L(\beta_{n^d})}{\beta_{n^d}^\alpha} \frac{1}{n^d} \leq  \frac{C_\alpha \max \left ( |u_{n,k}|^{\alpha/2}, |u_{n,k}|^{3\alpha/2} \right )}{n^d} \leq \frac{\widetilde{C}_\alpha }{n^d}\,,
\end{align*}
where $\widetilde{C}_\alpha := C_\alpha K$. Hence
\begin{align*}
    \varphi \left ( \frac{u_{n,k}}{\beta_{n^d}} \right ) = 1 - \ell_\alpha \left | \frac{u_{n,k}}{\beta_{n^d}} \right |^\alpha L \left ( \frac{\beta_{n^d}}{|u_{n,k}|} \right ) + o \left (\frac{1}{n^d} \right ) \, \text{ as } n \rightarrow +\infty.
\end{align*}
The same applies for $\varphi \left ( \tfrac{v_{n,k}}{\beta_{n^d}} \right ) $. Using the asymptotic expansion of the common characteristic function $\varphi$ of the entries, in the neighborhood of zero, setting 
\[
\Pi_n:=\prod_{k \in \Lambda_n^d} \left[1 - \ell_\alpha\left | \frac{u_{n,k}}{\beta_{n^d}} \right |^\alpha L \left ( \frac{\beta_{n^d}}{|u_{n,k}|} \right )\right]\left[1 - \ell_\alpha\left | \frac{v_{n,k}}{\beta_{n^d}} \right |^\alpha L \left ( \frac{\beta_{n^d}}{|v_{n,k}|} \right ) \right]
\]
and $\Delta_n:=\mathbb E\left[e^{i S_n(\lambda,t)} \right] - \Pi_n$ we get that 
\begin{align*}
\displaystyle{|\Delta_n|} & =\displaystyle{ o\left( \frac{\ell_\alpha}{\beta_{n^d}^{\alpha}} \sum_{k \in \Lambda_n^d}\left|u_{n,k}\right|^{\alpha}L \left ( \tfrac{\beta_{n^d}}{|u_{n,k}|} \right ) + \left| v_{n,k}\right|^{\alpha}L \left ( \tfrac{\beta_{n^d}}{|v_{n,k}|} \right ) \right)} \displaystyle{=o\left(\frac{n^d L(\beta_{n^d})}{ \beta_{n^d}^{\alpha}}\right) = o(1)}.
\end{align*}
Now, as $n$ goes to infinity, we have 
\[
\Pi_n =\Pi_n(\lambda,t)= \exp \left( - \widetilde{Z}_n(\lambda,t) +o(1)\right)
\]
where
\[
\widetilde{Z}_n(\lambda,t):=  \frac{\ell_\alpha}{\beta_{n^d}^{\alpha}} \sum_{k \in \Lambda_n^d}\left|u_{n,k}\right|^{\alpha}L \left ( \tfrac{\beta_{n^d}}{|u_{n,k}|} \right ) + \left| v_{n,k}\right|^{\alpha}L \left ( \tfrac{\beta_{n^d}}{|v_{n,k}|} \right ) \, .
\]
Denote by $Z_n(\lambda,t)$ the sum 
\[\frac{\ell_\alpha z_\alpha}{n^d} \sum_{k \in \Lambda_n^d}\left|u_{n,k}\right|^{\alpha} + \left| v_{n,k}\right|^{\alpha}\, ,\]
where $z_\alpha = (2 \ell_{\frac{\alpha}{2}})^{-1}$ is the limit of the sequence $ \left (\tfrac{n^d L(\beta_{n^d})}{\beta_{n^d}^\alpha} \right )_{n\geq 1}$. At the end of this section, in Lemma \ref{lemma:swapZ} below, we will establish that 
\begin{align}\label{aux4:swapZ}
    \underset{n\rightarrow+\infty}{\lim }\,\left | \widetilde{Z}_n(\lambda,t) -Z_n(\lambda, t)\right | = 0\,.
\end{align}
Therefore, we have 
\[\Pi_n = \exp \left( - Z_n(\lambda,t) +o(1)\right)\, ,\]
so that by ergodicity we get that 
\[\lim_{n \to +\infty} \Pi_n(\lambda,t) =e^{-Z(\lambda,t)} \, ,\]
with 
\[
Z(\lambda,t):=\frac{\ell_\alpha z_\alpha}{(2\pi)^d} \int_{\mathbb T^d}\int_{[0,1]^d}\left(\left|\sum_{j=1}^p \lambda_j\cos\left( u \cdot 1_d +t_j \cdot v  \right)\right|^{\alpha} + \left| \sum_{j=1}^p \lambda_j\sin\left(u \cdot 1_d +t_j \cdot v\right)\right|^{\alpha}\right) \, \dd v \,\dd u.
\]
As a result, the vector $(g_n(t_1),\ldots, g_n(t_p))$ indeed converges in distribution towards a random vector $(g_{\infty, \, \alpha}(t_1), \ldots, g_{\infty, \, \alpha}(t_p))$ whose characteristic function at the point $\lambda$ is $e^{-Z(\lambda,t)}$. 
By $2\pi$-periodicity and invariance by translation by $\tfrac{\pi}{2}$, we get
\begin{eqnarray*}
     &&\int_{\mathbb T^d}\left| \sum_{j=1}^p \lambda_j\sin\left(u \cdot 1_d +t_j \cdot v\right)\right|^{\alpha}\,\dd u  =  \int_{\mathbb T^d}\left| \sum_{j=1}^p \lambda_j\sin\left(u_1 +t_j \cdot v\right)\right|^{\alpha}\,\dd u_1 \, \dd u_2 \cdots \dd u_d \\
     && = (2\pi)^{d-1} \int_0^{2\pi} \left| \sum_{j=1}^p \lambda_j\sin\left(u +t_j \cdot v\right)\right|^{\alpha}\,\dd u  = (2\pi)^{d-1} \int_0^{2\pi} \left| \sum_{j=1}^p \lambda_j\cos\left(u +t_j \cdot v\right)\right|^{\alpha}\,\dd u \, ,
\end{eqnarray*}
hence
\begin{align*}
    Z(\lambda,t) =\frac{\ell_\alpha z_\alpha}{\pi} \int_0^{2\pi}\int_{[0,1]^d} \left| \sum_{j=1}^p \lambda_j\cos\left(u +t_j \cdot v\right)\right|^{\alpha}\,\dd v \, \dd u \, .
\end{align*}
Introduce the real symmetric $\alpha$-stable random measure $M_\alpha$ on $[0,1]^d \times [0,2\pi)$ with control measure 
\begin{align*}
    \nu ( \dd v, \dd u) := \frac{1}{2\pi} \, \dd v \, \dd u\,.
\end{align*}
Then, by \cite[Proposition~3.4.1]{ST1994}, 
\begin{align*}
    g_{\infty, \, \alpha}(t) = (2 \ell_\alpha z_\alpha )^{\frac{1}{\alpha}} \int_{[0,1]^d \times [0,2\pi)} \cos( u + t\cdot v) \, M_\alpha( \dd v, \dd u) \, ,
\end{align*}
where the equality is in the sense of finite dimensional distributions. Then, one sets $\kappa_\alpha := 2 \ell_\alpha z_\alpha$.
\end{proof}
\begin{remark}
The proof above extends verbatim to establish the finite marginal convergence of the derivatives of $g_n$ to the ones of $g_{\infty, \, \alpha}$. 
\end{remark}

\begin{remark}
    The limit field $g_{\infty, \,\alpha}$ is a stationary real harmonizable symetric $\alpha$-stable random field ; see for instance \cite[Example~3.6.7 and Section~6.6]{ST1994}.
\end{remark}
\noindent The following lemma establishes \eqref{aux4:swapZ}.
\begin{lemma}\label{lemma:swapZ}
One has
\begin{align*}
        \underset{n\rightarrow+\infty}{\lim }\,\left | \widetilde{Z}_n(\lambda,t) -Z_n(\lambda, t)\right | = 0\,.
    \end{align*}
\end{lemma}
    \begin{proof}
        We have
        \begin{align*}
            \widetilde{Z}_n(\lambda,t) -Z_n(\lambda, t) & = \ell_\alpha \sum_{k \in \Lambda_n^d}\left|u_{n,k}\right|^{\alpha} \left (\frac{L \left ( \tfrac{\beta_{n^d}}{|u_{n,k}|} \right )}{\beta_{n^d}^{\alpha}} -\frac{z_\alpha}{n^d} \right ) + \left| v_{n,k}\right|^{\alpha}\left (\frac{L \left ( \tfrac{\beta_{n^d}}{|v_{n,k}|} \right )}{\beta_{n^d}^{\alpha}} -\frac{z_\alpha}{n^d} \right ) \\ \\
            & = \frac{\ell_\alpha}{n^d}\sum_{k \in \Lambda_n^d}\left|u_{n,k}\right|^{\alpha} \left (\frac{n^d L \left ( \tfrac{\beta_{n^d}}{|u_{n,k}|} \right )}{\beta_{n^d}^{\alpha}} -z_\alpha\right ) + \left| v_{n,k}\right|^{\alpha}\left (\frac{n^d L \left ( \tfrac{\beta_{n^d}}{|v_{n,k}|} \right )}{\beta_{n^d}^{\alpha}} -z_\alpha \right ) \, .
        \end{align*}
        Moreover, one has 
        \begin{align}\label{aux1:bound_conv}
            \left |\frac{n^d L \left ( \tfrac{\beta_{n^d}}{|u_{n,k}|} \right )}{\beta_{n^d}^{\alpha}} -z_\alpha\right | & \leq \left | \frac{n^d L(\beta_{n^d} )}{\beta_{n^d}^\alpha} -z_\alpha \right | \frac{L \left ( \tfrac{\beta_{n^d}}{|u_{n,k}|} \right )}{L(\beta_{n^d} )} + \left | \frac{L \left ( \tfrac{\beta_{n^d}}{|u_{n,k}|} \right )}{L(\beta_{n^d} )}-1 \right| z_\alpha.
        \end{align}
        On one hand, by Potter's theorem \cite[Theorem 1.5.6]{BGT1987}, there exists $C>0$ such that for $n$ large enough
        \begin{align}\label{aux2:harry_potter}
            |u_{n,k}|^\alpha \frac{L \left ( \tfrac{\beta_{n^d}}{|u_{n,k}|} \right )}{L(\beta_{n^d} )} \leq C \max \left ( |u_{n,k}|^{\alpha/2}, |u_{n,k}|^{3\alpha/2} \right ) \leq C K\, .
        \end{align}
       On the other hand, by the Uniform Convergence Theorem of Karamata \cite[Theorem 1.5.2]{BGT1987}, one has
    \begin{align*}
        \underset{u\in (0, K]}{\sup}\, |R_n(u)|  \xrightarrow[n\rightarrow+\infty]{} 0 \, ,
    \end{align*}
    where $R_n$ is the function defined by
    \begin{align*}
        R_n(u) :=  |u|^\alpha \left |\frac{L\left ( \beta_{n^d} |u|^{-1} \right )}{L(\beta_{n^d})}-1 \right | \, .
    \end{align*}
    Hence we reap
\begin{align}\label{aux3:conv_uni}
    \underset{k\in \Lambda_n}{\sup} \,  |u_{n,k}|^\alpha \left |\frac{L\left ( \beta_{n^d} |u_{n,k}|^{-1} \right )}{L(\beta_{n^d})}-1 \right | \xrightarrow[n\rightarrow+\infty]{} 0\,.
\end{align}
Same goes for $v_{n,k}$. Combining \eqref{aux1:bound_conv}, \eqref{aux2:harry_potter} and \eqref{aux3:conv_uni}, we get
\begin{eqnarray*}
   &&  \left | \widetilde{Z}_n(\lambda,t) -Z_n(\lambda, t) \right | \\
   && \lesssim \underset{k\in \Lambda_n}{\sup} \,  |u_{n,k}|^\alpha \left |\frac{L\left ( \beta_{n^d} |u_{n,k}|^{-1} \right )}{L(\beta_{n^d})}-1 \right |+\underset{k\in \Lambda_n}{\sup} \,  |v_{n,k}|^\alpha \left |\frac{L\left ( \beta_{n^d} |v_{n,k}|^{-1} \right )}{L(\beta_{n^d})}-1 \right | +\left | \frac{n^d L(\beta_{n^d} )}{\beta_{n^d}^\alpha} -z_\alpha \right |  ,
\end{eqnarray*}
thus concluding the proof.
\end{proof}

\subsection{Non-degeneracy of the limit}\label{ss:non-degeneracy}

We now show that the limit process $g_{\infty, \, \alpha}$ is non-degenerate. To do that, we will make explicit its characteristic function. We have the following result.

\begin{lemma}\label{lemma:funct-charac-nabla}
    The characteristic function $\phi_\alpha(t,\lambda_0,\lambda)$ of the vector $(g_{\infty, \, \alpha}(t), \nabla g_{\infty,\,\alpha}(t))$ verifies
    \begin{align*}
        \phi_\alpha(t,\lambda_0,\lambda) = e^{-Z(t,\lambda_0,\lambda)} \, ,
    \end{align*}
    where 
    \begin{align*}
        Z(t,\lambda_0,\lambda) = m_\alpha \int_{[0,1]^d} \left (\lambda_0^2 + (\lambda \cdot v)^2 \right )^{\frac{\alpha}{2}}  \,  \dd v \, , \qquad m_\alpha := \frac{2\ell_\alpha z_\alpha}{\sqrt{\pi}} \tfrac{\Gamma\left (\tfrac{\alpha+1}{2}\right )}{\Gamma\left (\frac{\alpha+2}{2}\right )} \, .
    \end{align*}
\end{lemma}
\noindent In particular, $Z(t,\lambda_0,\lambda)$ does not depend on $t$. Henceforth, we denote it simply by $Z(\lambda_0,\lambda)$.
\begin{proof}
Let us consider for $t\in \mathbb T^d$ and $(\lambda_0, \lambda)\in \mathbb R^{1+d}$ 
\[
\begin{array}{ll}
 \displaystyle{\lambda_0 g_n(t) +  \lambda \cdot \nabla g_n(t)}& \displaystyle{=\frac{1}{\beta_{n^d}}\sum_{k \in \Lambda_n^d}a_k \left[ \lambda_0 \cos\left(k \cdot \left(X +\frac{t}{n}\right)\right)-\lambda \cdot \frac{k}{n} \sin\left(k \cdot \left(X+\frac{t}{n}\right)\right) \right]} \\
\\
&\displaystyle{ +\frac{1}{\beta_{n^d}} \sum_{k \in \Lambda_n^d} b_k \left[ \lambda_0 \sin\left(k \cdot \left(X+\frac{t}{n}\right)\right)+\lambda \cdot \frac{k}{n} \cos\left(k \cdot \left(X+\frac{t}{n}\right)\right)\right].}
\end{array}
\]
The corresponding characteristic function then reads
\[
\begin{array}{ll}
\phi_n & = \phi_n(t, \lambda_0,\lambda) :=\displaystyle{\mathbb E\left[ e^{i \lambda_0 g_n(t) + i \lambda \cdot \nabla g_n(t)}  \right]}\\
\\
& \displaystyle{=\prod_{k \in \Lambda_n^d} \varphi \left(\frac{1}{\beta_{n^d}} \left[ \lambda_0 \cos\left(k \cdot \left(X +\frac{t}{n}\right)\right)-\lambda \cdot \frac{k}{n} \sin\left(k \cdot \left(X+\frac{t}{n}\right)\right) \right]\right)}\\
\\
& \displaystyle{\times\prod_{k \in \Lambda_n^d} \varphi \left(\frac{1}{\beta_{n^d}} \left[ \lambda_0 \sin\left(k \cdot \left(X +\frac{t}{n}\right)\right)+\lambda \cdot \frac{k}{n} \cos\left(k \cdot \left(X+\frac{t}{n}\right)\right) \right]\right)}.
\end{array}
\]
As in the proof of the convergence of finite dimensional marginals, performing a first order expansion of the characteristic functions, one can show that for $n$ going to infinity, we have 
\[
\lim_{n \to+\infty}\phi_n(t,\lambda_0,\lambda) = \exp\left( -Z(t,\lambda_0,\lambda)\right)
\]
where 
\[
\begin{array}{ll}
Z(t,\lambda_0,\lambda)& =\displaystyle{\lim_{n \to +\infty} \frac{\ell_\alpha z_\alpha}{n^d} \sum_{k \in \Lambda_n^d} \left| \lambda_0 \cos\left(k \cdot \left(X +\frac{t}{n}\right)\right)-\lambda \cdot \frac{k}{n} \sin\left(k \cdot \left(X+\frac{t}{n}\right)\right) \right|^{\alpha}}\\
\\
&  +\displaystyle{\lim_{n \to +\infty} \frac{\ell_\alpha z_\alpha}{n^d} \sum_{k \in \Lambda_n^d} \left| \lambda_0 \sin\left(k \cdot \left(X +\frac{t}{n}\right)\right)+\lambda \cdot \frac{k}{n} \cos\left(k \cdot \left(X+\frac{t}{n}\right)\right) \right|^{\alpha}}\\
\\
& = \displaystyle{\frac{\ell_\alpha z_\alpha}{(2\pi)^d} \int_{\mathbb T^d}\int_{[0,1]^d}\left| \lambda_0 \cos\left( u \cdot 1_d + t \cdot v\right)-\lambda \cdot v \sin\left(u \cdot 1_d + t \cdot v\right) \right|^{\alpha} \, \dd v \, \dd u}\\
\\
& +\displaystyle{\frac{\ell_\alpha z_\alpha}{(2\pi)^d} \int_{\mathbb T^d}\int_{[0,1]^d}\left| \lambda_0 \sin\left( u \cdot 1_d + t \cdot v\right)+\lambda \cdot v \cos\left(u \cdot 1_d + t \cdot v\right) \right|^{\alpha} \, \dd v \,  \dd u}
\end{array}
\]
The function $F: u_1 \longmapsto \left| \lambda_0 \cos\left( u_1 \right)-\lambda \cdot v \sin\left(u_1\right) \right|^{\alpha}$ is $2\pi$-periodic, hence 
\[
\forall \theta \in \R, \quad \int_0^{2\pi}F(u_1+\theta) \, \dd u_1 = \int_0^{2\pi}F(u_1) \, \dd u_1 \,.
\]
It follows
\begin{align*}
   Z(t,\lambda_0,\lambda) & = \frac{\ell_\alpha z_\alpha}{(2\pi)^d} \int_{[0,1]^d}\int_{\mathbb T^d}\left| \lambda_0 \cos\left( u_1 \right)-\lambda \cdot v \sin\left(u_1\right) \right|^{\alpha} \, \dd u \, \dd v \\ \\
  & \qquad +\frac{\ell_\alpha z_\alpha}{(2\pi)^d} \int_{[0,1]^d}\int_{\mathbb T^d}\left| \lambda_0 \sin\left( u_1 \right)+\lambda \cdot v \cos\left(u_1 \right) \right|^{\alpha} \, \dd u \,  \dd v \\ \\
& = \frac{\ell_\alpha z_\alpha}{2\pi} \int_{[0,1]^d}\int_{\mathbb T}\left| \lambda_0 \cos\left( u_1 \right)-\lambda \cdot v \sin\left(u_1\right) \right|^{\alpha} \, \dd u_1 \, \dd v \\ \\
 & \qquad + \frac{\ell_\alpha z_\alpha}{2\pi} \int_{[0,1]^d}\int_{\mathbb T}\left| \lambda_0 \sin\left( u_1 \right)+\lambda \cdot v \cos\left(u_1 \right) \right|^{\alpha} \, \dd u_1 \,  \dd v 
\end{align*}
Then, for every $v \in [0,1]^d$, there exists $\theta(v) \in [0,2\pi)$ such that 
\begin{align*}
    \begin{cases}
        \lambda_0 & =  \; r(v) \,\cos \, \theta(v) \, ,\\
        \lambda \cdot v & = \;  r(v)\, \sin \, \theta(v) \, ,
    \end{cases}
\end{align*}
where $r(v) := \sqrt{\lambda_0^2 + (\lambda \cdot v)^2} $. Hence
\begin{align*}
   \left| \lambda_0 \cos\left( u_1 \right)-\lambda \cdot v \sin\left(u_1\right) \right|^{\alpha}  = r(v)^{\alpha}  \left|  \cos \theta(v) \cos\left( u_1 \right)-\sin \theta(v) \sin\left(u_1\right) \right|^{\alpha} = r(v)^\alpha |\cos(u_1+\theta(v) )|^\alpha \, .
\end{align*}
Similarly, we have
\begin{align*}
    \left| \lambda_0 \sin\left( u_1 \right)+\lambda \cdot v \cos\left(u_1 \right) \right|^{\alpha} = r(v)^\alpha |\sin(u_1+\theta(v) )|^\alpha \, .
\end{align*}
It follows
\begin{eqnarray*}
   && Z(t,\lambda_0,\lambda)  \\ \\
   && =  \frac{\ell_\alpha z_\alpha}{2\pi} \int_{[0,1]^d}\int_{\mathbb T}r(v)^\alpha |\cos(u+\theta(v) )|^\alpha  \, \dd u \, \dd v +\frac{\ell_\alpha z_\alpha}{2\pi} \int_{[0,1]^d}\int_{\mathbb T}r(v)^\alpha |\sin(u+\theta(v) )|^\alpha \, \dd u \,  \dd v \\ \\
&& =  \frac{\ell_\alpha z_\alpha}{2\pi} \int_{[0,1]^d}\int_{\mathbb T}r(v)^\alpha |\cos(u )|^\alpha  \, \dd u \, \dd v  +\frac{\ell_\alpha z_\alpha}{2\pi} \int_{[0,1]^d}\int_{\mathbb T}r(v)^\alpha |\sin(u)|^\alpha \, \dd u \,  \dd v \\ \\
&& = \frac{\ell_\alpha z_\alpha}{\pi} \left ( \int_\T  |\cos(u )|^\alpha \, \dd u \right )\int_{[0,1]^d} r(v)^\alpha  \,  \dd v = m_\alpha \int_{[0,1]^d} \left (\lambda_0^2 + (\lambda \cdot v)^2 \right )^{\frac{\alpha}{2}}  \,  \dd v \, ,
\end{eqnarray*}
where 
\[
m_\alpha := \frac{\ell_\alpha z_\alpha}{\pi} \left ( \int_\T  |\cos(u )|^\alpha \, \dd u \right ) = \frac{2\ell_\alpha z_\alpha}{\sqrt{\pi}} \tfrac{\Gamma\left (\tfrac{\alpha+1}{2}\right )}{\Gamma\left (\frac{\alpha+2}{2}\right )}\,.
\]
\end{proof}

% Using the concavity of $t\mapsto t^{\alpha/2}$, one can lower bound the $\ell_{\alpha}$ pseudo norm by the $\ell_2$ norm to deduce that, uniformly in $t$
% \[
% Z(t,\lambda_0,\lambda)\geq \ell_\alpha z_\alpha \int_{[0,1]^d} \left( \lambda_0^2+|\lambda \cdot v|^2\right)^{\alpha/2} \, \dd v.
% \]

\begin{remark}
One can also compute the characteristic function of the vector $(g_{\infty, \, \alpha}(t), \nabla g_{\infty, \, \alpha}(t))$ using the integral representation of the process $g_{\infty, \, \alpha}(t)$ established in Proposition \ref{prop:fdd_conv}.
\end{remark}
As a result, the limit characteristic function of the vector $(g_n(t),\nabla g_n(t))$ is integrable and by Fourier inversion, one deduces that the limit distribution has a bounded density (uniformly in $t$). Therefore, applying Bulinskaya lemma, one can conclude that the limit process is almost surely non-degenerated. 

\subsection{Nodal volume of the limiting field}\label{sec.nodal-formula}
For $\alpha \in (0,2]$, we denote by $c_d(\alpha)$ the nodal volume $\E \left [ \mathcal{H}^{d-1}(\{ g_{\infty,\,\alpha} = 0 \}) \right ]$ of the process $(g_{\infty, \, \alpha}(t))_{t\in\T^d}$ on the torus $\T^d$. In this section, we derive an integral representation of $c_d(\alpha)$ using the celebrated Kac formula and the characteristic function of the vector $(g_{\infty, \, \alpha}(t), \nabla g_{\infty, \, \alpha}(t))$, obtained previously in Section \ref{ss:non-degeneracy}. We then prove that the function $\alpha \longmapsto c_d(\alpha)$ is strictly monotone. Our approach follows, to some extent, the proof of a related result in the setting of Kac polynomials presented in \cite{LS1968}. We begin with the following result.
\begin{proposition}
    For any $\alpha \in (0,2]$,
    \begin{align*}
    c_d(\alpha) = \frac{(2\pi)^{d}\,\Gamma \left ( \frac{d+1}{2} \right )}{  \alpha \, \pi^{\frac{d+3}{2}}} \int_{\mathbb{S}^{d-1}} \int_{0}^{+\infty} \log \left ( \int_{[0,1]^d} \left (1+\frac{(\omega \cdot v)^2}{s^2} \right )^{\frac{\alpha}{2}} \, \dd v \right ) \, \dd s \, \dd \omega \, ,
\end{align*}
where $\dd \omega$ denotes the integration with respect to the restriction of the $(d-1)$-dimensional Hausdorff measure $\mathcal{H}^{d-1}$ to $\mathbb{S}^{d-1}$.
\end{proposition}
\begin{proof}
 Let us denote by $p_t$ the density of the vector $(g_{\infty, \, \alpha}(t), \nabla g_{\infty, \, \alpha}(t))$. Since $p_t(x,y)=p(x,y)$ does not depend on $t$, using the Kac--Rice formula\footnote{see, for instance, \cite[Chapter 3]{AW2009} and/or \cite[Chapter 11]{AT2007}.}, one has 
\begin{align*}
    \E \left [ \mathcal{H}^{d-1}(\{ g_{\infty,\,\alpha} = 0 \}) \right ]  = \int_{\T^d} \int_{\R^d} \|y\| \, p_t(0,y)\, \dd y \, \dd t = (2\pi)^d \int_{\R^d} \|y\| \, p(0,y)\, \dd y \, .
\end{align*}
Then, consider the following representation\footnote{Equality \eqref{eq:norm-y-representation} is the classical Fourier representation of the Euclidean norm and follows from the singular-integral representation of the fractional Laplacian of order one; see, for instance, \cite[Proposition 3.3]{NPV2012} and references therein, or \cite{Kwasnicki2017}.} 
\begin{align}\label{eq:norm-y-representation}
   \forall y \in \R^d, \quad  \|y\| = \frac{\Gamma \left ( \frac{d+1}{2} \right )}{\pi^{\frac{d+1}{2}}} \int_{\R^d} \frac{1-\cos(\lambda\cdot y)}{\|\lambda\|^{d+1}} \, \dd \lambda \, .
\end{align}
By Fubini--Tonelli, we get
\begin{align*}
    \int_{\R^d} \|y\|\, p(0,y)\, \dd y   = \frac{\Gamma \left ( \frac{d+1}{2} \right )}{\pi^{\frac{d+1}{2}}} \int_{\R^d} \int_{\R^d} \frac{1-\cos(\lambda\cdot y)}{\|\lambda\|^{d+1}} \, p(0,y)\, \dd y \, \dd \lambda \, .
\end{align*}
Using partial Fourier transform, one has
\begin{align}\label{eq:partial_fourier}
    \int_{\R^d} e^{i \lambda \cdot y } p(0,y) \, \dd y = \frac{1}{2\pi} \int_\R e^{-Z(\lambda_0,\lambda)} \, \dd \lambda_0 \, .
\end{align}
In particular, since the right-hand side of \eqref{eq:partial_fourier} is real, we also have
\begin{align*}
    \int_{\R^d} \cos(\lambda \cdot y) p(0,y)\, \dd y = \frac{1}{2\pi} \int_\R e^{-Z(\lambda_0,\lambda)} \, \dd \lambda_0 \, .
\end{align*}
For $\lambda = 0$, one gets as well $\int_{\R^d} p(0,y) \, \dd y = \tfrac{1}{2\pi} \int_\R e^{-Z(\lambda_0,0)} \, \dd \lambda_0$. Finally, we reap
\begin{align*}
     \E \left [ \mathcal{H}^{d-1}(\{ g_{\infty,\,\alpha} = 0 \}) \right ] = \frac{(2\pi)^{d-1}\Gamma \left ( \frac{d+1}{2} \right )}{\pi^{\frac{d+1}{2}}} \int_{\R^d} \int_{\R} \frac{e^{-m_\alpha |\lambda_0|^\alpha}-e^{-Z(\lambda_0,\lambda)}}{\|\lambda\|^{d+1}} \, \dd \lambda_0 \, \dd \lambda \, ,
\end{align*}
where $Z(\lambda_0,\lambda) = m_\alpha \int_{[0,1]^d} \left (\lambda_0^2 + (\lambda \cdot v)^2 \right )^{\frac{\alpha}{2}}  \,  \dd v$. 

\medskip

Now, in the integrals above, let us apply the polar change of coordinates\footnote{In the following, integration with respect to $\dd \omega$ is understood with respect to the standard non-normalized surface measure on $\mathbb{S}^{d-1}$, i.e., the restriction of the $(d-1)$-dimensional Hausdorff measure $\mathcal{H}^{d-1}$ to $\mathbb{S}^{d-1}$.} $\lambda = r \omega $, with $r >0$ and $\omega \in \mathbb{S}^{d-1}$, followed by the other change of variables $\lambda_0 = r s$, $s \in \R$. One gets
\begin{align*}
     \int_{\R^d} \int_{\R} \frac{e^{-m_\alpha |\lambda_0|^\alpha}-e^{-Z(\lambda_0,\lambda)}}{\|\lambda\|^{d+1}} \, \dd \lambda_0 \, \dd \lambda =  \int_{\mathbb{S}^{d-1}} \int_{0}^{+\infty} \int_{\R} \frac{e^{-m_\alpha r^\alpha |s|^\alpha }-e^{-m_\alpha r^\alpha E(s,\omega)}}{r} \, \dd s \, \dd r \, \dd \omega \, ,
\end{align*}
where $E(s,\omega) := \int_{[0,1]^d} \left (s^2 + (\omega \cdot v)^2 \right )^{\frac{\alpha}{2}}  \,  \dd v$. Additionally, for every $a,b >0$, one has\footnote{Equality \eqref{eq:frullani-integral} is a special case of the so-called \emph{Frullani integral} ; see, e.g., \cite{AriasDeReyna1990}.}
\begin{align}\label{eq:frullani-integral}
    \int_{0}^{+\infty} \frac{e^{-ar^\alpha}-e^{-br^\alpha}}{r} \, \dd r = \frac{1}{\alpha} \log \left ( \frac{b}{a}\right ) \, ,
\end{align}
hence 
\begin{align*}
    \int_{0}^{+\infty} \frac{e^{-m_\alpha r^\alpha |s|^\alpha }-e^{-m_\alpha r^\alpha E(s,v)}}{r} \, \dd r = \frac{1}{\alpha} \log \left ( \frac{E(s,\omega)}{|s|^\alpha} \right ) \, ,
\end{align*}
and, by Fubini-Tonelli,
\begin{align*}
    \E \left [ \mathcal{H}^{d-1}(\{ g_{\infty,\,\alpha} = 0 \}) \right ] & = \frac{(2\pi)^{d-1}\Gamma \left ( \frac{d+1}{2} \right )}{ \alpha \, \pi^{\frac{d+1}{2}}} \int_{\mathbb{S}^{d-1}} \int_{\R} \log \left ( \frac{E(s,\omega)}{|s|^\alpha} \right ) \, \dd s \, \dd \omega \\ 
    & = \frac{(2\pi)^{d}\Gamma \left ( \frac{d+1}{2} \right )}{ \pi\, \alpha  \,\pi^{\frac{d+1}{2}}} \int_{\mathbb{S}^{d-1}} \int_{0}^{+\infty} \log \left ( \int_{[0,1]^d} \left (1+\frac{(\omega \cdot v)^2}{s^2} \right )^{\frac{\alpha}{2}} \, \dd v \right ) \, \dd s \, \dd \omega \, .
\end{align*}
\end{proof}
We now establish the monotonicity.
\begin{proposition}\label{prop:monotony}
    The function $\alpha \longmapsto c_d(\alpha)$ is strictly increasing. In particular, one has
    \begin{align*}
       \frac{(2\pi)^d}{\pi}  \int_{[0,1]^d} \|v\|\,\dd v \;  < \;  c_d(\alpha) \; \leq \;  \frac{(2\pi)^d \Gamma\left ( \frac{d+1}{2} \right )}{2 \pi^{\frac{d+1}{2}}}  \int_{\mathbb{S}^{d-1}} \left ( \int_{[0,1]^d} (\omega \cdot v)^2 \, \dd v \right )^{\frac{1}{2}} \, \dd \omega \, ,
    \end{align*}
    for every $\alpha \in (0,2]$.
\end{proposition}
\begin{proof}
    By the monotonicity property of the integral, it is enough to prove that the function \begin{align*} 
    \tilde{c}_d: \alpha \longmapsto \frac{1}{\alpha} \, \log \left ( \int_{[0,1]^d} \left ( 1 + \frac{(\omega \cdot v )^2}{s^2} \right )^{\frac{\alpha}{2}} \, \dd v \right ) 
    \end{align*}
    is strictly increasing for almost every $\omega \in \mathbb{S}^{d-1}$ and $s \in (0,+\infty)$. Using the elementary properties of the logarithm, we may rewrite the quantity above as 
    \begin{align*} 
    \frac{1}{\alpha} \, \log \left ( \int_{[0,1]^d} \left ( 1 + \frac{(\omega \cdot v )^2}{s^2} \right )^{\frac{\alpha}{2}} \, \dd v \right ) = \frac{1}{2} \, \log \left ( \left ( \int_{[0,1]^d} \left ( 1 + \frac{(\omega \cdot v )^2}{s^2} \right )^{\frac{\alpha}{2}} \, \dd v \right )^{\frac{2}{\alpha}} \right ) \, . 
    \end{align*}
    Since the Lebesgue measure of $[0,1]^d$ is equal to one, it defines a probability measure on this set. The standard comparison of $L^p$-norms on probability spaces, together with the monotonicity of the logarithm, therefore yields \begin{align*}
    \forall (\alpha,\beta)\in (0,2]^2, \quad \alpha < \beta \; \Rightarrow \; \tilde{c}_d(\alpha) \leq \tilde{c}_d(\beta) \, . \end{align*} 
    Moreover, equality in the comparison of $L^p$-norms can occur only when the integrand is constant almost everywhere. For almost every $\omega \in \mathbb{S}^{d-1}$ and every $s \in (0,+\infty)$, the function $v \mapsto 1 + \tfrac{(\omega \cdot v )^2}{s^2}$ appearing in the integral is not constant almost everywhere on $[0,1]^d$. The inequality is therefore strict, which proves that $\tilde{c}_d$ is strictly increasing.

    Let us denote by $K_d(\alpha)$ the integral 
    \begin{align*}
        \frac{1}{\alpha} \, \int_{\mathbb{S}^{d-1}} \int_0^{+\infty} \log \left ( \int_{[0,1]^d} \left ( 1+ \frac{(\omega \cdot v )^2}{s^2} \right )^{\frac{\alpha}{2}} \, \dd v \right ) \, \dd s \, \dd \omega \, .
    \end{align*}
  On one hand, by monotonicity, we have $K_d(\alpha) \leq K_d(2)$, for all $\alpha \in (0,2]$. Furthermore, one has
    \begin{align*}
         \int_0^{+\infty} \log \left ( 1 + \frac{\int_{[0,1]^d} (\omega \cdot v )^2 \, \dd v }{s^2} \right ) \, \dd s  = \pi \left ( \int_{[0,1]^d} (\omega \cdot v )^2 \, \dd v \right )^{\frac{1}{2}}\, .
    \end{align*}
   Indeed, for any fixed $q \in \R$, one has
   \begin{align*}
       \int_0^{+\infty} \log \left ( 1 + \frac{q^2}{s^2} \right ) \, \dd s & = |q| \int_0^{+\infty} \frac{\log(1+u^2)}{u^2} \, \dd u \quad  (\text{by the substitution $u = \tfrac{|q|}{s}$} ) \\
       & = 2 |q| \int_0^{+\infty} \frac{1}{1+u^2} \, \dd u = \pi |q| \quad (\text{integrating by parts)}\,.
   \end{align*}
  We deduce the upper bound on $c_d(\alpha)$. 
  On the other hand, denote by $g_{(\omega,s)}(v)$ the function
  \begin{align*}
      v \longmapsto \frac{1}{2} \, \log \left ( 1 +\frac{(\omega \cdot v)^2}{s^2} \right ) \, ,
  \end{align*}
 so that one has
  \begin{align*}
      \frac{1}{\alpha} \, \log \left ( \int_{[0,1]^d} \left ( 1+ \frac{(\omega \cdot v )^2}{s^2} \right )^{\frac{\alpha}{2}} \, \dd v \right ) =  \frac{1}{\alpha} \, \log \left ( \int_{[0,1]^d} e^{\alpha g_{(\omega,s)}(v)} \, \dd v \right ) \, .
  \end{align*}
 Using a Taylor--Laplace expansion of the exponential at $0$, we have
  \begin{align}\label{eq:taylor-laplace-exp}
      \forall z \in \R, \quad e^{z} = 1 + z + z^2 \int_0^1 (1-t)e^{tz} \, \dd t \, .
  \end{align}
  Since, for almost every $(\omega, s)$, the function $g_{(\omega,s)}$ is continuous on the compact set $[0,1]^d$, using \eqref{eq:taylor-laplace-exp} we obtain
  \begin{align*}
       \int_{[0,1]^d} e^{\alpha g_{(\omega,s)}(v)} \, \dd v = 1 + \alpha \int_{[0,1]^d} g_{(\omega,s)}(v) \, \dd v + o(\alpha) \, , \quad \text{ as } \alpha \to 0 \,.
  \end{align*}
  Hence, for almost every $(\omega, s)$, 
  \begin{align*}
       \frac{1}{\alpha} \, \log \left ( \int_{[0,1]^d} e^{\alpha g_{(\omega,s)}(v)} \, \dd v \right )  \; \xrightarrow[\alpha \, \rightarrow \, 0]{} \; \frac{1}{2} \, \int_{[0,1]^d} \log \left ( 1 + \frac{(\omega \cdot v)^2}{s^2} \right )\, \dd v\, .
  \end{align*}
  Using the dominated convergence theorem, we deduce 
  \begin{align*}
      \underset{\alpha \, \rightarrow \, 0}{\lim} \, K_d(\alpha) = \frac{1}{2} \, \int_{\mathbb{S}^{d-1}} \int_0^{+\infty} \int_{[0,1]^d} \log \left ( 1 + \frac{(\omega \cdot v)^2}{s^2} \right )\, \dd v \, \dd s \, \dd \omega \, .
  \end{align*}
  Moreover, one has
  \begin{eqnarray*}
     && \int_{\mathbb{S}^{d-1}} \int_0^{+\infty} \int_{[0,1]^d} \log \left ( 1 + \frac{(\omega \cdot v)^2}{s^2} \right )\, \dd v \, \dd s \, \dd \omega \\ \\
     && = \int_{[0,1]^d} \int_{\mathbb{S}^{d-1}}  \int_0^{+\infty} \log \left ( 1 + \frac{(\omega \cdot v)^2}{s^2} \right )\, \dd s \, \dd \omega \, \dd v \quad (\text{by Fubini-Tonelli}) \\ \\
     && = \pi \int_{[0,1]^d} \int_{\mathbb{S}^{d-1}}  | \omega \cdot v| \, \dd \omega \, \dd v = \pi \left ( \int_{\mathbb{S}^{d-1}} |\omega_1| \, \dd \omega \right ) \int_{[0,1]^d} \| v \| \, \dd v \quad (\text{by rotational invariance)} \, .
  \end{eqnarray*}
  Since 
  \begin{align*}
      \int_{\mathbb{S}^{d-1}} |\omega_1| \, \dd \omega = \frac{2 \pi^{\frac{d-1}{2}}}{\Gamma \left ( \frac{d+1}{2} \right )} \, ,
  \end{align*}
  we deduce the lower bound for $c_d(\alpha)$.
\end{proof}

\begin{remark}
If we set $d=1$, we get
\begin{align*}
   \forall \alpha \in (0,2], \quad  1 < c_1(\alpha) \leq \frac{2}{\sqrt{3}} \, .
\end{align*}
Indeed, in this case we have
\begin{align*}
    \int_{\mathbb{S}^{d-1}} \left ( \int_{[0,1]^d} (\omega \cdot v)^2 \, \dd v \right )^{\frac{1}{2}} \, \dd \omega = 2\left ( \int_{0}^1 v^2 \, \dd v \right )^{\frac{1}{2}} = \frac{2}{\sqrt{3}} \, .
\end{align*}
\end{remark}
\begin{remark}
    If $(\Omega_1, \ldots, \Omega_{d})$ has the uniform distribution on the sphere $\mathbb{S}^{d-1}$ with $d\geq 2$, then $\Omega_1$ has density 
    \begin{align*}
        x \longmapsto \frac{\Gamma \left ( \frac{d}{2} \right )}{\sqrt{\pi} \,\Gamma\left ( \frac{d-1}{2} \right )} (1-x^2)^{\frac{d-3}{2}} \one_{[-1,1]}(x)
    \end{align*}
    over $\R$ (see, e.g., \cite{Muirhead1982,LV2017}). Hence
    \begin{align*}
        \int_{\mathbb{S}^{d-1}} |\omega_1| \, \dd \omega & = \Vol(\mathbb{S}^{d-1}) \,  \E \left [| \Omega_1| \right ] =  \frac{2\pi^{\frac{d}{2}}}{\Gamma \left ( \frac{d}{2} \right )} \, \frac{\Gamma \left ( \frac{d}{2} \right )}{\sqrt{\pi}\, \Gamma\left ( \frac{d-1}{2} \right )} \, \int_{-1}^1 |x|(1-x^2)^{\frac{d-3}{2}} \, \dd x \\
        & = \frac{4\pi^{\frac{d-1}{2}}}{ \Gamma\left ( \frac{d-1}{2} \right )} \, \int_{0}^1 x(1-x^2)^{\frac{d-3}{2}} \, \dd x = \frac{2\pi^{\frac{d-1}{2}}}{ \Gamma\left ( \frac{d-1}{2} \right )} \, \left [ -\frac{2}{d-1}(1-x^2)^{\frac{d-1}{2}}\right ]_0^1 \\
        & = \frac{4\pi^{\frac{d-1}{2}}}{ (d-1) \, \Gamma\left ( \frac{d-1}{2} \right )} = \frac{2\pi^{\frac{d-1}{2}}}{ \Gamma\left ( \frac{d+1}{2} \right )} \, .
    \end{align*}
    For $d=1$, $\mathbb{S}^0 = \{1,-1\}$ and one has 
    \begin{align*}
        \int_{\mathbb{S}^0} |\omega_1| \, \dd \omega = 1 + |-1| = 2\,.
    \end{align*}
\end{remark}

\begin{remark}
    Note that the arguments used above to prove Proposition \ref{prop:monotony} do not apply to the analogous integral representation of the constant obtained in \cite{LS1968} for Kac polynomials. Consequently, the monotonicity of the constant in that setting remains an open problem.
\end{remark}

\section{Tightness}\label{sec.tightness}
In this section, we prove the tightness in the function space $\mathscr{C}^1(\T^d)$ of a rescaled version of the family of localized processes $\left (g_n(t)\right )_{t\in \T^d}$ under $\mathbb{P}_X$. Let us insist on the fact that establishing such a tightness result without moment assumptions on the random coefficients $a_k,b_k$ is challenging. For example, standard Lamperti-like criteria immediately break down without integrability. The key idea here is to play with different normalizations, depending on the task. 

\medskip

A general proof of the tightness valid in arbitrary dimension is given in Section \ref{ss:tightness_d}. Since the one-dimensional case is considerably simpler, we also provide a separate proof in that setting in the next section.

\medskip
\subsection{Convergence of the normalization}

Before proving the tightness, we introduce the scaling $\sigma_n$ that we will use in the next lemma.

\begin{lemma}
Let $n\geq 1$ be an integer. Then 
    \begin{align*}
   \forall t \in \T^d, \quad  \E_X\left [g_n(t)^2 \right ] = \frac{1}{2\beta_{n^d}^2} \sum_{k\in\Lambda_n^d} a_k^2+b_k^2 \, .
\end{align*}
In particular, the function $t\mapsto \E_X\left [g_n(t)^2 \right ]$ is constant with respect to $t$ and positive almost surely. We denote by $\sigma_n^2$ its value.
\end{lemma}
\begin{proof}
    Using the fact that $\mathrm{Vect}(\cos(k\cdot x), \sin(k \cdot x))$ and $\mathrm{Vect}(\cos( \ell \cdot x), \sin( \ell \cdot x))$ are orthogonal in $L^2(\T^d)$ for $ k,\ell\in \Lambda_n^d$ with $k \neq \ell$,  and that $\cos(k\cdot x) \perp \sin(k\cdot x)$, we have $\mathbb{P}-$almost surely,
\begin{eqnarray*}
    && \sigma_n^2 = \E_X \left [ g_n(t)^2 \right ] =\\
    && \frac{1}{\beta_{n^d}^2}\,\E_X \left [ \left (  \sum_{k\in \Lambda_n^d} a_k \cos \left ( k \cdot X+\frac{k\cdot t}{n} \right) +b_k \sin \left ( k \cdot X+\frac{k \cdot t}{n} \right)\right )^2\right  ] = \frac{1}{2\beta_{n^d}^2}\sum_{k\in \Lambda_n^d} \left  ( a_k^2+b_k^2 \right ).
\end{eqnarray*}
The positivity is a direct consequence of the fact that $a_1$ does not have an atom at $0$.
\end{proof}
Hence, after normalization by $\sigma_n$, the process $g_n(t)$ has unit $L^2$-norm, a property that will be useful in deriving concentration and anti-concentration inequalities. Furthermore, $\sigma_n^2$ can be expressed as a sum of i.i.d. random variables, which allows us to establish its convergence, using the property of the $a_k$. 
\begin{lemma}\label{lemma:conv_sigma}
    Suppose that $(a_k,b_k)_{k\in\Lambda}$ are iid with a symmetric distribution in the domain of attraction of $S_\alpha$, $\alpha \in (0,2)$. Then there exists a sequence $(\beta_{n^d})_{n\geq 1}$ such that $\tfrac{1}{\beta_{n^d}} \left ( \tfrac{1}{2}\sum_{k\in \Lambda_n^d} a_k^2+b_k^2\right )^{\frac{1}{2}}$ converges in distribution under $\P$ to a positive random variable $\zeta_\alpha$.
\end{lemma}
\begin{proof}
    Let $a$ be a symmetric random variable in the domain of attraction of  $S_\alpha$. By Proposition \ref{prop:domain-stable-square}, $a^2$ is in the domain of attraction of $S_{\frac{\alpha}{2}}(1,1,0)$, where $\tfrac{\alpha}{2} <1$, hence there exists a sequence $(\beta_{n^d}^2)_{n\geq 1}$ such that
    \begin{align*}
        \frac{1}{\beta_{n^d}^2}\sum_{k\in \Lambda_n^d} a_k^2+b_k^2 \; \xrightarrow[n\rightarrow +\infty]{\text{law}} \;S_{\frac{\alpha}{2}}(1,1,0) \, ,
    \end{align*}
    where $  \tfrac{2n^{d} L\left (\beta_{n^d} \right )}{\beta_{n^d}^\alpha} \sim \ell_{\alpha/2}^{-1}$. Since $0<\alpha/2<1$, the law $S_{\tfrac{\alpha}{2}}(1,1,0)$
    is a positive strictly stable distribution with no atom at zero (see for instance \cite[p.~15]{ST1994}). Consequently, its square root is well defined and strictly positive almost surely. By the continuous mapping theorem, we deduce
   \begin{align*}
        \frac{1}{\beta_{n^d}} \left ( \frac{1}{2}\sum_{k\in \Lambda_n^d} a_k^2+b_k^2\right )^{1/2} \; \xrightarrow[n\rightarrow +\infty]{\text{law}} \; \zeta_\alpha \, ,
    \end{align*}
    where $\zeta_{\alpha}\sim \tfrac{1}{\sqrt{2}}S_{\frac{\alpha}{2}}(1,1,0)^{1/2}$.
\end{proof}
\noindent For the case $\alpha =2$,  we have the following.
\begin{lemma}\label{lemma:conv_sigma_normal}
    Suppose that $(a_k,b_k)_{k\in\Lambda}$ are iid with a symmetric distribution in the domain of attraction of $\mathcal{N}(0,1)$. Then there exists a sequence $(\beta_{n^d})_{n\geq 1}$ such that $\tfrac{1}{\beta_{n^d}} \left ( \tfrac{1}{2}\sum_{k\in \Lambda_n^d} a_k^2+b_k^2\right )^{1/2}$ converges in probability under $\P$ to 1.
\end{lemma}
\begin{proof}
By Proposition \ref{prop:relative-stability-normal}, there exists a sequence $(\beta_{n^d}^2)_{n \geq 1}$ such that 
\begin{align*}
    \frac{1}{\beta^2_{n^d}} \sum_{k\in \Lambda_n^d} a_k^2 \; \xrightarrow[n \to +\infty]{\P} \; 1 \, .
\end{align*}
From that, we deduce
\begin{align}\label{aux:scaling-conv-normal}
    \frac{1}{2\beta^2_{n^d}} \sum_{k\in \Lambda_n^d} a_k^2 + b_k^2\; \xrightarrow[n \to +\infty]{\P} \; 1 \, .
\end{align}
Taking the square root in \eqref{aux:scaling-conv-normal} leads to the result.
\end{proof}

\begin{remark}\label{rmk:norm}
Let $(A_n)_{n\geq 1}$ denote the normalizing sequence appearing in \eqref{eq:domain-stable}, associated with the symmetric stable distribution $S_\alpha(1,0,0)$. By Lemma \ref{lemma:funct_charac_stable}, for $\alpha\in(0,2)$, one has
\begin{equation*}
    \frac{nL(A_n)}{A_n^\alpha}
    \xrightarrow[n\to+\infty]{}
    \ell_\alpha^{-1}\, .
\end{equation*}
Consequently, by the slow variation of $L$ and by \cite[Theorem 8.3.1]{BGT1987}, one may choose
\begin{align*}
     \beta_n := \left(\frac{2\ell_{\alpha/2}}{\ell_\alpha}\right)^{1/\alpha}A_n \, .
\end{align*}
Indeed, with this choice,
\begin{align*}
    \frac{2n^dL(\beta_{n^d})}{\beta_{n^d}^\alpha}
    &= 2\frac{n^dL(A_{n^d})}{A_{n^d}^\alpha}
    \frac{L(\beta_{n^d})}{L(A_{n^d})}
    \frac{A_{n^d}^\alpha}{\beta_{n^d}^\alpha} \xrightarrow[n\to+\infty]{}
    \frac{1}{\ell_{\alpha/2}} \,,
\end{align*}
Similarly, when $\alpha=2$, Lemma \ref{lemma:funct_charac_normal} and Proposition \ref{prop:domain-stable-square} allow us to choose $\beta_n=\sqrt{2}\,A_n$.

In particular, for every $\alpha\in(0,2]$, one may choose
\begin{align*}
    \beta_n = \left(\frac{2}{\kappa_\alpha}\right)^{1/\alpha}A_n \, ,
\end{align*}
where $\kappa_\alpha$ is the constant appearing in Proposition \ref{prop:fdd_conv}.
\end{remark}

% In the rest of the article, we will choose $(\beta_{n^d})_{n\geq 1}$ as a sequence given by Lemma \ref{lemma:conv_sigma}, in the case $\alpha \in (0,2)$, and by Lemma \ref{lemma:conv_sigma_normal}, in the case $\alpha =2$.

\subsection{Tightness in dimension one}
In this section, we establish the tightness of the family of distributions $\left ( \sigma_n^{-1}g_n(t) \right )_{t \in [0,2\pi]}$ under $\mathbb{P}_X$, in the $\mathscr{C}^1$-topology. This tightness actually holds in the $\mathscr{C}^\infty$-topology.

\begin{proposition}
Almost surely with respect to the probability $\mathbb{P}$, the family of distributions under $\mathbb{P}_X$ of $\left ( \sigma_n^{-1}g_n(t) \right )_{t \in [0,2\pi]}$ for $n \geq1$ is tight with respect to the $\mathscr{C}^1$-topology on $\mathscr{C}^1([0,2\pi])$.
\end{proposition}
\begin{proof}
By Theorem 1 and Remark 1 of \cite{RS2001}, in order to establish the tightness in the $\mathscr{C}^1$ topology of the family $\left (\sigma_n^{-1}g_n(t) \right )_{t \in [0,2\pi]}$, it is sufficient to establish some Lamperti-type criteria for both $\sigma_n^{-2} \E_X\left[  |g_n(t)-g_n(s)|^2\right]$ and $\sigma_n^{-2} \E_X\left[  |g_n'(t)-g_n'(s)|^2\right]$.
For every $1\leq k \leq n$, one has
\[
\mathbb E_X\left[\left(\cos \left(kX+ \frac{kt}{n}\right) -\cos\left(kX+ \frac{ks}{n}\right)\right)^2\right] =2 \sin \left(\frac{k(t-s)}{2n}\right)^2,
\]
and 
\[
\mathbb E_X\left[\left(\sin \left(kX+ \frac{kt}{n}\right) -\sin\left(kX+ \frac{ks}{n}\right)\right)^2\right] =2 \sin \left(\frac{k(t-s)}{2n}\right)^2.
\]
Thus, using again the property of orthogonality of the cosine and sine functions on $L^2([0,2\pi])$, we have
\begin{eqnarray*}
   && \sigma_n^{-2} \E_X \left [ |g_n(t)-g_n(s) |^2 \right ] = \frac{2\sigma_n^{-2}}{\beta_{n^d}^2} \sum_{k=1}^n \left (a_k^2+b_k^2 \right ) \sin \left(\frac{k(t-s)}{2n}\right)^2 \\
   && \leq \frac{\sigma_n^{-2}}{2\beta_{n^d}^2} \sum_{k=1}^n \left (a_k^2+b_k^2 \right ) \left ( \frac{k}{n} \right )^2|t-s|^2 \leq \frac{\sigma_n^{-2}}{2\beta_{n^d}^2} \sum_{k=1}^n \left (a_k^2+b_k^2 \right ) |t-s|^2 = |t-s|^2,
\end{eqnarray*}
since $|\sin(x) \leq |x|$ and $\frac{k}{n} \leq 1$. Using similar computations, we get also
\begin{align*}
    \sigma_n^{-2} \E_X \left [ |g_n'(t)-g_n'(s) |^2 \right ] = \frac{2\sigma_n^{-2}}{\beta_{n^d}^2}\sum_{k=1}^n \left ( \frac{k}{n} \right )^2\left (a_k^2+b_k^2 \right ) \sin \left(\frac{k(t-s)}{2n}\right)^2 \leq |t-s|^2.
\end{align*}
\end{proof}

\subsection{The multidimensional case}\label{ss:tightness_d}
In this section, we prove the tightness of the process $(\sigma_n^{-1} g_n(t))_{t\in\T^d}$ under $\P_X$, in the $\mathscr{C}^1(\T^d)$, for arbitrary $d\geq 1$. One can also adapts the arguments to prove the tightness in the $\mathscr{C}^\infty$-topology.

\medskip

We begin by recalling several preliminary results that will be used throughout the proof.
\subsubsection{Preliminary results}\label{sec.prelim-sobol}
In this section, we prove an auxiliary lemma that we will use to control the tails of the family of distributions. More precisely, we show that the family of $L^2((\Omega, \mathbb{P}_X), H^m(\T^d))$-norm of $(\sigma_n^{-1}g_n)_{n\in\N}$ is bounded, $\mathbb{P}$-almost surely. 

\begin{lemma}\label{lemma:controle_sobolev_gn}
    Let $m$ be a positive integer. Then, 
    \begin{align}\label{ineq:controle_sobolev_norm_gn}
        \forall n \in \N_{\geq 1}, \quad \sigma_n^{-2} \,\E_X \left [ \| g_n \|^2_{H^{m}(\T^d)} \right ] \leq (2\pi)^d \binom{m+d}{m} \, .
    \end{align}
\end{lemma}
\begin{proof}
    Using the orthogonality of the spaces $\mathrm{Vect}(\cos(k\cdot x), \sin(k\cdot x))$ and $\mathrm{Vect}(\cos( \ell \cdot  x), \sin( \ell \cdot x))$  in $L^2(\T^d)$ for $1\leq k,\ell \leq n$ with $k \neq \ell$,  and also the orthogonality between $\cos(k \cdot x)$ and $\sin(k \cdot x)$, we get
\begin{align*}
   \forall \alpha \in \N^d, \quad  \E_X \left [ \|\partial^\alpha_t g_n \|_{L^2(\T^d)}^2 \right ] =  \int_{\T^d} \E_X \left [ \partial^\alpha_t g_n(t)^2 \right ] \, \dd t  = \frac{(2\pi)^d}{2\beta_{n^d}^2}\sum_{k\in \Lambda_n^d} \frac{k^{2\alpha}}{n^{2|\alpha|}} \left (a_k^2+b_k^2 \right ) \,,
\end{align*}
where $k^\alpha := k_1^{\alpha_1}\cdots k_d^{\alpha_d}$ and $|\alpha| = \sum_{i=1}^d \alpha_i$. It follows that 
\begin{align}\label{ineq:L2_bound_aux}
    \forall \alpha \in \N^d, \quad  \sigma^{-2}_n\E_X \left [ \|\partial^\alpha_t g_n \|_{L^2(\T^d)}^2 \right ] = \frac{(2\pi)^d}{2 \sigma_n^2\beta_{n^d}^2}\sum_{k\in \Lambda_n^d} \frac{k^{2\alpha}}{n^{2|\alpha|}} \left (a_k^2+b_k^2 \right ) \leq (2\pi)^d\,,
\end{align}
since $k^{2\alpha} \leq n^{2|\alpha|}$. Thus, using \eqref{ineq:L2_bound_aux}, we obtain the following bound
\begin{align*}
    \sigma^{-2}_n\E_X \left [ \|g_n\|_{H^{m}(\T^d)}^2 \right ] = \sum_{|\alpha| \leq m} \, \sigma^{-2}_n\E_X \left [ \| \partial_t^\alpha g_n \|^2_{L^2(\T^d)} \right ] \leq (2\pi)^d \binom{m+d}{m}\,.
\end{align*}
\end{proof}
Finally, we end this section by stating the following Sobolev embedding theorem, from \cite{Aubin1998}, that we will use later.
\begin{theorem}[Theorem 2.20, \cite{Aubin1998}]\label{thm:sobolev_embedding_torus}
Let $m$ be a positive integer. If $(m-r-\nu)/d \geq 1/2$, for some $r \in \N$ and $\nu \in ]0,1[$, then the Sobolev space $H^{m} (\T^d )$ injects itself continuously into $\mathscr{C}^{r,\nu} (\T^d  )$. As a consequence, there exists a constant $C = C(m,r,\nu)>0$ such that
\begin{align*}
\|.\|_{\mathscr{C}^{r,\nu}(\T^d)}\; \leq \; C \,\|.\|_{H^{m}(\T^d)}.
\end{align*}
\end{theorem}
\subsubsection{Tightness in arbitrary dimension}
Since, for $d>1$, the one-dimensional argument based on the estimate
\[
\sigma_n^{-2}\,\E_X\left [ |g_n(t)-g_n(s)|^2 \right ]
\]
cannot be generalized to a bound of the form $|t-s|^{d+\varepsilon}$ required by the Lamperti-type criterion of \cite{RS2001}, we adopt a different approach to establish tightness of the family $\left (\sigma_n^{-1}g_n(t) \right )_{t\in \T^d}$ in the $\mathscr{C}^1$-topology on $\mathscr{C}^1(\T^d)$. More precisely, we control the probabilities
\begin{align*}
\mathbb{P}( \omega_n(\delta) >\varepsilon )\,, \quad \mathbb{P}( \omega_n^{(j)}(\delta)>\varepsilon)\,, \quad 1\leq j \leq d\,,
\end{align*}
for fixed $\delta>0$ and $\varepsilon >0$, where
\[
\omega_n(\delta) := \sigma_n^{-1}\underset{|t-s| \leq \delta}{\sup}  |g_n(t)-g_n(s)|\,, \quad \omega^{(j)}_n(\delta) := \sigma_n^{-1}\underset{|t-s| \leq \delta}{\sup}  |\partial_{j}g_n(t)-\partial_j g_n(s)| \, .
\]
This is the content of the next lemma. Since the arguments for $\omega_n(\delta)$ and $\omega_n^{(j)}(\delta)$ are essentially identical, we only present the proof for $\omega_n(\delta)$.

\begin{lemma}\label{lemma:control_wndelta}
    There exist a constant $C_d>0$ such that 
\begin{align*}
   \forall j \in \lbrace 0, \ldots,d \rbrace,\; \forall \varepsilon>0, \; \forall n \in \N_{\geq 1}, \; \forall \delta >0, \quad  \mathbb{P}_X( \omega^{(j)}_n(\delta)>\varepsilon ) \leq  \frac{\delta^2}{\varepsilon^2}C_d\,.
\end{align*}
where $\omega_n^{(0)}(\delta):= \omega_n(\delta)$.
\end{lemma}
\begin{proof}
    Fix $n \in \N_{\geq 1}$, $\delta>0$ and $\varepsilon >0$. By Markov's inequality, one has
\begin{align}\label{ineq:markov_ineq}
     \mathbb{P}_X( \omega_n(\delta)>\varepsilon ) \leq \frac{\E_X \left [ \omega_n(\delta)^2 \right ]}{\varepsilon^2}\,.
\end{align}
By the mean value theorem, we have
\begin{align}\label{ineq:mean_value}
    \omega_n(\delta) = \sigma_n^{-1}\underset{\|t-s\| \leq \delta}{\sup} \, |g_n(t)-g_n(s)| \leq \sigma_n^{-1}\| \nabla g_n \|_{\infty} \|t-s\| \leq \delta\,\sigma_n^{-1}\|g_n\|_{\mathscr{C}^{1,\frac{1}{2}}( \T^d  )}\,.
\end{align}
Set $m := \lfloor\frac{d+3}{2} \rfloor +1$. Then $m$ is a positive integer verifying
\begin{align*}
    \frac{\left ( m -1-\frac{1}{2} \right )}{d} \geq \frac{1}{2} \; \Leftrightarrow \;  m \geq \frac{d+3}{2}\,,
\end{align*}
hence, by Sobolev's embedding Theorem \ref{thm:sobolev_embedding_torus}, there exists a constant $\tilde{C}_d>0$ such that
\begin{align}\label{ineq:sobolev_thm}
\|g_n\|_{\mathscr{C}^{1,\frac{1}{2}}(\T^d)} \leq \tilde{C}_d \,  \|g_n\|_{H^{m}(\T^d)}\,.
\end{align}
Combining \eqref{ineq:mean_value} and \eqref{ineq:sobolev_thm} back into \eqref{ineq:markov_ineq} yields then
\begin{align}\label{ineq:controle_aux}
    \mathbb{P}_X( \omega_n(\delta)>\varepsilon )\leq \frac{\tilde{C}_d^2\delta^2}{\varepsilon^2}\, \sigma_n^{-2}\E_X\left [\|g_n\|_{H^{m}(\T^d)}^2\right ].
\end{align}
Combining \eqref{ineq:controle_sobolev_norm_gn} and \eqref{ineq:controle_aux} therefore leads to
\begin{align*}
     \mathbb{P}_X( \omega_n(\delta)>\varepsilon )\leq \frac{\tilde{C}_d^2\delta^2}{\varepsilon^2}(2\pi)^d \binom{m+d}{m} =  \frac{\delta^2}{\varepsilon^2}C_d\,,
\end{align*}
where $C_d := \tilde{C}_d^2(2\pi)^d \binom{m+d}{m}$.
\end{proof}

\begin{proposition}\label{prop:tightness_dimension_d}
Almost surely with respect to the probability $\mathbb{P}$, the family of distributions under $\mathbb{P}_X$ of $\left ( \sigma_n^{-1}g_n(t) \right )_{t \in \T^d}$ for $n \geq1$ is tight with respect to the $\mathscr{C}^1$-topology on $\mathscr{C}^1(\T^d)$.
\end{proposition}
\begin{proof}
    By Lemma \ref{lemma:control_wndelta}, we have, $\mathbb{P}$-almost surely,
    \begin{align*}
        \forall j \in \lbrace 1, \ldots,d \rbrace, \; \forall \varepsilon >0, \quad \underset{\delta \rightarrow 0}{\lim} \underset{n}{\sup} \, \mathbb{P}_X  ( \omega^{(j)}(\delta) >\varepsilon  )=0.
    \end{align*}
    Adding the following control, obtained by Markov's inequality,
     \begin{align*}
        \forall \eta >0, \quad \mathbb{P}_X \left ( \sigma^{-1}_n | g_n(0)| > \eta \right ) \leq \frac{\E_X \left [ g_n(0)^2 \right ]}{\eta^2\sigma_n^2} = \frac{1}{\eta^2} \, ,
    \end{align*}
    and similarly, for all $j\in\{1,\ldots,d\}$,
    \begin{align*}
        \forall \eta >0, \quad \mathbb{P}_X \left ( \sigma^{-1}_n |\partial_j g_n(0)| > \eta \right ) \leq \frac{\E_X \left [ (\partial_j g_n(0) )^2 \right ]}{\eta^2\sigma_n^2} \leq \frac{1}{\eta^2} \, ,
    \end{align*}
    we deduce the tightness by \cite[Theorem 7.3]{Billingsley1999}.
\end{proof}

\subsection{Convergence of the nodal volume}
In this section, we first prove the tightness of the family of distribution $(g_n(t))_{t\in\T^d}$ under $\P\otimes\P_X$ in the $\mathscr{C}^1$-topology. Then, we deduce the convergence of the associated nodal volumes.

\begin{proposition}\label{prop:tightness_final}
    The family of distributions $(g_n(t))_{t\in \T^d}$ is tight under $\P\otimes \P_X$ with respect to the $\mathscr{C}^1$-topology on $\mathscr{C}^1(\T^d)$.
\end{proposition}
\begin{proof}

By Lemmas \ref{lemma:conv_sigma} and \ref{lemma:conv_sigma_normal} above, the sequence $(\sigma_n)_{n\geq 1}$ converges in distribution under $\P$, and is therefore tight. Since $\sigma_n$ is deterministic under $\P_X$, it follows that $(\sigma_n)_{n\geq 1}$ is also tight under the product measure $\P\otimes\P_X$.
On the other hand, Proposition \ref{prop:tightness_dimension_d} yields the tightness of $(\sigma_n^{-1}g_n)_{n\geq 1}$ in $\mathscr{C}^1(\T^d)$ under $\P\otimes\P_X$. Consequently, the sequence
\begin{align*}
\left(\sigma_n,\sigma_n^{-1}g_n\right)_{n\geq 1}
\end{align*}
is tight in the product space $\mathbb{R}\times\mathscr{C}^1(\T^d)$.
Finally, consider the multiplication map
\begin{align*}
\Phi:\mathbb{R}\times\mathscr{C}^1(\T^d)\longrightarrow \mathscr{C}^1(\T^d),
\qquad
\Phi(a,f)=af.
\end{align*}
Since $\Phi$ is continuous, the image of a tight family under $\Phi$ is tight. Therefore,
\begin{align*}
g_n=\Phi\bigl(\sigma_n,\sigma_n^{-1}g_n\bigr)
\end{align*}
defines a tight sequence in $\mathscr{C}^1(\T^d)$ under $\P\otimes\P_X$.

\end{proof}

Combining Proposition \ref{prop:tightness_final} with the convergence results of Section \ref{sec.clt}, we obtain the following two corollaries. In particular, we use the well-known continuity of the zero-counting functional for the $\mathscr{C}^1$-topology in a neighborhood of any non-degenerate function (see, e.g., \cite{AW2009,RS2001}).

\begin{corollary}\label{cor:functional_conv}
    Under $\P\otimes \P_X$, the sequence of processes $(g_n)_{n\geq 1}$ converges in distribution to the non-degenerate process $g_{\infty,\,\alpha}$, with respect to the $\mathscr{C}^1$-topology on $\mathscr{C}^1(\T^d)$.
\end{corollary}

\begin{corollary}\label{cor:nodal_vol_conv}
    Under $\P\otimes\P_X$, the following convergence in distribution holds:
\begin{align*}
    \mathcal{H}^{d-1}( \{ g_n=0 \}) \; \xrightarrow[n\rightarrow+\infty]{\mathrm{law}} \; \mathcal{H}^{d-1}( \{ g_{\infty, \, \alpha}=0 \}) \, .
\end{align*}

\end{corollary}

\section{Moment estimates}\label{sec.moment}
In this section, we first establish logarithmic moment estimates under $\mathbb{P}_{X}$ for a suitably normalized version of $f_n(X)$. We then use these estimates to derive moment bounds under $\P \otimes \P_X$ for the number of zeros $\mathcal{N}(g_n,[0,2\pi])$ and, in higher dimensions, for the nodal volume $\mathcal{H}^{d-1}(\lbrace{g_n=0}\rbrace )$. These bounds will allow us to establish uniform integrability.

\medskip

To prove the existence of logarithmic moments, we use a result of Nazarov, Nishry and Sodin \cite{NNS2013}, following the strategy developed in \cite{AP2021}. However, the argument is considerably simpler in our setting, since the random trigonometric polynomials under consideration have unit variance.

\medskip 

A difficulty arises from the fact that $f_n(X)$ cannot be expressed as an exponential sum with symmetric coefficients, so that Corollary 2.2 of \cite{NNS2013} is not directly applicable. However, this issue is easily resolved by establishing that Theorem 2.1 of \cite{NNS2013} continues to hold for our trigonometric setting. Since the original proof adapts almost verbatim, we only highlight the minor modifications required in Appendix \ref{s:nns_proof}.

\subsection{Logarithmic moments}\label{sec.logint}

The next proposition concerns the expected logarithmic moments of $f_n(X)$ under $\P \otimes \P_X$. It follows directly from Corollary \ref{cor:nns_log_moment}. The same argument can also be found in \cite[Lemma 4]{AP2021} in the one-dimensional case.

\begin{proposition}\label{proposition:log_moment}
Suppose that the random variables $(a_k,b_k)_{k\in \N^d}$ are independent and identically distributed with a symmetric distribution. Then, for all integer $p\geq1$, there exists a constant $K_{p}$ such that uniformly in $n\geq 1$
\begin{equation}\label{ineq:log_moment}
\E \left [ \E_{X} \left[ \left| \log \left ( |\sigma_n^{-1}f_n(X)| \right )\right|^p\right] \right ] \leq K_{p}.
\end{equation}
\end{proposition}

\begin{proof}
    Let $(\Omega_{\varepsilon,\eta,\tau}, \mathcal{A}_{\varepsilon,\eta,\tau}, \mathbb{P}_{\varepsilon,\eta,\tau})$ be a probability space supporting a family of independent random variables $(\varepsilon_k,\eta_k,\tau_k)_{k\in\mathbb{ N}^d}$, where $\varepsilon_k$ and $\eta_k$ are Rademacher random variables, while $\tau_k$ is Bernoulli.  Consider the random vector $(\widetilde{a}_k,\widetilde{b}_k)$ defined for $k \in \N^d$ by
    \begin{align*}
        (\widetilde{a}_k,\widetilde{b}_k) := \begin{cases}
            (\varepsilon_ka_k, \eta_kb_k) & \text{ when } \tau_k=1 \, ,\\
            (\eta_kb_k, \varepsilon_ka_k)  & \text{ when } \tau_k=0 \, .
        \end{cases}
    \end{align*}
    Then, $(a_k,b_k)_{k\in\N^d})$ and $(\widetilde{a}_k,\widetilde{b}_k)_{k\in \N^d}$ have the same distribution under $\P$ and $
    \P\otimes\P_{\varepsilon,\eta,\tau}$, respectively. Corollary~\ref{cor:nns_log_moment} applied to
    \begin{eqnarray*}
       &&\widetilde{f}_n(x)  := \frac{1}{\beta_{n^d}}\sum_{k\in\Lambda_n^d} \widetilde{a}_k \cos(k \cdot x) + \widetilde{b}_k \sin(k \cdot x) \\
       && = \frac{1}{\beta_{n^d}}\sum_{k\in\Lambda_n^d} \varepsilon_k a_k \bigl ( \tau_k \cos(k \cdot x) +(1-\tau_k)\sin(k\cdot x) \bigr )+ \eta_k b_k \bigl( \tau_k \sin(k \cdot x) + (1-\tau_k)\cos(k\cdot x) \bigr ) \,,
    \end{eqnarray*}
yields that for every $p>1$, there exists a deterministic constant $K_p>0$ such that
\begin{align*}
    \E_{\varepsilon,\eta,\tau} \left [ \E_X \left [ \left |\log \left |\frac{\widetilde{f}_n(X)}{\sigma_n} \right | \right |^p\right ] \right ] \leq K_p\,,
\end{align*}
 $\P$-almost surely. Therefore, taking the expectation with respect to $\P$, by the equality in distribution between $(\widetilde{a}_k,\widetilde{b}_k)_{k\in\N^d}$ under $\P\otimes\P_{\varepsilon,\eta,\tau}$ and $(a_k,b_k)_{k\in\N^d}$ under $\P$, we obtain
\begin{align*}
    \E \left [ \E_X \left [ \left |\log \left |\sigma_n^{-1} f_n(X) \right | \right |^p\right ] \right ] \leq K_p\,.
\end{align*}
\end{proof}

\begin{remark}\label{rmk:true_n}
    The same result holds for the family $\left ( \sigma^{-1}_n f_n\left (X+\tfrac{v}{n} \right ) \right )_{n\geq 1}$, by invariance of the uniform measure on $\T^d$. Indeed, we have
    \begin{eqnarray*}
        && \E \left [ \E_X \left [ \left |\log \left |\sigma_n^{-1} f_n(X+\tfrac{v}{n}) \right | \right |^p\right ] \right ] = \int_\Omega \int_{\T^d} \left |\log \left |\sigma_n^{-1} f_n(x+\tfrac{v}{n}) \right | \right |^p\, \P_X(\dd x) \, \P(\dd \omega) \\
        && = \int_\Omega \int_{\T^d} \left |\log \left |\sigma_n^{-1} f_n(x) \right | \right |^p\, \P_X(\dd x) \, \P(\dd \omega) = \E \left [ \E_X \left [ \left |\log \left |\sigma_n^{-1} f_n(X) \right | \right |^p\right ] \right ] \, .
    \end{eqnarray*}
\end{remark}

\subsection{Uniform moment bound in dimension one}\label{ssec.moment_1}
Here we suppose that $d=1$. Based on the work already done in \cite{AP2021}, using the logarithmic estimates from Section \ref{sec.logint}, we prove the following result.
\begin{proposition}\label{prop:moment_1}
For all integer $p\geq 1$, we have 
\[
\sup_{n \geq 1}\, \mathbb \E \left [ \E_X \left[ |\mathcal N(g_n,[0,2\pi])|^p\right]\right ]< +\infty \, .
\]
\end{proposition}
\begin{proof}
Let us fix an integer $p \geq 1$. We first write
\begin{align*}
\mathbb E_X \left[ |\mathcal N(g_n,[0,2\pi])|^p\right] & =p \int_0^{+\infty} s^{p-1} \mathbb P_X \left(\mathcal N(g_n,[0,2\pi])>s  \right)\, \dd s \\
& = p \int_0^{+\infty} s^{p-1} \mathbb{P}_X \left(\mathcal N(\sigma_n^{-1}g_n,[0,2\pi])>s  \right) \dd s \, .
\end{align*}
By iterating Rolle Lemma $\lfloor s \rfloor$ times, see for example p.19 of \cite{APP2018}, the last probability can then be upper bounded as follows
\[
\mathbb P_X \left(\mathcal N(\sigma_n^{-1}g_n,[0,2\pi])>s  \right)  \leq \mathbb P_X \left(|\sigma_n^{-1}g_n(0)| \leq \frac{(2\pi)^{\lfloor s \rfloor}}{\lfloor s \rfloor !}\|\sigma_n^{-1}g_n^{(\lfloor s \rfloor)}\|_{\infty}\right),
\]
so that for any $R>0$
\begin{equation}\label{eq.bornprob0}
\mathbb{P}_X \left(\mathcal N(\sigma_n^{-1}g_n,[0,2\pi])>s  \right)  \leq \mathbb{P}_X \left(|\sigma_n^{-1}g_n(0)| \leq \frac{(2\pi)^{\lfloor s \rfloor}R}{\lfloor s \rfloor !} \right)+ \mathbb{P}_X \left( ||\sigma_n^{-1}g_n^{(\lfloor s \rfloor)}||_{\infty}>R\right).
\end{equation}
Applying Markov inequality, we get
\[
\mathbb P_X \left( ||\sigma_n^{-1}g_n^{(\lfloor s \rfloor)}||_{\infty}>R\right) \leq \frac{1}{R^2} \times \mathbb E_X \left[ ||\sigma_n^{-1}g_n^{(\lfloor s \rfloor)}||_{\infty}^2 \right].
\]
Now, comparing the uniform norm with Sobolev norms, see Lemma 5.15 p.107 of \cite{Adams1975}, if $|| \cdot ||_{2}$ denotes the standard $L^2$ norm in $L^2([0,2\pi])$, there exists a universal constant $C>0$ such that 
\[
\E_X \left[ \|\sigma_n^{-1}g_n^{(\lfloor s \rfloor)}\|_{\infty}^2 \right]  \leq C \left( \E_X \left[   \|\sigma_n^{-1}g_n^{(\lfloor s \rfloor)}\|_{2}^2\right] +\E_X \left[   \|\sigma_n^{-1}g_n^{(\lfloor s \rfloor+1)}\|_{2}^2 \right] \right).
\]
But for any integer $\ell$, we have 
\[
 \E_X \left[   \|\sigma_n^{-1} g_n^{( \ell )}\|_{2}^2\right] = \frac{1}{2\sigma_n^2\beta_n^2} \sum_{k=1}^n \left(\frac{k}{n}\right)^{2\ell} \left( a_k^2+b_k^2\right) \leq \frac{1}{2\sigma_n^{2}\beta_n^2} \sum_{k=1}^n \left( a_k^2+b_k^2\right)=1, 
\]
hence 
\[
\mathbb{P}_X \left( \|\sigma_n^{-1}g_n^{(\lfloor s \rfloor)}\|_{\infty}>R\right) \leq  \frac{2C}{R^2}.
\]
Let us now choose $R=R(s)$ of the form $R(s):=(1+|s|)^p$ to get that 
\begin{equation}\label{eq.bornprob1}
\sup_{n \geq 1}\mathbb{P}_X \left( \|\sigma_n^{-1}g_n^{(\lfloor s \rfloor)}||_{\infty}>(1+|s|)^p\right) \leq \frac{2C}{(1+|s|)^{2p}}.
\end{equation}
Now, for $s$ large enough we have then $\frac{(2\pi)^{\lfloor s \rfloor}R(s)}{\lfloor s \rfloor !}<1$, and by Proposition \ref{proposition:log_moment}, uniformly in $n$ and for all integer $q \geq 1$, we have  
\begin{eqnarray*}
&&\P \otimes \mathbb{P}_X \left(|\sigma_n^{-1}g_n(0)| \leq \tfrac{(2\pi)^{\lfloor s \rfloor}R(s)}{\lfloor s \rfloor !} \right) 
 = \P \otimes \mathbb{P}_X \left(\left| \log \left( |\sigma_n^{-1}f_n(X)| \right)\right|  \geq \left| \log\left( \tfrac{(2\pi)^{\lfloor s \rfloor}R(s)}{\lfloor s \rfloor !} \right) \right|\right)\\
\\
&& \leq \displaystyle{ \frac{\E \left [ \E_X \left[\left| \log \left( |\sigma_n^{-1}f_n(X)| \right)\right|^q \right]\right ]}{\left| \log\left( \tfrac{(2\pi)^{\lfloor s \rfloor}R(s)}{\lfloor s \rfloor !} \right) \right|^q} \leq  \frac{K_q}{\left| \log\left( \tfrac{(2\pi)^{\lfloor s \rfloor}R(s)}{\lfloor s \rfloor !} \right) \right|^q}}, 
\end{eqnarray*}
that is, for all  $q \geq 1$, for $s$ large enough
\begin{equation}\label{eq.bornprob2}
\sup_{n \geq 1} \, \P \otimes \mathbb{P}_X \left(|\sigma_n^{-1}g_n(0)| \leq \frac{(2\pi)^{\lfloor s \rfloor}R(s)}{\lfloor s \rfloor !} \right)= O \left( \left| \frac{1}{\lfloor s \rfloor \log \left \lfloor s \rfloor\right)}\right|^q \right).
\end{equation}
Choosing $q>p$ and combining Equations \eqref{eq.bornprob0}, \eqref{eq.bornprob1} and \eqref{eq.bornprob2}, we thus get 
 \[
 \sup_{n \geq 1} \int_0^{+\infty} s^{p-1} \P\otimes \mathbb P_X \left(\mathcal N(g_n,[0,2\pi])>s  \right) \,\dd s <+\infty \, ,
 \]
 hence the result.
\end{proof}

\subsection{The multivariate case}
In this section, we adapt the proof of \cite[Proposition 4, Section 3.2]{APP2018} to the dimension $d$.

\subsubsection{Geometric considerations}
In this first subsection, we establish a purely geometric result relating the length of a smooth curve contained in the unit square to the number of its intersections with a prescribed family of lines. In the proof of the moment estimates, through the strategy developed in Section \ref{ssec.moment_1}, this result will enable us to reduce the analysis to the restriction of our process along a line, thereby transforming the problem into the study of a one-dimensional function.

The proof relies on the probabilistic method, namely the elementary observation that if a random variable $Y$ satisfies $\E[Y]\geq c$, then there exists at least one realization $\omega$ such that $Y(\omega)\geq c$. Similar ideas have previously been employed in \cite{APP2018} and \cite{Gass2023}.

\begin{theorem}\label{thm:geom_line}
    There exists a constant $\kappa_d>0$ such that for any unit hypercube $Q$ and any $\mathscr{C}^1$-hypersurface $\Sigma$ inside of $Q$ with $\mathcal{H}^{d-1}(\Sigma)=\ell $, one may find a straight line $\mathcal{L}$ such that 
    \begin{enumerate}
        \item[(i)] $\mathcal{L} \cap V(Q) \neq \emptyset$ ;
        \item[(ii)] $\# (\Sigma \cap \mathcal{L} )\geq \kappa_d\, \ell$ ;
    \end{enumerate}
    where $V(Q)$ stands for the set of vertices of $Q$. One can choose $\kappa_d = \tfrac{1}{2d\sqrt{d}}$.
\end{theorem}
\begin{proof}
    Let $P$ be a random point inside $Q$ with uniform distribution. For $v \in V(Q)$, we denote by $L(v,P)$ the affine line that passes through $v$ and $P$. Let $N_v(P)$ be the number of intersections of $\Sigma$ with $L(v,P)$, that is
    \begin{align*}
        N_v(P) := \# \bigl (\Sigma \cap L(v,P) \bigr ).
    \end{align*}
    Finally, denote by $X_\Sigma(P)$ the total number of intersections of lines $L(v,P)$ with $\Sigma$, that is
    \begin{align*}
        X_\Sigma(P) := \sum_{v\in V(Q)} N_v(P)\,.
    \end{align*}
    The goal is to show that $\E[X_\Sigma(P)] \geq \tilde{\kappa}_d \, \ell$, for some $\tilde{\kappa}_d >0$.

    \medskip
    
    \noindent \underline{Step 1}: The cone with apex $v$ over $\Sigma$ (see Figure \ref{fig2:cone}).
    
    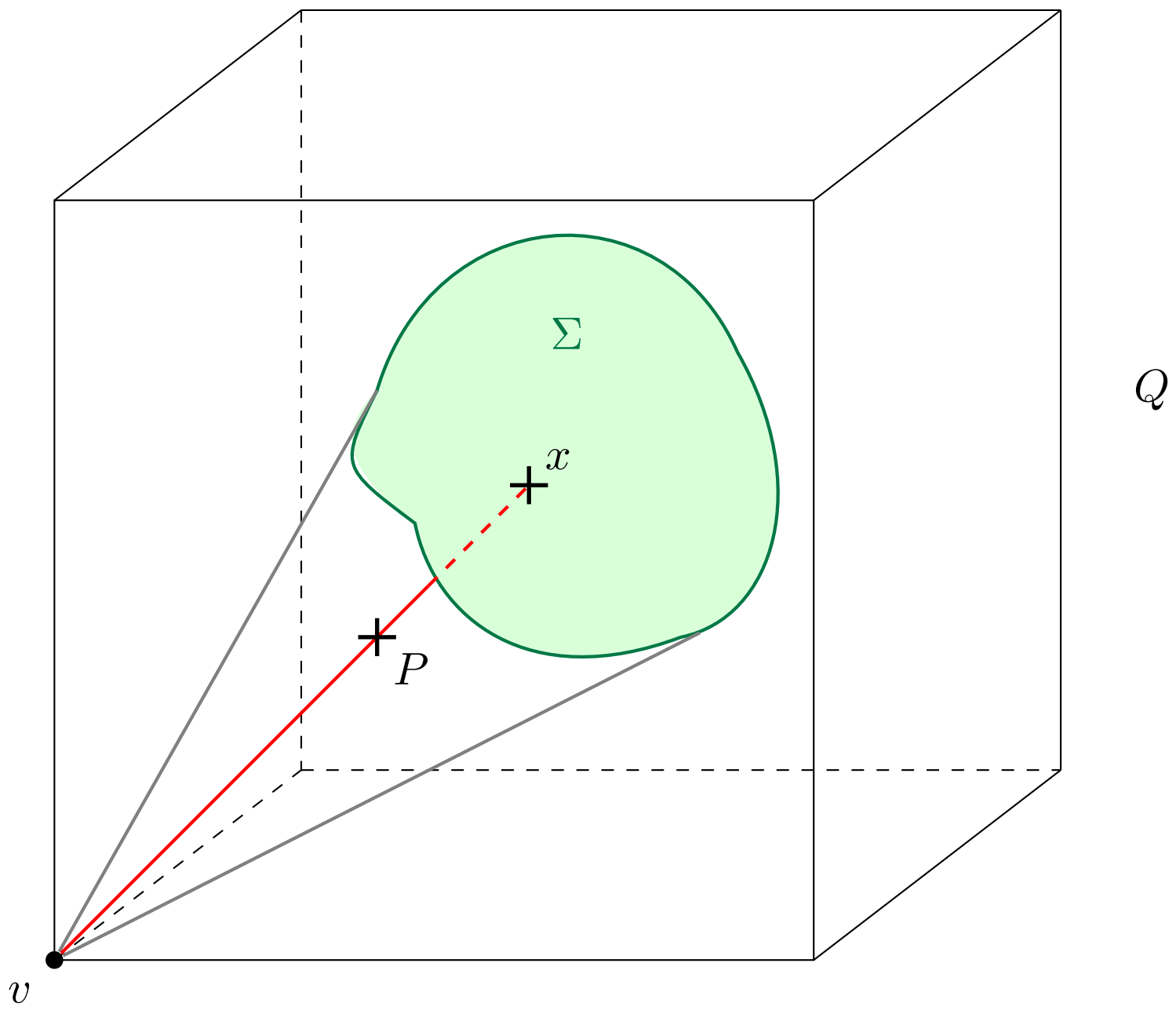
\begin{figure}[ht]
\centering
\begin{tikzpicture}[scale=1.6]

%=========================================
% Cube Q
%=========================================

\coordinate (A) at (0,0);
\coordinate (B) at (4,0);
\coordinate (C) at (4,4);
\coordinate (D) at (0,4);

\coordinate (s) at (1.3,1.0);

\coordinate (A2) at ($(A)+(s)$);
\coordinate (B2) at ($(B)+(s)$);
\coordinate (C2) at ($(C)+(s)$);
\coordinate (D2) at ($(D)+(s)$);

% face avant
\draw (A)--(B)--(C)--(D)--cycle;

% face arrière
\draw (C2)--(D2);
\draw[dashed] (A2)--(B2);
\draw (B2)--(C2);
\draw[dashed] (D2)--(A2);

% arêtes
\draw[dashed] (A)--(A2);
\draw (B)--(B2);
\draw (C)--(C2);
\draw (D)--(D2);

%=========================================
% sommet v
%=========================================

\node[fill=black,circle,inner sep=1.5pt,label=below left:$v$]
(v) at (A) {};

%=========================================
% surface Sigma
%=========================================

\coordinate (S1) at (1.7,3.0);
\coordinate (S2) at (3.4,2.0-0.277);

\fill[green!15]
(1.7,3.0)
.. controls (2.0,4.0) and (3.2,4.1) ..
(3.6,3.2)
.. controls (4.0,2.5) and (3.8,1.8) ..
(3.3,1.7)
.. controls (2.5,1.4) and (2.0,1.8) ..
(1.9,2.3)
.. controls (1.5,2.6) and (1.5,2.8) ..
cycle;

\draw[darkgreen,thick] %green!80!black
(1.7,3.0)
.. controls (2.0,4.0) and (3.2,4.1) ..
(3.6,3.2)
.. controls (4.0,2.5) and (3.8,1.8) ..
(3.3,1.7)
.. controls (2.5,1.4) and (2.0,1.8) ..
(1.9,2.3)
.. controls (1.5,2.6) and (1.5,2.6) ..
cycle;

\node[darkgreen] at (2.7,3.3) {$\Sigma$};

%=========================================
% cône
%=========================================

\draw[gray,thick] (v) -- (S1);
\draw[gray,thick] (v) -- (S2);

%=========================================
% droite pointillée
%=========================================

\coordinate (P) at (1.7,1.7);
\coordinate (x) at (2.5,2.5);
\coordinate (I) at (1.97,1.97);

\draw[red,dashed,thick] (I) -- (x);
\draw[red,thick] (v) -- (I);

\draw[line width=1pt]
($(P)+(-0.1,0)$) -- ($(P)+(0.1,0)$);
\draw[line width=1pt]
($(P)+(0,-0.1)$) -- ($(P)+(0,0.1)$);

\draw[line width=1pt]
($(x)+(-0.1,0)$) -- ($(x)+(0.1,0)$);
\draw[line width=1pt]
($(x)+(0,-0.1)$) -- ($(x)+(0,0.1)$);

\node[below right] at (P) {$P$};
\node[above right] at (x) {$x$};

%=========================================
% label cube
%=========================================

\node[right] at ($(B2)!0.5!(C2)+(0.3,0)$) {$Q$};

\end{tikzpicture}
    \caption{Cone over $\Sigma$ with apex $v \in V(Q)$}
    \label{fig2:cone}
\end{figure} % Figure cube
    
    Fix a vertex $v \in V(Q)$ and consider the function
    \begin{align*}
        F_v :\begin{pmatrix}
            \, (0,1] \times \Sigma & \longrightarrow & Q \, \\
            (t,x) & \longmapsto & v+t(x-v)\,
        \end{pmatrix}\,.
    \end{align*}
    The function $F_v$ is a parametrization of the line that starts at $v$ and intersects $\Sigma$ at $x$ (red line in Figure \ref{fig2:cone}). It follows that $\# F_v^{-1}(\lbrace P \rbrace) \leq N_v(P)$. Integrating over $P$, one deduces
    \begin{align*}
        \E[N_v(P)] \geq \int_Q \# F_v^{-1}(\lbrace u \rbrace) \, \dd u= \int_Q \mathcal{H}^0 \left ( \bigl ((0,1]\times \Sigma \bigr ) \cap F_v^{-1}(\lbrace u \rbrace ) \right )\, \mathcal{H}^d(\dd u).
    \end{align*}
    
    \noindent \underline{Step 2}: We apply the Area formula (see, e.g. \cite{EG2015,Federer1969}). The Jacobian of $F_v$ is given by
    \begin{align*}
         J_{F_v}(t,x) = t^{d-1} |(x-v)\cdot n(x)| \,,
    \end{align*}
    where $n(x)$ denotes a unit normal vector to $\Sigma$ at $x$. Then the Area formula yields
    \begin{align*}
        \int_Q \mathcal{H}^0 \left ( \bigl ((0,1]\times \Sigma \bigr ) \cap F_v^{-1}(\lbrace u \rbrace ) \right )\, \mathcal{H}^d(\dd u) & = \int_{(0,1] \times \Sigma} t^{d-1} |(x-v)\cdot n(x)| \, \dd t\, \mathcal{H}^{d-1}(\dd x) \\
        & = \frac{1}{d} \int_{\Sigma} |(x-v)\cdot n(x)| \, \mathcal{H}^{d-1}(\dd x) \, .
    \end{align*}
    Therefore, we get
    \begin{align}\label{aux1:thm_geom}
        \E[X_\Sigma(P)] = \sum_{v\in V(Q)} \E[N_v(P)] \;\geq\; \frac{1}{d} \int_{\Sigma} \left ( \sum_{v\in V(Q)} |(x-v)\cdot n(x) | \right ) \, \mathcal{H}^{d-1}(\dd x)\,.
    \end{align}
    \noindent \underline{Step 3}: We minimize the function 
    \begin{align*}
        S(x) := \sum_{v\in V(Q)} |(x-v)\cdot n(x) |\,.
    \end{align*}
    for $x\in \Sigma$. We prove the more general result:
    \begin{lemma}\label{lemma:minimising_S}
        For any $x \in Q$ and any $u\in \R^d$, one has
        \begin{align*}
            \sum_{v\in V(Q)} |(x-v)\cdot u | \; \geq \; 2^{d-1}\|u\|_\infty \,.
        \end{align*}
        where $\|u\|_\infty := \underset{1\leq k\leq d}{\max}~|u_k|$.
    \end{lemma}
    \begin{proof}
        Fix $j \in \lbrace 1, \ldots, d\rbrace$ such that $|u_j| = \|u\|_\infty$. We introduce the following partition of $V(Q)$:
        \begin{align*}
            V(Q) = \lbrace v \in V(Q) \; /\; v_j = 0 \rbrace \, \cup \,  \lbrace v \in V(Q) \; /\; v_j = 1 \rbrace \, ,
        \end{align*}
        and we denote by $V_{j}(Q)$ the set $\lbrace v \in V(Q) \; /\; v_j = 0 \rbrace$. Then, using the triangular inequality, we get 
        \begin{align*}
            \sum_{v\in V(Q)} |(x-v)\cdot u | = \sum_{v\in V_j(Q)} |(x-v)\cdot u |+|(x-v-e_j)\cdot u | \geq \sum_{v\in V_j(Q)}  | e_j \cdot u | = \# V_j(Q) \, |u_j| \,,
        \end{align*}
        where $e_j$ is the vector in $\R^d$ with $1$ in the $j$-coordinate and $0$ elsewhere. Since $\# V_j(Q) = 2^{d-1}$, one deduces the result.
    \end{proof}
    \noindent By Lemma \ref{lemma:minimising_S}, we reap
    \begin{align}\label{aux2:thm_geom}
        \forall x \in \Sigma, \quad S(x) \geq 2^{d-1} \|n(x)\|_\infty \geq \frac{2^{d-1}}{\sqrt{d}} \, ,
    \end{align}
    since $\|u\|_\infty \geq \tfrac{1}{\sqrt{d}}$ when $\|u\|_2^2 = \sum_{k=1}^d u_k^2 = 1$.

    \medskip
    
    \noindent \underline{Step 4}: Combining \eqref{aux1:thm_geom} and \eqref{aux2:thm_geom}, one gets
    \begin{align*}
        \E[X_\Sigma(P)] \; \geq \; \frac{2^{d-1}}{d\sqrt{d}} \ell\,.
    \end{align*}
    Then we deduce that there exists a deterministic point $M$ such that $X_\Sigma(M) \geq \tfrac{2^{d-1}}{d\sqrt{d}} \,\ell$. Hence, there exists a line $\mathcal{L} := L(v,M)$ such that $\# \Sigma \cap \mathcal{L} \geq \kappa_d \, \ell$, where $\kappa_d := \tfrac{1}{2d\sqrt{d}}$.
\end{proof}
\begin{remark}
    Theorem \ref{thm:geom_line} remains valid for any countably $(d-1)$-rectifiable measurable set $\Sigma\subseteq Q$.
\end{remark}

\subsubsection{Moment estimates for the nodal volume}

In this subsection, we establish the following multidimensional analogue of Proposition \ref{prop:moment_1}. The proof builds upon the logarithmic moment estimates obtained in Section \ref{sec.logint} and follows the same general strategy as in the one-dimensional setting. Nevertheless, additional care is required to handle the higher-dimensional geometry of the nodal set. By combining the estimates derived in the previous section with the geometric arguments developed above, we obtain uniform moment bounds for the $(d-1)$-dimensional Hausdorff measure of the zero set.

\begin{proposition}\label{prop:moment_d}
    For every $p\geq 1$, 
  \begin{align*}
     \underset{n\geq 1}{\sup}\;  \E_{\P\otimes\P_X} \left [ \left |\mathcal{H}^{d-1}( \{ g_n=0 \} )\right |^p\right ] <+\infty\,.
  \end{align*}  
\end{proposition}
\begin{proof}
Fix $p\geq 1$. As before, we have
\begin{align*}
\E_X \left [ \left | \mathcal{H}^{d-1}( \lbrace g_n = 0 \rbrace )\right |^p \right ] = p \int_0^{+\infty} s^{p-1}\P_X \left (\mathcal{H}^{d-1}( \lbrace \sigma_n^{-1}g_n = 0 \rbrace ) > s\right ) \, \dd s.
\end{align*}
Therefore, it remains to estimate
\[ \P_X \left (
\mathcal{H}^{d-1}( \lbrace \sigma_n^{-1}g_n = 0 \rbrace ) > s\right ) \, .
\]
By Theorem \ref{thm:geom_line}, there exists a random line $\mathcal{L}\subseteq \T^d$ of the form $[v^*,u]$, where $v^*$ is a vertex of $\T^d=[0,2\pi]^d$ and $u$ a random point on the border of $\T^d$, such that
\begin{align*}
\P_X \left ( \mathcal{H}^{d-1}( \lbrace \sigma_n^{-1}g_n = 0 \rbrace ) > s\right ) \; \leq \; \P_X \left (\# (\lbrace \sigma_n^{-1}g_n = 0 \rbrace \cap \mathcal{L} )> c_d \, s \right ),
\end{align*}
where $c_d>0$ depends only on the dimension $d$. Since $\T^d$ is not the unit cube, the value of $c_d$ may differ from the constant appearing in Theorem \ref{thm:geom_line}$,$ up to a multiplicative factor depending only on $d$.

\noindent To avoid having to control $g_n$ evaluated at a random vertex $v^*$, we instead use the following rougher bound:
\begin{align}\label{ineq:nodal_bound}
\P_X \left ( \mathcal{H}^{d-1}( \lbrace \sigma_n^{-1}g_n = 0 \rbrace ) > s\right ) \; \leq \; \sum_{v \in V(\T^d)} \P_X \left (\# (\lbrace \sigma_n^{-1}g_n = 0 \rbrace \cap \mathcal{L}_v )> c_d \, s \right )
\end{align}
where $\mathcal{L}_v := [v,u]$. Fix $v \in V(\T^d)$. Then, the quantity $\mathcal{N}_{n,v} := \# (\lbrace \sigma_n^{-1}g_n = 0 \rbrace \cap \mathcal{L}_v )$ coincides with the number of zeros on $\left [0,T \right ]$ of the function
\begin{align*}
\tilde{g}_n : t \longmapsto g_n( v + t\omega).
\end{align*}
where $\omega$ is the unit direction vector of the straight line $\mathcal{L}_v$ and where $T := \|u-v\| \leq 2\pi \sqrt{d}$. Applying the same iterative argument based on Rolle's lemma as in \cite[p.19]{APP2018}, we obtain
\begin{align*}
\P_X \left (\mathcal{N}_{n,v}> c_d \, s \right ) \; \leq \;  \P_X \left ( |\sigma_n^{-1} \tilde{g}_n(0)| \leq \tfrac{\left (2\pi \sqrt{d}\right )^{r}}{r!} \| \sigma^{-1}_n\tilde{g}_n^{(r)}\|_\infty \right ) \, ,
\end{align*}
where $r := \lfloor c_d s \rfloor$. Consequently,
\begin{align}\label{ineq:concentration_N_split}
\P_X \left (\mathcal{N}_{n,v}> c_d \, s \right )  \; \leq \;  \P_X \left ( |\sigma_n^{-1}g_n(v)| \leq \tfrac{\left (2\pi \sqrt{d}\right )^{r}}{r!} M\right )+ \P_X \left ( \| \sigma_n^{-1} \tilde{g}_n^{(r)}\|_\infty > M \right )\, .
\end{align}
By Markov's inequality, one has
\begin{align*}
\P_X \left ( \| \sigma_n^{-1} \tilde{g}_n^{(r)}\|_\infty > M \right )&  \leq \frac{1}{M} \, \E_X \left [ \| \sigma_n^{-1} \tilde{g}_n^{(r)}\|_\infty \right ] .
\end{align*}
Moreover, one has
\begin{align*}
| \tilde{g}_n^{(r)}(t) |^2 \leq &  \left | \sum_{\underset{|\alpha|=r}{\alpha \in \N^d}} \binom{r}{\alpha}\omega^\alpha \, \partial^\alpha g_n( v + t\omega) \right |^2 \leq   \left ( \sum_{\underset{|\alpha|=r}{\alpha \in \N^d}} \, \binom{r}{\alpha} \omega^{2\alpha} \right ) \left ( \sum_{\underset{|\alpha|=r}{\alpha \in \N^d}} \binom{r}{\alpha}\| \partial^\alpha g_n \|_\infty^2 \right ) \\
& \leq \sum_{\underset{|\alpha|=r}{\alpha \in \N^d}} \binom{r}{\alpha}\| \partial^\alpha g_n \|_\infty^2\, ,
\end{align*}
since
\begin{align*}
    \sum_{\underset{|\alpha|=r}{\alpha \in \N^d}} \, \binom{r}{\alpha} \omega^{2\alpha}  = (\omega_1^2+\cdots + \omega_d^2)^\alpha= 1\,.
\end{align*}
Hence
\begin{align*}
\E_X \left [ \|\sigma_n^{-1}\tilde{g}^{(r)}_n\|_\infty^2 \right ] \leq \sum_{\underset{|\alpha|=r}{\alpha \in \N^d}} \, \binom{r}{\alpha}\E_X\left [ \| \sigma_n^{-1} \partial^\alpha g_n \|_\infty^2 \right ] \leq d^{r} \underset{|\alpha|=r}{\sup} \, \E_X\left [ \| \sigma_n^{-1} \partial^\alpha g_n \|_\infty^2 \right ]\, ,
\end{align*}
where we used the Cauchy--Schwarz inequality. By Sobolev's inequality (see e.g. \cite[Lemma 5.15]{Adams1975}), there exists a constant $C_d>0$ such that
\begin{align*}
\E_X\left [ \| \sigma_n^{-1} \partial^\alpha g_n \|_\infty^2 \right ] \leq C_d \sigma_n^{-2} \E_X \left [ \| g_n \|^2_{H^{m+r}(\T^d)} \right ] \leq (2\pi)^d C_d\binom{m+r+d}{m+r} \, ,
\end{align*}
provided that $2m>d$, where we used \eqref{ineq:controle_sobolev_norm_gn}. Finally,
\begin{align}\label{ineq:concentration_final}
\P_X \left ( \| \sigma_n^{-1} \tilde{g}_n^{(r)}\|_\infty > M \right )&  \leq \frac{d^{\frac{r}{2}}}{M}(2\pi)^{\frac{d}{2}} C_d\binom{m+r+d}{m+r}^{1/2} \lesssim \frac{d^{\frac{r}{2}}|s|^{3d/2-1}}{M} \, .
\end{align}
As in the one-dimensional case, let us choose $M=d^{\frac{r}{2}}(1+|s|)^{2p+3d/2-1}$. Now, since $ \tfrac{\left(2\pi \sqrt{d} \right )^r M(s)}{r!}  < 1$ for sufficiently large $s$, Proposition \ref{proposition:log_moment} and Remark \ref{rmk:true_n} imply that, for any given $q\geq 1$, there exists a constant $K_q>0$ such that
\begin{eqnarray*}
&& \P\otimes\P_X \left ( |\sigma_n^{-1}g_n(v)| \leq \tfrac{\left(2\pi \sqrt{d} \right )^r M(s)}{r!} \right ) \leq \P\otimes\P_X \left ( \left | \log \left |\sigma_n^{-1}g_n(v)\right | \right |^q \geq \left | \log \tfrac{\left(2\pi \sqrt{d} \right )^r M(s)}{r!} \right |^q \right ) \\
&& \leq \frac{\E \left [ \E_X \left [\left | \log \left |\sigma_n^{-1}f_n \left(X+\tfrac{v}{n} \right ) \right | \right |^q \right] \right ]}{\left | \log \tfrac{\left(2\pi \sqrt{d} \right )^r M(s)}{r!} \right |^q} \leq \frac{K_q}{\left | \log \tfrac{\left(2\pi \sqrt{d} \right )^r M(s)}{r!} \right |^q} \, ,
\end{eqnarray*}
that is, for all $q\geq 1$, and for sufficiently large $s$,
\begin{align}\label{ineq:small_ball_final}
\P\otimes\P_X \left ( |\sigma_n^{-1}g_n(v)| \leq \tfrac{\left(2\pi \sqrt{d} \right )^r M(s)}{r!} \right ) = O \left ( \left | \frac{1}{ \lfloor s \rfloor \log(\lfloor s \rfloor ) } \right |^q \right ).
\end{align}
Choosing $q > p$ and combining \eqref{ineq:nodal_bound}, \eqref{ineq:concentration_N_split}, \eqref{ineq:concentration_final}, and \eqref{ineq:small_ball_final}, we obtain
\begin{align*}
\underset{n\geq 1}{\sup} \; \E_{\P\otimes \P_X} \left [ \left | \mathcal{H}^{d-1}( \lbrace g_n = 0 \rbrace )\right |^p \right ]  <+\infty \, .
\end{align*}
\end{proof}
As a direct consequence of Corollary \ref{cor:nodal_vol_conv} combined with the preceding Proposition \ref{prop:moment_d}, we obtain the following corollary.
\begin{corollary}\label{cor:conv_moment}
    For every $p\geq 1$, 
    \begin{align*}
        \E_{\P\otimes \P_X} \left [ \left | \mathcal{H}^{d-1}( \lbrace g_n = 0 \rbrace )\right |^p \right ] \xrightarrow[n\rightarrow+\infty]{} \E \left [ \left | \mathcal{H}^{d-1}( \lbrace g_{\infty,\,\alpha} = 0 \rbrace )\right |^p \right ]\, .
    \end{align*}
\end{corollary}

\subsection{End of the proof of Theorem \ref{thm:main_nodal}}\label{sec.conclusion}

By Corollary \ref{cor:prob_rep_nodal_d}, we have

\begin{align*}
    \frac{\E\left [ \mathcal{H}^{d-1}(\{ f_n = 0\}) \right ]}{n} = \E_{\P\otimes \P_X}\left [ \mathcal{H}^{d-1}(\{ g_n = 0\}) \right ]\,.
\end{align*}
Then, applying Corollary \ref{cor:conv_moment} above for $p=1$ yields
\begin{align*}
    \frac{\E\left [ \mathcal{H}^{d-1}(\{ f_n = 0\}) \right ]}{n} \xrightarrow[n\rightarrow+\infty]{} \E \left [  \mathcal{H}^{d-1}( \lbrace g_{\infty,\,\alpha} = 0 \rbrace ) \right ]\,.
\end{align*}
The constant $c_d(\alpha) = \E \left [  \mathcal{H}^{d-1}( \lbrace g_{\infty,\,\alpha} = 0 \rbrace ) \right ]$ is finite and only depends on $\alpha$ (and $d$). That proves Theorem \ref{thm:main_nodal}.

\section{Asymptotics for the variance} \label{sec.var}
In this section, we study the asymptotic behavior of the variance of the nodal volume 
\begin{align*}
    \mathcal{H}^{d-1}\bigl(\{t\in\mathbb T^d:\, f_n(t)=0\}\bigr)\, ,
\end{align*}
for $\alpha\in(0,2)$ and prove Theorem \ref{thm:variance-alpha}.

\subsection{Probabilistic formula for the variance and functional convergence}\label{sec.formula-var}
In this section, we follow the strategy of Section~\ref{sec.clt}, deriving a representation formula for the variance of the nodal volume of $f_n$, establishing a joint functional CLT for two associated local fields, and proving joint convergence of their nodal volumes.
First, let us denote
\begin{align*}
    \mathcal{Z}(g) := \mathcal{H}^{d-1}(\{ t \in \T^d, \; g(t)=0 \}) \,.
\end{align*}
Fix $\alpha \in (0,2)$. We have the following variance counterpart of \eqref{eq:stochastic_nodal_representation_d}.
\begin{lemma}\label{var-rpz}
    Let $X,Y$ be i.i.d. random variables with common law the uniform distribution on $\T^d$. Then
    \begin{align}\label{eq:rpz-variance}
       \frac{\operatorname{Var} \bigl ( \mathcal{H}^{d-1}(\{ t \in \T^d, \; f_n(t)=0 \}) \bigr ) }{n^2} = \E_{X,Y} \left [ \operatorname{Cov}(\mathcal{Z} (g_{n,X}), \mathcal{Z}(g_{n,Y})) \right ]\,,
    \end{align}
    where $g_{n,Z}(t) := f_n(Z+\tfrac{t}{n})$.
\end{lemma}
\begin{proof}
    From Corollary \ref{cor:prob_rep_nodal_d}, one has
    \begin{align}\label{aux:var-formula}
        \frac{\mathcal{H}^{d-1}(\{  f_n(t)=0 \})}{n} = \E_X[\mathcal{Z}(g_{n,X}) ] \, ,
    \end{align}
    where $X$ is independent of the coefficients $(a_k,b_k)_k$ and uniformly distributed on $\T^d$.
    Hence,
    \begin{eqnarray*}
        &&\frac{1}{n^2}\operatorname{Var} \bigl ( \mathcal{H}^{d-1}(\{ f_n(t)=0 \}) \bigr ) =  \frac{1}{n^2}\E\left [\left (\mathcal{H}^{d-1}(\{ f_n(t)=0 \})-\E[\mathcal{H}^{d-1}(\{ f_n(t)=0 \})] \right )^2 \right ] \\
        && = \E\left [\left (\E_X[\mathcal{Z}(g_{n,X}) ] -\E_{\P\otimes \P_X}[\mathcal{Z}(g_{n,X}) ]  \right ) \left (\E_Y[\mathcal{Z}(g_{n,Y}) ] -\E_{\P\otimes \P_Y}[\mathcal{Z}(g_{n,Y})]  \right ) \right ]  \, ,
    \end{eqnarray*}
    where we applied \eqref{aux:var-formula} twice, with $X$ and $Y$ independent and uniformly distributed on $\T^d$, and jointly independent of the coefficients $(a_k,b_k)_k$. Then, expanding and using Fubini's theorem, we get the wanted formula.
\end{proof}

Using the same arguments as in the proof of Proposition~\ref{prop:fdd_conv}, we obtain the following convergence result.

\begin{lemma}\label{var:cv-paire-gn}
    Let $\alpha$ be an element of $(0,2]$. As $n$ goes to infinity, the $\R^2$-valued random field $\bigl ((g_{n,X}(t),g_{n,Y}(t))\bigr )_{t \in \mathbb T^d}$ converges under $\P$ in the sense of finite marginals towards a random field $\bigl ((g^\infty_{ \alpha,1}(t),g^\infty_{\alpha,2}(t)) \bigr )_{t \in \mathbb T^d}$ with characteristic function of the form $e^{-Z(\lambda,t,\mu,s)}$ with
    \begin{align*}
        Z(\lambda, t , \mu ,s ) =  2\ell_\alpha z_{\alpha} \int_{[0,1]^d} \E[ |A(X_1,Y_1,w)|^\alpha ] \, \dd w \, ,
    \end{align*}
    where
    \begin{align*}
        A(x,y,w) &:= \sum_{j=1}^p \lambda_j \, \cos\left ( x + t_j \cdot w \right)  + \sum_{\ell=1}^r \mu_\ell \, \cos \left ( y +s_\ell \cdot w \right ) \, ,
    \end{align*}
    and $X_1, Y_1$ are i.i.d. uniformly distributed on $\T$.
\end{lemma}
\begin{proof}
    Let $\mu \in \R^r$, and  $\lambda\in \R^p$, let $t_1,\ldots, t_p,s_1, \ldots, s_p$ be elements of $\T^d$. Write 
    \begin{align*}
        S_n(\lambda, t,\mu,s) := \sum_{j=1}^p \lambda_j \, g_{n,X}(t_j) + \sum_{\ell=1}^r \mu_\ell \, g_{n,Y}(s_\ell) = \frac{1}{\beta_{n^d}} \sum_{k \in \Lambda_n^d} a_k U_{k,n} + b_k V_{k,n} \, ,
    \end{align*}
    where 
    \begin{align*}
        U_{k,n} & = \sum_{j=1}^p \lambda_j \, \cos\left ( k\cdot \left ( X+\frac{t_j}{n} \right)\right ) + \sum_{\ell=1}^r \mu_\ell \, \cos \left ( k\cdot \left (  Y+\frac{ s_\ell}{n} \right )\right ) \, ,\\
        V_{k,n} &= \sum_{j=1}^p \lambda_j \, \sin\left ( k\cdot \left ( X+\frac{t_j}{n} \right)\right ) + \sum_{\ell=1}^r \mu_\ell \, \sin\left ( k\cdot \left (  Y+\frac{ s_\ell}{n} \right )\right )  \,.
    \end{align*}
    By independence,
    \begin{align*}
        \E \left [ e^{-iS_n(\lambda, t,\mu,s)} \right ] = \prod_{k\in \Lambda_n^d} \varphi \left ( \frac{U_{k,n}}{\beta_{n^d}} \right )\varphi \left ( \frac{V_{k,n}}{\beta_{n^d}} \right )
    \end{align*}
    where $\varphi$ is the characteristic function of the $a_k,b_k$. Now, using the same expansion of $\varphi$, given by Lemma \ref{lemma:funct_charac_stable}, and the same arguments used as in the proof of Proposition \ref{prop:fdd_conv}, we are left with considering the limit as $n$ goes to $+\infty$ of 
    \begin{align*}
        \frac{\ell_\alpha z_\alpha}{n^d} \sum_{k\in \Lambda_{n}^d} |U_{k,n}|^\alpha +|V_{k,n}|^\alpha \,.
    \end{align*}
    Then, using ergodicity, we obtain
    \begin{align*}
        \E \left[ e^{-iS_n(\lambda, t,\mu, s)} \right ] \xrightarrow[n\to +\infty]{} e^{-Z(\lambda,t, \mu,s)} \, ,
    \end{align*}
    where 
    \begin{align}\label{var-expression-funct}
        Z(\lambda,t, \mu,s) := \frac{\ell_\alpha z_{\alpha}}{(2\pi)^{2d}} \int_{[0,1]^d} \int_{\T^d} \int_{\T^d} \left ( |A'(u,v,w)|^\alpha + |B'(u,v,w)|^\alpha \right ) \, \dd u \, \dd v \, \dd w \, ,
    \end{align}
    and
    \begin{align*}
        A'(u,v,w) &:= \sum_{j=1}^p \lambda_j \, \cos\left ( u \cdot 1_d + t_j \cdot w \right)  + \sum_{\ell=1}^r \mu_\ell \, \cos \left ( v \cdot 1_d +s_\ell \cdot w \right ) \, , \\ 
        B'(u,v,w) &:= \sum_{j=1}^p \lambda_j \, \sin\left ( u\cdot 1_d + t_j \cdot w \right)  + \sum_{\ell=1}^r \mu_\ell \, \sin \left ( v \cdot 1_d +s_\ell \cdot w \right ) \, .
    \end{align*}
    Notice that, using the change of variable $x = u\cdot 1_d$ and $y = v \cdot 1_d$, one can simplify \eqref{var-expression-funct} into
     \begin{align*}
        Z(\lambda,t, \mu,s) = \frac{\ell_\alpha z_{\alpha}}{(2\pi)^{2}} \int_{[0,1]^d} \int_{\T} \int_{\T} \left ( |A(x,y,w)|^\alpha + |B(x,y,w)|^\alpha \right ) \, \dd x \, \dd y \, \dd w \, ,
    \end{align*}
    where 
    \begin{align*}
        A(x,y,w) &:= \sum_{j=1}^p \lambda_j \, \cos\left ( x + t_j \cdot w \right)  + \sum_{\ell=1}^r \mu_\ell \, \cos \left ( y +s_\ell \cdot w \right ) \, , \\ 
        B(x,y,w) &:= \sum_{j=1}^p \lambda_j \, \sin\left ( x + t_j \cdot w \right)  + \sum_{\ell=1}^r \mu_\ell \, \sin \left ( y +s_\ell \cdot w \right ) \, .
    \end{align*}
    Finally, since $A(x+\tfrac{\pi}{2},y+\tfrac{\pi}{2},w) = - B(x,y,w)$, we reap
    \begin{align*}
        Z(\lambda,t, \mu,s) = \frac{2\ell_\alpha z_{\alpha}}{(2\pi)^{2}} \int_{[0,1]^d} \int_{\T} \int_{\T} |A(x,y,w)|^\alpha  \, \dd x \, \dd y \, \dd w \, = 2\ell_\alpha z_{\alpha} \int_{[0,1]^d} \E[ |A(X_1,Y_1,w)|^\alpha ] \, \dd w \, .
    \end{align*}
\end{proof}
\begin{remark}\label{marginal-inde}
    In the case $\alpha =2$ above in Lemma \ref{var:cv-paire-gn}, by independence one has
    \begin{align*}
        \E \left [ A(X_1,Y_1,w)^2\right ] & = \E \left [ \left ( \sum_{j=1}^p \lambda_j \, \cos\left ( X_1 + t_j \cdot w \right)  + \sum_{\ell=1}^r \mu_\ell \, \cos \left ( Y_1 +s_\ell \cdot w \right ) \right )^2\right ] \\
        & = \E \left [ \left ( \sum_{j=1}^p \lambda_j \, \cos\left ( X_1 + t_j \cdot w \right) \right )^2 \right ] + \E \left [ \left (\sum_{\ell=1}^r \mu_\ell \, \cos \left ( Y_1 +s_\ell \cdot w \right ) \right )^2\right ] \, ,
    \end{align*}
    since $\E \left [\cos(X_1+t_j \cdot w) \right ] = \E \left [\cos(Y_1+s_\ell \cdot w) \right ] = 0$. Consequently, the processes $g_{2, 1}^\infty$ and $g_{2, 2}^\infty$ are independent. This independence is specific to the Gaussian case: for $\alpha \neq 2$, the two marginals of the limiting field are dependent.
\end{remark}

Similarly, we get the non-degeneracy of the limiting field $(g_{\alpha,1}^\infty,g_{\alpha,2}^\infty)$.

\begin{lemma}\label{var:char-nabla}
    Let $\alpha$ be an element of $(0,2]$. Then the random vector 
    \begin{align*}
        \bigl (g^\infty_{\alpha,1}(t), \nabla g^\infty_{\alpha,1}(t), g^\infty_{\alpha,2}(s), \nabla g^\infty_{\alpha,2}(s)\bigr )
    \end{align*}
    has characteristic function $e^{-Z(\lambda_0,\lambda,\mu_0,\mu)}$, where 
    \begin{align*}
        Z(\lambda_0,\lambda,\mu_0,\mu) &:= \frac{m_\alpha}{2\pi} \int_{\T}  \int_{[0,1]^d} \left| R(w,v)\right|^{\alpha}\, \dd w \, \dd v \, ,
    \end{align*}
    and 
    \begin{itemize}
        \item $m_\alpha$ is given in Lemma \ref{lemma:funct-charac-nabla} ;
        \item $R(w,v) =\sqrt{ (r_1(w)+r_2(w)\cos(v))^2 + r_2(w)^2 \sin(v)^2}$ ;
        \item $r_1(w) = \sqrt{ \lambda_0^2 + (\lambda \cdot w)^2}$, $r_2(w) = \sqrt{\mu_0^2 + (\mu \cdot w)^2}$.
    \end{itemize}
\end{lemma}
\begin{proof}
    Let $\lambda_0, \mu_0$ be elements of $\R$ and let $\lambda, \mu$ be elements of $\R^d$. Set 
    \begin{align*}
        T_n := \lambda_0 \, g_{n,X}(t) + \lambda \cdot \nabla g_{n,X}(t) + \mu_0 \,  g_{n,Y}(s) + \mu \cdot \nabla g_{n,Y}(s) \, .
    \end{align*}
    Denote 
    \begin{align*}
    U_{k,n} & = \lambda_0\cos \left (k \cdot x + t \cdot \frac{k}{n} \right )-\left (\lambda\cdot \frac{k}{n} \right )\sin \left (k \cdot x + t \cdot \frac{k}{n} \right ) \\
    & \qquad +\,\mu_0\cos\left ( k \cdot y + s \cdot \frac{k}{n} \right )-\left (\mu\cdot \frac{k}{n} \right )\sin\left ( k \cdot y + s \cdot \frac{k}{n} \right ), \\
    V_{k,n} & = \lambda_0 \sin\left (k \cdot x + t \cdot \frac{k}{n} \right )+\left (\lambda\cdot \frac{k}{n} \right )\cos\left (k \cdot x + t \cdot \frac{k}{n} \right ) \\
    & \qquad + \, \mu_0 \sin \left ( k \cdot y + s \cdot \frac{k}{n} \right )+\left (\mu\cdot \frac{k}{n} \right )\cos \left ( k \cdot y + s \cdot \frac{k}{n} \right ) \, .
\end{align*}
Then,
\begin{align*}
    T_n = \frac{1}{\beta_{n^d}} \sum_{k \in \Lambda_n^d} a_k U_{k,n} + b_k V_{k,n}\, , 
\end{align*}
and the corresponding characteristic function verifies by independence
\begin{align*}
    \phi_n(t) := \E\left [ e^{-iT_n}\right ]  = \prod_{k \in \Lambda_n^d} \varphi \left ( \frac{U_{k,n}}{\beta_{n^d}} \right ) \varphi \left ( \frac{V_{k,n}}{\beta_{n^d}} \right )\,.
\end{align*}
As in the proofs of Proposition \ref{prop:fdd_conv} and Lemma \ref{lemma:funct-charac-nabla}, performing a first order expansion of the characteristic functions, we need only to consider the limit, as $n$ goes to $+\infty$, of
\begin{align*}
    \frac{\ell_\alpha z_\alpha}{n^d} \sum_{k \in \Lambda_{n}^d} a_k |U_{k,n}|^\alpha +b_k |V_{k,n}|^\alpha \, . 
\end{align*}
One can show that for $n$ going to $+\infty$, we have 
\begin{align*}
    \lim_{n \to+\infty}\phi_n(t) = \exp\left( -Z(t,\lambda_0,\lambda,\mu_0, \mu)\right) \, ,
\end{align*}
where 
\begin{align*}
    Z(t,s,\lambda_0,\lambda,\mu_0,\mu) &:= \frac{\ell_\alpha z_\alpha}{(2\pi)^{2d}} \int_{\T^d} \int_{\T^d} \int_{[0,1]^d}\left| U(w,u\cdot 1_d + t\cdot w,v \cdot 1_d + s \cdot w) \right|^{\alpha} \, \dd w \, \dd v \, \dd u \\
    & \qquad +\,\frac{\ell_\alpha z_\alpha}{(2\pi)^{2d}} \int_{\T^d} \int_{\T^d} \int_{[0,1]^d}\left| V(w,u\cdot 1_d + t\cdot w, v\cdot 1_d + s \cdot w) \right|^{\alpha} \, \dd w \, \dd v \,  \dd u\, 
\end{align*}
and
\begin{align*}
\begin{cases}
    U(w,\theta,\phi)  := \lambda_0  \cos(\theta)-(\lambda \cdot w)\sin(\theta)
 +\mu_0 \cos(\phi)-(\mu\cdot w)\sin(\phi) \, , \vspace{2mm}\\
 V(w,\theta,\phi) := \lambda_0  \sin(\theta)+(\lambda \cdot w)\cos(\theta)
 +\mu_0 \sin(\phi)+(\mu\cdot w)\cos(\phi) \, .
\end{cases}
\end{align*}
Then, using the same argument of periodicity used in the proof of Lemma \ref{lemma:funct-charac-nabla}, we obtain
\begin{align*}
    Z(t,s,\lambda_0,\lambda,\mu_0,\mu) &= \frac{\ell_\alpha z_\alpha}{(2\pi)^{2}} \int_{\T} \int_{\T} \int_{[0,1]^d} \bigl (\left| U(w,u,v) \right|^{\alpha} +\left| V(w,u,v) \right|^{\alpha} \bigr )\, \dd w \, \dd v \, \dd u \, .
\end{align*}
In the rest of the proof we write $Z(t,s,\lambda_0,\lambda,\mu_0,\mu) = Z(\lambda_0,\lambda,\mu_0,\mu)$. Since $V(w,u+\tfrac{\pi}{2},v + \frac{\pi}{2}) = U(w,u,v)$, we also deduce
\begin{align}\label{var-Z}
    Z(\lambda_0,\lambda,\mu_0,\mu) &= \frac{2\ell_\alpha z_\alpha}{(2\pi)^{2}} \int_{\T} \int_{\T} \int_{[0,1]^d} \left| U(w,u,v) \right|^{\alpha}\, \dd w \, \dd v \, \dd u \, .
\end{align}
Then, for every $w \in [0,1]^d$, there exists $\theta_1(w) \in [0,2\pi)$ such that 
\begin{align*}
    \begin{cases}
        \lambda_0 & =  \; r_1(w) \,\cos \, \theta_1(w) \, ,\\
        \lambda \cdot w & = \;  r_1(w)\, \sin \, \theta_1(w) \, ,
    \end{cases}
\end{align*}
where $r_1(w) := \sqrt{\lambda_0^2 + (\lambda \cdot w)^2}$. There exists as well $\theta_2(w) \in [0,2\pi)$ such that
\begin{align*}
    \begin{cases}
        \mu_0 & =  \; r_2(w) \,\cos \, \theta_2(w) \, ,\\
        \mu \cdot w & = \;  r_2(w)\, \sin \, \theta_2(w) \, ,
    \end{cases}
\end{align*}
where $r_2(w) := \sqrt{\mu_0^2 + (\mu \cdot w)^2}$. Therefore, we obtain
\begin{align}\label{U-description}
    U(w,u,v)  & = r_1(w) \cos( \theta_1(w)) \cos(u)-r_1(w) \sin ( \theta_1(w))\sin(u)
 \nonumber \\
 & \qquad +\,r_2(w) \cos(\theta_2(w)) \cos(v)-r_2(w) \sin(\theta_2(w)) \sin(v) \nonumber\\
 & =  r_1(w) \cos( u + \theta_1(w))+r_2(w)\cos (v + \theta_2(w)) \, .
\end{align}
Plugging \eqref{U-description} back into \eqref{var-Z}, and then using the invariance by translation, we get
\begin{align*}
    Z(\lambda_0,\lambda,\mu_0,\mu) &= \frac{2\ell_\alpha z_\alpha}{(2\pi)^{2}} \int_{\T} \int_{\T} \int_{[0,1]^d} \left| r_1(w) \cos( u)+r_2(w)\cos (v) \right|^{\alpha}\, \dd w \, \dd v \, \dd u \, .
\end{align*}
Now, consider the change of variable $(u,v) \mapsto (u,v-u)$ on $\T^2$. It is a torus automorphism with determinant $1$, and therefore preserves Haar measure. Consequently,
\begin{align*}
    Z(\lambda_0,\lambda,\mu_0,\mu) &= \frac{2\ell_\alpha z_\alpha}{(2\pi)^{2}} \int_{\T} \int_{\T} \int_{[0,1]^d} \left| r_1(w) \cos( u)+r_2(w)\cos (u+v) \right|^{\alpha}\, \dd w \, \dd v \, \dd u \, .
\end{align*}
Then, one has
\begin{align*}
    r_1(w) \cos( u)+r_2(w)\cos (u+v)  =( r_1(w)+r_2(w)\cos(v) ) \cos(u)-r_2(w) \sin(v)\sin(u) \, .
\end{align*}
Hence, there exists $\theta^* \in [0,2\pi)$ such that
\begin{align*}
    r_1(w)+r_2(w)\cos(v) = R(w,v) \cos(\theta^*) \, , \qquad r_2(w) \sin(v) = R(w,v)\sin(\theta^*) \, ,
\end{align*}
where 
\begin{align*}
    R(w,v) & := \sqrt{ (r_1(w)+r_2(w)\cos(v))^2 + r_2(w)^2 \sin(v)^2} \\
    & = \sqrt{r_1(w)^2 + r_2(w)^2 + 2r_1(w)r_2(w)\cos(v) } \, .
\end{align*}
Consequently we obtain 
\begin{align*}
     r_1(w) \cos( u)+r_2(w)\cos (u+v) = R(w,v) \cos(u+\theta^*)\, .
\end{align*}
It follows
\begin{align*}
    Z(\lambda_0,\lambda,\mu_0,\mu) &= \frac{m_\alpha}{2\pi} \int_{\T}  \int_{[0,1]^d} \left| R(w,v)\right|^{\alpha}\, \dd w \, \dd v \, ,
\end{align*}
where $m_\alpha$ is given in Lemma \ref{lemma:funct-charac-nabla}.
\end{proof}

\begin{lemma}\label{var:non-degeneracy}
    Let $\alpha$ be an element of $(0,2]$. Then
    \begin{align}\label{eq:0imp0}
        Z(\lambda_0,\lambda,\mu_0,\mu) = 0 \quad \Rightarrow \quad (\lambda_0,\lambda,\mu_0,\mu) = 0\,.
    \end{align}
    In particular, there exists $C_{\alpha,d} >0$ such that
    \begin{align}\label{eq:lowbound}
     Z(\lambda_0,\lambda,\mu_0,\mu) \geq C_{\alpha,d} \| (\lambda_0,\lambda,\mu_0,\mu)\|^\alpha \, ,
    \end{align}
    for every $(\lambda_0,\lambda,\mu_0,\mu)$.
\end{lemma}
\begin{proof}
    Suppose that $Z(\lambda_0,\lambda,\mu_0,\mu) = 0$. Since $m_\alpha >0$, we get
    \begin{align*}
        R(w,v) = 0 \, ,
    \end{align*}
    for almost every $(w,v)\in [0,1]^d \times \T$. Now, since 
    \begin{align*}
        R(w,v)^2 = r_1(w)^2 + r_2(w)^2 + 2r_1(w)r_2(w)\cos(v)\, ,
    \end{align*}
    integrating with respect to $v$ on $\T$ leads to
    \begin{align*}
       0= \frac{1}{2\pi} \int_\T R(w,v)^2 \, \dd v = r_1(w)^2 + r_2(w)^2 \, ,
    \end{align*}
    for almost every $w \in [0,1]^d$, that is
    \begin{align}\label{aux:sum-square}
        \lambda_0^2 + (\lambda \cdot w)^2 + \mu_0^2 + (\mu \cdot w)^2 = 0 \, .
    \end{align}
    By positivity of the terms in \eqref{aux:sum-square}, we deduce $\lambda_0=\mu_0=0$ and $\lambda=\mu=0$, thus proving \eqref{eq:0imp0}.

    Finally, since $Z$ is continuous, homogeneous of order $\alpha$ and does not vanish on the unit sphere, we get \eqref{eq:lowbound} by compactness.
    
\end{proof}

The tightness established in Section~\ref{sec.tightness} applies here as well, yielding the following functional convergence result.

\begin{proposition}\label{var-cv-funct}
    The sequence of $\R^2$-valued random fields $\bigl ( (g_{n,X},g_{n,Y}) \bigr )_{n\geq 1}$ converges in distribution to the non-degenerate random field $(g_{\alpha,1}^\infty,g_{\alpha,2}^\infty)$, with respect to the product $\mathscr{C}^1$-topology on $\mathscr{C}^1(\T^d)^2$, under $\P \otimes \P_{X,Y}$.
\end{proposition}
\begin{proof}
    The convergence established in Lemma \ref{var:cv-paire-gn}, combined with the marginal tightness provided by Proposition \ref{prop:tightness_final}, yields functional convergence in $\mathscr{C}^1(\T^d)^2$, equipped with the product topology. 
    
    Indeed, Proposition \ref{prop:tightness_final} states that the families $(g_{n,X})_{n\geq1}$ and $(g_{n,Y})_{n\geq1}$ are tight in $\mathscr{C}^1(\T^d)$ under $\P\otimes\P_X$ and $\P\otimes\P_Y$, respectively. Fix $\varepsilon>0$. Then there exist a compact set $K_{\varepsilon}$ of $\mathscr{C}^1(\T^d)$ such that
    \begin{align*}
        \underset{n \geq 1}{\sup} \, \P\otimes \P_X(g_{n,X} \in K_{\varepsilon}^c) \leq \frac{\varepsilon}{2} \, , \qquad \underset{n \geq 1}{\sup} \, \P\otimes \P_Y(g_{n,Y} \in K_{\varepsilon}^c) \leq \frac{\varepsilon}{2} \,. 
    \end{align*}
    Consequently, one has
    \begin{eqnarray*}
        && \underset{n \geq 1}{\sup} \, \P\otimes \P_{X,Y} \left ( (g_{n,X},g_{n,Y}) \in (K_{\varepsilon} \times K_{\varepsilon})^c \right ) \\
        && \leq \underset{n \geq 1}{\sup} \,  \P\otimes \P_{X,Y} \left ( g_{n,X} \in K_{\varepsilon}^c \right ) + \underset{n \geq 1}{\sup}\, \P\otimes \P_{X,Y} \left ( g_{n,Y} \in K_{\varepsilon}^c \right ) \\
        && \leq \underset{n \geq 1}{\sup}\, \P\otimes \P_{X} \left ( g_{n,X} \in K_{\varepsilon}^c \right ) + \underset{n \geq 1}{\sup}\, \P\otimes \P_{Y} \left ( g_{n,Y} \in K_{\varepsilon}^c \right ) \leq \varepsilon \, ,
    \end{eqnarray*}
    thus leading to the tightness in $\mathscr{C}^1(\T^d)^2$. We deduce the functional convergence by a standard application of Prokhorov's theorem. 
\end{proof}

% \begin{lemma}
%     Let $K \subseteq \R^d$ be a compact set and let $(f_n)_{n\geq 1}$ be a sequence of elements of $\mathscr{C}^1(\R^d)$ which converges to a function $f \in \mathscr{C}^1(\R^d)$ in the $\mathscr{C}^1$-topology on $K$. Assume that
%     \begin{align*}
%         \forall x \in K, \quad f(x)=0 \Rightarrow \nabla f (x) \neq 0\, , \qquad \mathcal{H}^{d-1}( \{f=0\} \cap \partial K)=0 \, .
%     \end{align*}
%     Then $\mathcal{Z}(f)$ is finite, and $\mathcal{Z}(f_n) \xrightarrow[n\to +\infty]{} \mathcal{Z}(f)$.
% \end{lemma}

\begin{proposition}\label{var-cv-nodal}
    Let $\alpha$ be an element of $(0,2]$. Then
    \begin{align*}
        \bigl (\mathcal{Z}(g_{n,X}),\mathcal{Z}(g_{n,Y}) \bigr ) \xrightarrow[n\to +\infty]{\mathrm{law, \; under \;} \P \, \otimes \, \P_{X,Y}} \bigl (\mathcal{Z}(g_{\alpha,1}^\infty),\mathcal{Z}(g_{\alpha,2}^\infty) \bigr ) \, .
    \end{align*}
\end{proposition}
\begin{proof}
    By Proposition \ref{var-cv-funct}, the sequence $\bigl ( (g_{n,X},g_{n,Y}) \bigr )_{n\geq 1}$ converges in distribution to $(g_{\alpha,1}^\infty,g_{\alpha,2}^\infty)$, with respect to the product $\mathscr{C}^1$-topology on $\mathscr{C}^1(\T^d)^2$ and under $\P \otimes \P_{X,Y}$. Then, by Lemma \ref{var:non-degeneracy}, Fourier inversion and Bulinskaya's lemma, the limiting field $(g_{\alpha,1}^\infty,g_{\alpha,2}^\infty)$  is nondegenerate. Using the continuity of the nodal domains (see, e.g., \cite[Theorem 3]{APP2018}), we deduce by the continuous mapping theorem that, under $\P  \otimes  \P_{X,Y}$ and as $n$ goes to infinity, $ \bigl (\mathcal{Z}(g_{n,X}),\mathcal{Z}(g_{n,Y}) \bigr )$ converges in distribution to $\bigl (\mathcal{Z}(g_{\alpha,1}^\infty),\mathcal{Z}(g_{\alpha,2}^\infty) \bigr )$. 
\end{proof}

Now that we have the convergence of the joint nodal volumes, we can deduce, with the tightness from Section \ref{sec.tightness}, the convergence of the covariance in \eqref{eq:rpz-variance}.

\begin{proposition}\label{prop:universal-variance}
    Let $\alpha$ be an element of $(0,2]$. Then
    \begin{align*}
        \frac{\operatorname{Var} \bigl ( \mathcal{H}^{d-1} (\{ f_n = 0 \} ) \bigr )}{n^2} \xrightarrow[n\to +\infty]{} \mathcal{V}_d(\alpha) := \operatorname{Cov}(\mathcal{Z}(g_{\alpha,1}^\infty),\mathcal{Z}(g_{\alpha,2}^\infty)) \, .
    \end{align*}
\end{proposition}

\begin{proof}
    By Proposition \ref{prop:moment_d}, one has
    \begin{align*}
        \underset{n\geq 1}{\sup}\;  \E_{\P\otimes\P_X} \left [ \left | \mathcal{Z}(g_{n,X})\right |^p\right ] <+\infty\,, \qquad  \underset{n\geq 1}{\sup}\;  \E_{\P\otimes\P_Y} \left [ \left | \mathcal{Z}(g_{n,Y})\right |^p\right ] <+\infty \,,
    \end{align*}
    for every $p\geq 1$. Hence, by the Cauchy-Schwarz inequality, we reap
    \begin{align*}
        \E_{\P \otimes \P_{X,Y}} \left [ \mathcal{Z}(g_{n,X}) \mathcal{Z}(g_{n,Y}) |^{p} \right ] \leq \E_{\P \otimes \P_{X}} \left [ \mathcal{Z}(g_{n,X})|^{2p} \right ]^{\frac{1}{2}} \, \E_{\P \otimes \P_{Y}} \left [ \mathcal{Z}(g_{n,Y})|^{2p} \right ]^{\frac{1}{2}} <+\infty \, .
    \end{align*}
    Consequently, the sequence of products $(\mathcal{Z}(g_{n,X})\mathcal{Z}(g_{n,Y}))_{n\geq 1}$ is uniformly integrable under $\P\otimes \P_{X,Y}$. Combined with the convergence in Lemma \ref{var-cv-nodal}, we deduce 
    \begin{align*}
        \E_{\P\otimes \P_{X,Y}}[\mathcal{Z}(g_{n,X})\mathcal{Z}(g_{n,Y})] \; \xrightarrow[n\to +\infty]{} \;\E[\mathcal{Z}(g^\infty_{\alpha,1})\mathcal{Z}(g^\infty_{\alpha,2})] \, .
    \end{align*}
    Therefore, using Theorem \ref{thm:main_nodal} and Lemma \ref{var-rpz}, we finally obtain that
    \begin{align*}
        \frac{\operatorname{Var} \bigl ( \mathcal{H}^{d-1} (\{ f_n = 0 \} ) \bigr )}{n^2} &= \E_{X,Y} \left [ \operatorname{Cov}(\mathcal{Z} (g_{n,X}), \mathcal{Z}(g_{n,Y})) \right ] \\
        & = \E_{\P\otimes \P_{X,Y}}[\mathcal{Z} (g_{n,X})\mathcal{Z} (g_{n,Y})]-\E_{\P\otimes \P_X}[\mathcal{Z} (g_{n,X})]^2 \, ,
    \end{align*}
    converges, as $n$ goes to $+\infty$, to $\operatorname{Cov}(\mathcal{Z}(g_{\alpha,1}^\infty),\mathcal{Z}(g_{\alpha,2}^\infty)) =\E[\mathcal{Z}(g^\infty_{\alpha,1})\mathcal{Z}(g^\infty_{\alpha,2})]-c_d(\alpha)^2$.
\end{proof}

\begin{remark}\label{vdzero}
    By Remark \ref{marginal-inde}, when $\alpha = 2$, the processes $g_{2,1}^\infty$ and $g_{2,2}^\infty$ are independent, hence so are their respective nodal volumes and thus we get $\mathcal{V}_d(2)=0$.
\end{remark}

\subsection{Functional series representation of the marginals of the limiting process}\label{sec.serie-rep}
In this section, we use a \emph{Ferguson--Klass--LePage} series representation (see, e.g., \cite[Section~3.10]{ST1994}) to realize the limiting pair $(g_{\alpha,1}^\infty,g_{\alpha,2}^\infty)$ as two coupled random series of sinusoids, in a functional sense. This representation makes their dependence structure explicit and allows us to express $\mathcal V_d(\alpha)$ as the variance of the conditional expectation of the nodal volume of one of the marginal. We refer the reader to \cite{ST1994} for a detailed treatment of the objects introduced in this section.

\medskip  

Recall that the random process $\bigl ((g^\infty_{ \alpha,1}(t),g^\infty_{\alpha,2}(t)) \bigr )_{t \in \mathbb T^d}$ has characteristic function of the form $e^{-Z(\lambda,t,\mu,s)}$ with
    \begin{align*}
        Z(\lambda, t , \mu ,s ) =  2\ell_\alpha z_{\alpha} \int_{[0,1]^d} \E[ |A(X,Y,w)|^\alpha ] \, \dd w \, ,
    \end{align*}
    where
    \begin{align*}
        A(x,y,w) &:= \sum_{j=1}^p \lambda_j \, \cos\left ( x + t_j \cdot w \right)  + \sum_{\ell=1}^r \mu_\ell \, \cos \left ( y +s_\ell \cdot w \right ) \, .
    \end{align*}
Now, denote by $m$ the probability measure on $ \T \times \T\times [0,1]^d $ defined by
\begin{align*}
    m(\dd x, \dd y,\dd w) := \frac{1}{(2\pi)^2} \, \dd x\,  \dd y \, \dd w \, .
\end{align*}
We have the following equality in distribution.
\begin{lemma}
    Let $\alpha$ be an element of $(0,2)$. Then the joint finite-dimensional distributions of $(g_{\alpha,1}^\infty, g_{\alpha,2}^\infty)$ are equal to those of $(I_1,I_2)$, where 
\begin{align*}
    \begin{cases}
       I_1(t) := (2\ell_\alpha z_\alpha)^{\frac{1}{\alpha}} \int_{[0,1]^d\times \T^2} \cos(x + w \cdot t) \, \mathcal{M}_\alpha(\dd x, \dd y,\dd w)\,, \vspace{2mm} \\ 
   I_2(t) := (2\ell_\alpha z_\alpha)^{\frac{1}{\alpha}}  \int_{[0,1]^d\times \T^2} \cos(y + w \cdot t) \, \mathcal{M}_\alpha(\dd x, \dd y,\dd w) \, ,
   \end{cases}
\end{align*}
for every $t\in \T^d$, with $\mathcal{M}_\alpha$ an $\alpha$-stable random measure with control measure $m$ and skewness intensity $0$.
\end{lemma}
\begin{proof}   
Notice that the functions 
\begin{equation*}
    \begin{cases}
        (w,x,y) \longmapsto (2\ell_\alpha z_\alpha)^{\frac{1}{\alpha}}\cos(x+w\cdot t) \, , \vspace{2mm} \\
        (w,x,y) \longmapsto (2\ell_\alpha z_\alpha)^{\frac{1}{\alpha}}\cos(y+w\cdot t) \, ,
    \end{cases}
\end{equation*}
are both in $L^\alpha([0,1]^d \times \T^2,m)$. Hence, by \cite[Proposition~3.4.2]{ST1994}, we obtain that the vector
\begin{align*}
    \bigl (g^\infty_{\alpha,1}(t_1), \ldots, g^\infty_{\alpha,1}(t_p), g^\infty_{\alpha,2}(s_1),\ldots, g^\infty_{\alpha,2}(s_\ell) \bigr ) \, ,
\end{align*}
has the same distribution as 
\begin{align*}
    \bigl( I_1(t_1),\ldots, I_{1}(t_p), I_2(s_1) , \ldots, I_2(s_\ell) \bigr ) \, 
\end{align*}
in $\R^{p+\ell}$.
\end{proof}
Then, using the Ferguson--Klass--LePage series representation, we obtained the next result.
\begin{proposition}
    Let $\alpha$ be an element of $(0,2)$. Then $(I_1,I_2)$ has the same finite-dimensional distribution as $(S_1,S_2)$, defined by
    \begin{align}\label{def-S1}
   \begin{cases}
       S_1(t) := (2z_\alpha)^{\frac{1}{\alpha}} \sum_{i=1}^{+\infty}  \Gamma_i^{-\frac{1}{\alpha}} \cos( V_{i,1} + V_{i,3} \cdot t)\,, \vspace{3mm}\\
    S_2(t) := (2z_\alpha)^{\frac{1}{\alpha}} \sum_{i=1}^{+\infty}  \Gamma_i^{-\frac{1}{\alpha}} \cos( V_{i,2} + V_{i,3} \cdot t)\,,
   \end{cases} 
\end{align}
where $(\Gamma_i)_{i\geq1}$ a sequence of arrival times of a Poisson process with intensity $1$, $(V_i)_{i\geq 1}$  a sequence of i.i.d. random variables with distribution $m$, and where the series converge almost surely, for every $t \in \T^d$.
\end{proposition}
\begin{proof}
Consider $(\Gamma_i)_{i\geq1}$ a sequence of arrival times of a Poisson process with intensity $1$, $(V_i)_{i\geq 1}$  a sequence of i.i.d. random variables with distribution $m$, and $(\varepsilon_i)_{i\geq 1}$ a sequence of i.i.d. Rademacher random variables. Suppose that the sequences are mutually independent as well. Consider the series 
\begin{align*}
   \begin{cases}
       \tilde{S}_1(t) := (2z_\alpha)^{\frac{1}{\alpha}} \sum_{i=1}^{+\infty} \varepsilon_i \Gamma_i^{-\frac{1}{\alpha}} \cos( V_{i,1} + V_{i,3} \cdot t) \, , \vspace{3mm} \\
    \tilde{S}_2(t) := (2z_\alpha)^{\frac{1}{\alpha}} \sum_{i=1}^{+\infty} \varepsilon_i \Gamma_i^{-\frac{1}{\alpha}} \cos( V_{i,2} + V_{i,3} \cdot t) \, .
   \end{cases} 
\end{align*}
Then, for every fixed $t\in \T^d$, by \cite[Theorem~3.10.1]{ST1994}, the series $\tilde{S}_1(t)$ and $\tilde{S}_2(t)$ converge almost surely, and by \cite[Corollary~3.10.2]{ST1994}, the $\R^2$-valued random process $(I_1,I_2)$ has the same finite-dimensional distribution as $(\tilde{S}_1,\tilde{S}_2)$.

Notice that
\begin{align*}
    \begin{cases}
        \varepsilon_i\cos(V_{i,1} + V_{i,3} \cdot t) = \cos(V_{i,1}+\pi \one_{\{\varepsilon_i=-1\}} + V_{i,3} \cdot t) \, ,\vspace{3mm}\\
    \varepsilon_i\cos(V_{i,2} + V_{i,3} \cdot t) = \cos(V_{i,2}+\pi \one_{\{\varepsilon_i=-1\}} + V_{i,3} \cdot t)\,.
    \end{cases}
\end{align*}
Consider the modified coordinates $\tilde{V}_{1,i}:= V_{i,1}+\pi \one_{\{\varepsilon_i=-1\}}$ and $\tilde{V}_{2,i}:= V_{i,2}+\pi \one_{\{\varepsilon_i=-1\}}$. By invariance by translation by $\pi$, and by independence, the vector $(\tilde{V}_{1,i},\tilde{V}_{1,i})$ still has an uniform distribution over $\T^2$. Then, by independence with respect to $(\Gamma_i)_{i\geq 1}$, we deduce that $(I_1,I_2)$ has the same finite-dimensional distributions as $(S_1,S_2)$, where
\begin{align*}
   \begin{cases}
       S_1(t) := (2z_\alpha)^{\frac{1}{\alpha}} \sum_{i=1}^{+\infty}  \Gamma_i^{-\frac{1}{\alpha}} \cos( V_{i,1} + V_{i,3} \cdot t)\,, \vspace{3mm}\\
    S_2(t) := (2z_\alpha)^{\frac{1}{\alpha}} \sum_{i=1}^{+\infty}  \Gamma_i^{-\frac{1}{\alpha}} \cos( V_{i,2} + V_{i,3} \cdot t)\,,
   \end{cases} 
\end{align*}
converge almost surely for every fixed $t$.
\end{proof}
Finally, we prove that the series in \eqref{def-S1} converge in $\mathscr{C}^1(\T^d)$ almost surely.
\begin{proposition}
    Let $\alpha$ be an element of $(0,2)$. Then the series in \eqref{def-S1} converge in $\mathscr{C}^k(\T^d)$ almost surely, for every integer $k\geq 0$.
\end{proposition}
\begin{proof}
    For $j \in \{1,2\}$ and $i \in \N^*$, let $X_{i,j}:\R^d \rightarrow \R$ be the random function defined by
\begin{align*}
    X_{i,j}(t) := (2z_\alpha)^{\frac{1}{\alpha}}\Gamma_i^{-\frac{1}{\alpha}} \cos(V_{i,j} + V_{i,3} \cdot t) \,,
\end{align*}
and denote by $S_{n,j}$ the partial sum $\sum_{i=1}^n X_{i,j}$.

Fix $k \in \N$ and a compact set $K \subseteq \R^d$, and let us show that the partial sums $S_{1,n},S_{2,n}$ converge in the Sobolev space $H^m(K)$, conditionnally to $(\Gamma_i)_{i\geq 1}$ and $(V_{i,3})_{i\geq 1}$. Denote by $\mathcal{G}$ the $\sigma$-algebra $\sigma(\Gamma_i,V_{i,3}, i\geq 1)$. 
Reusing the computations already done in Section \ref{sec.prelim-sobol}, we have
\begin{align*}
    \forall i \in \N^*,\quad \E \left[ \| X_{i,j} \|_{H^m(K)}^2 \mid \mathcal{G}\right ] \leq (2z_\alpha)^{\frac{2}{\alpha}} |K| \binom{m+d}{d}\Gamma_i^{-\frac{2}{\alpha}} \, .
\end{align*}
The serie $\sum_i \Gamma_i^{-2/\alpha}$ converges almost surely since, by the law of large numbers,
\begin{align}\label{conv-gamma}
    \underset{n\to+\infty}{\lim} \, \frac{\Gamma_i}{i} =1 \, \qquad \text{a.s.}
\end{align}
Indeed, by \cite[Theorem~2.4.3]{Norris1997}, the interarrival times $\Gamma_i-\Gamma_{i-1}$, with $\Gamma_0=0$, are independent exponential random variables with mean one. Hence $\Gamma_j=\sum_{i=1}^{j}(\Gamma_i-\Gamma_{i-1})$ and the strong law of large numbers yields the almost sure convergence \eqref{conv-gamma}.

Now, one has 
\begin{align}\label{proba-estimate}
    \P \left ( \underset{p\geq 1}{\sup} \, \|S_{n+p,j}-S_{n,j}\|_{H^m(K)} > \varepsilon  \mid \mathcal{G}\right ) & \leq \frac{1}{\varepsilon^2} \sum_{i=n+1}^{+\infty} \E\left [ \|X_{i,j}\|_{H^m(K)}^2 \mid \mathcal{G} \right ] \nonumber\\
    & \leq \frac{(2z_\alpha)^{\frac{2}{\alpha}} }{\varepsilon^2}|K| \binom{m+d}{d}\sum_{i=n+1}^{+\infty}\Gamma_i^{-\frac{2}{\alpha}} \, ,
\end{align}
for every $n \in \N^*$. Since the series of general term $\left (\Gamma_i^{-\frac{2}{\alpha}}\right )_{i\geq 1}$ converges almost surely, by a conditional Borel--Cantelli's lemma, we obtain the almost sure convergence in $H^m(K)$. Indeed, choose $n_0>0$ such that 
\begin{align*}
   (2z_\alpha)^{\frac{2}{\alpha}}|K| \binom{m+d}{d}\sum_{i=n+1}^{+\infty}\Gamma_i^{-\frac{2}{\alpha}} \leq 2^{-4n} \, ,
\end{align*}
for every integer $n\geq n_0$. Then, consider the sets 
\begin{align*}
    A_n := \bigl \{ \underset{p\geq 1}{\sup} \, \|S_{n+p,j}-S_{n,j}\|_{H^m(K)} > 2^{-n} \bigr \}\,.
\end{align*}
Using \eqref{proba-estimate} with $\varepsilon = 2^{-n}$, we get 
\begin{align*}
    \forall n \in \N^*,\quad \P(A_n \mid \mathcal{G} ) \leq 2^{-2n}\, ,
\end{align*}
hence $\sum_{n=1}^{+\infty} \P(A_n \mid \mathcal{G}) <+\infty$, almost surely. By Borel--Cantelli, we get that almost surely, there exists $n_0>0$ such that for every integer $n\geq n_0$, 
\begin{align*}
    \underset{p\geq 1}{\sup} \, \|S_{n+p,j}-S_{n,j}\|_{H^m(K)} \leq 2^{-n}\,.
\end{align*}
We reap the convergence almost surely of the series in $H^m(K)$. Then by a Sobolev embedding argument, for $m$ big enough, we retrieve the convergence in distribution in $\mathscr{C}^k(K)$, for all $k$.
\end{proof}

This functional convergence result lead to the following corollary.

\begin{corollary}\label{cor:v_d-var}
    Let $\alpha$ be an element of $(0,2)$. Then 
    \begin{align*}
        \mathcal{V}_d(\alpha) = \operatorname{Var}\left (\E \left [\mathcal{Z}(S_1) \mid \mathcal{G}\right ] \right ) \, ,
    \end{align*}
    where $S_1$ is defined in \eqref{def-S1}.
\end{corollary}
\begin{proof}
    Write
\begin{align*}
    \mathcal{V}_d(\alpha) = \operatorname{Cov}(\mathcal{Z}(g_{\alpha,1}^\infty),\mathcal{Z}(g_{\alpha,2}^\infty)) = \operatorname{Cov}(\mathcal{Z}(S_{1}),\mathcal{Z}(S_2)) \, .
\end{align*}
Conditionally to $\mathcal{G}$, the series $S_1$ and $S_2$ are i.i.d., hence so are $\mathcal{Z}(S_1)$ and $\mathcal{Z}(S_2)$. Consequently, using the standard conditional decomposition of the covariance, we get
\begin{align*}
    \operatorname{Cov}(\mathcal{Z}(S_{1}),\mathcal{Z}(S_2)) &= \E\left [ \operatorname{Cov} \left ( \mathcal{Z}(S_1),\mathcal{Z}(S_2) \mid \mathcal{G}\right ) \right ] + \operatorname{Cov}\left ( \E\left [\mathcal{Z}(S_1) \mid \mathcal{G} \right ],\E\left [\mathcal{Z}(S_2) \mid \mathcal{G} \right ] \right ) \\
    & = \operatorname{Var}\left (\E \left [\mathcal{Z}(S_1) \mid \mathcal{G}\right ] \right ) \, .
\end{align*}
\end{proof}

More generally, we establish the following convergence result for $\mathcal{H}^{d-1}(\lbrace f_n = 0 \rbrace )/n$ as $n\to+\infty$, revealing a phenomenon that contrasts with the almost sure asymptotic behavior established in \cite{AP2021} for $\alpha=2$. Moreover, as we will show in the next section, the limiting random variable is nondegenerate.

\begin{proposition}\label{prop:conv-distrib-nodal}
    Let $\alpha \in (0,2)$. Then 
    \begin{align*}
        W_{p} \left ( \frac{\mathcal{Z}(f_n)}{n},\,\E\left [ \mathcal{Z}(S_1) \mid \mathcal{G} \right ] \right )\xrightarrow[n\to +\infty]{} 0  \, ,
    \end{align*}
    for every integer $p>0$, where $W_p$ denotes the Wasserstein distance\footnote{For a definition, see for instance \cite[Definition 6.1]{Villani2009}.} of order $p$.
\end{proposition}
\begin{proof}
   Let $(X_i)_{i\geq 1}$ be a sequence of i.i.d. random variables uniformly distributed on $\T^d$, independent of the coefficients $(a_k,b_k)_{k}$. Using the same arguments than in Sections \ref{sec.formula-var} and \ref{sec.serie-rep}, one can show that, for every $m\geq 1$, the vector $(g_{n,X_1}, \ldots, g_{n,X_m})$ converges in distribution to a nondegenerate vector $(S_1, \ldots, S_m)$, with respect to the product $\mathscr{C}^1$-topology on $\mathscr{C}^1(\T^d)^m$, where conditionally on $\mathcal{G}$, the random variables $(S_i)_{i\geq 1}$ are independent and identically distributed.

   Now, consider
   \begin{align*}
       Y_{n,m} := \frac{1}{m} \sum_{\ell=1}^m \mathcal{Z}(g_{n,X_\ell}) \, , \qquad Y_{m} := \frac{1}{m} \sum_{\ell=1}^m \mathcal{Z}(S_\ell) \, ,
   \end{align*}
   for every integer $n,m \geq 1$, and denote
   \begin{align*}
       U_n := \frac{\mathcal{Z}(f_n)}{n}\, , \qquad V := \E[\mathcal{Z}(S_1)\mid \mathcal{G}] \, .
   \end{align*}
   Then, by continuity of the nodal domain, one has
   \begin{align}\label{aux:conv-Ym}
       \forall m\geq 1, \quad Y_{n,m} \xrightarrow[n\to +\infty]{\mathrm{law}} Y_m \, .
   \end{align}
   Conditioning with respect to $\mathcal{E} :=\sigma \bigl ( (a_k,b_k)_{k} \bigr )$, and using the independence between the coefficients and $X_1, \ldots, X_m$, one has
   \begin{align}\label{aux:bound-Ynm}
       \forall n \geq 1, \;\forall m \geq 1, \quad \E \left [ \left | Y_{n,m} - U_n\right |^2 \right ] = \frac{1}{m} \E \left [ \operatorname{Var}_{X_1}( \mathcal{Z}(g_{n,X_1}) \right ] \leq \frac{C_1}{m} \, , 
   \end{align}
   where $C_1>0$ is obtained using the uniform moment bounds from Proposition \ref{prop:moment_d}. Indeed, by Corollary \ref{cor:prob_rep_nodal_d}, we have
   \begin{align*}
       Y_{n,m} - U_n = \frac{1}{m} \sum_{\ell = 1}^m \bigl (\mathcal{Z}(g_{n,X_{\ell}})- \E[\mathcal{Z}(g_{n,X_{\ell}})] \bigr ) \, .
   \end{align*}
   Since, for $k \neq \ell$, $g_{n,X_k}$ and $g_{n,X_\ell}$ are independent conditionally to $\mathcal{E}$, we get
   \begin{align*}
       \E \left [ \left | Y_{n,m} - U_n\right |^2 \mid \mathcal{E} \right ] &= \frac{1}{m^2} \sum_{k,\ell = 1}^m \E \left [ (\mathcal{Z}(g_{n,X_{k}})- \E[\mathcal{Z}(g_{n,X_{k}})])(\mathcal{Z}(g_{n,X_{\ell}})- \E[\mathcal{Z}(g_{n,X_{\ell}})]) \mid \mathcal{E} \right ] \\
       & = \frac{1}{m^2} \sum_{\ell = 1}^m \E \left [ (\mathcal{Z}(g_{n,X_{\ell}})- \E[\mathcal{Z}(g_{n,X_{\ell}})])^2 \mid \mathcal{E} \right ] = \frac{1}{m^2} \sum_{\ell = 1}^m \operatorname{Var}_{X_{\ell}}(\mathcal{Z}(g_{n,X_{\ell}})) \, ,
   \end{align*}
   where in the last equality we use the independence of $X_\ell$ with $\mathcal{E}$. Finally, taking the expectation on both sides, we get \eqref{aux:bound-Ynm}. Similarly, conditioning with respect to $\mathcal{G}$ leads to
   \begin{align}\label{aux:bound-Ym}
       \forall m \geq 1, \quad \E\left [ \left | Y_m - V \right |^2 \right ] = \frac{1}{m} \E \left [ \operatorname{Var}(\mathcal{Z}(S_1) \mid \mathcal{G} ) \right ] \leq \frac{C_2}{m} \, ,
   \end{align}
   where one can take $C_2 := \E[ \mathcal{Z}(S_1)^2] >0$.
   Now let $h:\R \rightarrow\R$ be a bounded $1$-Lipschitz function. One has
   \begin{eqnarray*}
       && |\E[h(U_n)]-\E[h(V)] | \\
       && \leq |\E[h(U_n)]-\E[h(Y_{n,m})] |+|\E[h(Y_{n,m})]-\E[h(Y_m)] |+|\E[h(Y_m)]-\E[h(V)] | \\
       && \leq \E[|U_n-Y_{n,m}|] +|\E[h(Y_{n,m})]-\E[h(Y_m)] |+\E[|Y_{m}-V|]\\
       && \leq \frac{\sqrt{C_1} + \sqrt{C_2}}{\sqrt{m}} + |\E[h(Y_{n,m})]-\E[h(Y_m)] \, ,
   \end{eqnarray*}
   using the Cauchy-Schwarz inequality and \eqref{aux:bound-Ynm}, \eqref{aux:bound-Ym}. Taking the limsup as $n\to+\infty$ and using the convergence \eqref{aux:conv-Ym}, then letting $m\to+\infty$, we obtain
   \begin{align*}
       \underset{n\to+\infty}{\limsup}  \,|\E[h(U_n)]-\E[h(V)] | = 0 \, ,
   \end{align*}
   thus establishing the convergence in distribution of $(U_n)$ to $V$. To prove the convergence in the Wasserstein-$p$ distance, we use the common criteria of convergence of moments of order $p$ (see e.g. \cite[Theorem 6.9]{Villani2009}). Using Jensen's inequality, one has
   \begin{align*}
       \E \left [ \left ( \frac{\mathcal{Z}(f_n)}{n} \right )^q \right ] = \E \left [  \left ( \E_X[\mathcal{Z}(g_{n,X}) ] \right )^q  \right ] \leq \E \left [   \E_X[\mathcal{Z}(g_{n,X})^q  ] \right ] \, , 
   \end{align*}
   hence, by Proposition \ref{prop:moment_d},
   \begin{align*}
       \underset{n \geq 1}{\sup} \, \E \left [ \left ( \frac{\mathcal{Z}(f_n)}{n} \right )^q \right ] < +\infty \, ,
   \end{align*}
   for every integer $q\geq 1$. In particular, for every integer $p \geq 1$, the family $(U_n^p)_{n\geq 1}$ is uniformly integrable. That concludes the proof.
\end{proof}

\subsection{Non-degeneracy of the conditional mean}\label{sec.non-deg}

In this section, we prove that the conditional expectation $\E \left [\mathcal{Z}(S_1) \mid \mathcal{G}\right ]$ is non-degenerate, thus implying that $\mathcal{V}_d(\alpha) >0$. Before stating the result, we need the following lemma about a more explicit bound for $c_d(\alpha)$.

\begin{lemma}\label{lemma:bound-calpha}
For every $\alpha \in (0,2]$, one has
\begin{align*}
    c_d(\alpha)\leq \frac{(2\pi)^d}{\sqrt{3\pi}} \sqrt{\frac{d}{2}}\,.
\end{align*}
\end{lemma}
\begin{proof}
    Using Proposition \ref{prop:monotony}, one has
\begin{align*}
    c_d(\alpha)<\frac{(2\pi)^d \Gamma\left ( \frac{d+1}{2} \right )}{2 \pi^{\frac{d+1}{2}}}  \int_{\mathbb{S}^{d-1}} \left ( \int_{[0,1]^d} (\omega \cdot v)^2 \, \dd v \right )^{\frac{1}{2}} \, \dd \omega \, .
\end{align*}
By Cauchy--Schwarz inequality, one has
\begin{align*}
    \int_{\mathbb{S}^{d-1}} \left ( \int_{[0,1]^d} (\omega \cdot v)^2 \, \dd v \right )^{\frac{1}{2}} \, \dd \omega \leq \left ( s_{d-1} \int_{\mathbb{S}^{d-1}} \int_{[0,1]^d} (\omega \cdot v)^2 \, \dd v \, \dd \omega\right )^{\frac{1}{2}} \, ,
\end{align*}
where $s_{d-1} = |\mathbb{S}^{d-1}| = \tfrac{2\pi^{d/2}}{\Gamma(d/2)}$. Using the symmetry of the sphere, we have
\begin{align*}
    \int_{\mathbb{S}^{d-1}} (\omega \cdot v)^2 \, \dd \omega = \frac{s_{d-1}}{d}\|v\|^2 \, ,
\end{align*}
hence, by Fubini's theorem,
\begin{align*}
    \int_{\mathbb{S}^{d-1}} \int_{[0,1]^d} (\omega \cdot v)^2 \, \dd v \, \dd \omega =  \frac{s_{d-1}}{d} \int_{[0,1]^d}\|v\|^2 \, \dd v = \frac{s_{d-1}}{3} \, .
\end{align*}
Therefore, we obtain
\begin{align*}
    c_d(\alpha) \leq \frac{(2\pi)^d \Gamma\left ( \frac{d+1}{2} \right )}{2 \pi^{\frac{d+1}{2}}} \frac{s_{d-1}}{\sqrt{3}} = \frac{(2\pi)^d}{\sqrt{3\pi}} \frac{\Gamma \left (\frac{d+1}{2} \right )}{\Gamma \left ( \frac{d}{2} \right )} \leq \frac{(2\pi)^d}{\sqrt{3\pi}} \sqrt{\frac{d}{2}} \quad \left ( < \frac{(2\pi)^d\sqrt{d}}{\pi}\, \right ).
\end{align*}
\end{proof}
To prove the final result, we use the framework of Poisson stochastic analysis. For more details about the objects introduced, we refer the reader to the books \cite{PR2016,LP2017}.
\begin{proposition}\label{prop:var-non-degenerate}
    Let $\alpha$ be an element of $(0,2)$. Then $\mathcal{V}_d(\alpha)>0$.
\end{proposition}
\begin{proof}
    Consider the Poisson process $\Pi$ on $\R_+ \times [0,1]^d$ defined by
	\begin{align*}
		\Pi := \sum_{i=1}^{+\infty} \delta_{(R_i,V_{i,3})} \, ,
	\end{align*}
    where $R_i := (2z_\alpha)^{\frac{1}{\alpha}} \Gamma_i^{-\frac{1}{\alpha}}$. It has intensity measure 
\begin{align*}
    \nu(\dd r, \dd w) := 2\alpha z_\alpha r^{-1-\alpha} \, \dd r \, \dd w\,.
\end{align*}
and $\sigma(\Pi) = \mathcal{G}$. Hence, there exists a measurable function $M$ such that  $\E\left [\mathcal{Z}(S_1)\mid \mathcal{G}\right ] = M(\Pi)$.

Suppose $\mathcal{V}_d(\alpha) = 0$. Then, one has
\begin{align*}
   M(\Pi) = c_d(\alpha) \,,
\end{align*}
almost surely. Let $B$ be a measurable subset of $\R_+ \times [0,1]^d$ such that $\nu(B)<+\infty$. Using the Mecke equation\footnote{See for instance \cite[Theorem 4.1]{LP2017}.} with the function
\begin{align*}
    f(x,\Pi) = \one_B(x) \one_{\{M(\Pi)\neq c_d(\alpha)\}}\, ,
\end{align*}
we deduce
\begin{align*}
    \E \left [ \int_E f(x,\Pi) \, \Pi(\dd x)\right ] = \int_E \E\left [ f(x, \Pi + \delta_x)\right ]\, \nu(\dd x) = \int_B \P\bigl (M(\Pi+\delta_x) \neq c_d(\alpha)\bigr ) \, \nu(\dd x) \,.
\end{align*}
Since
\begin{align*}
     \E \left [ \int_E f(x,\Pi) \, \Pi(\dd x)\right ]  = \E\left[ \Pi(B) \one_{\{M(\Pi)\neq c_d(\alpha)\}}\right ] = 0\, ,
\end{align*}
we get $ M(\Pi +\delta_x) = c_d(\alpha)$, for $\nu$-almost every $x$ in $B$. By a standard argument, we deduce 
$$M(\Pi +\delta_x) = c_d(\alpha)$$
almost surely, for $\nu$-almost every $x$ in $\R_+\times [0,1]^d$.

For $x = (r,w)$, one has
\begin{align*}
    M(\Pi+\delta_{(r,w)}) = \E\left[ \mathcal{Z}(S_1+r\cos(V+w\cdot t)) \mid \Pi \right ] \, ,
\end{align*}
where $V$ is an additional uniformly distributed random variable on $\T$, independent of the rest. We have then
\begin{align}\label{mecke-zero}
    \E\left[ \mathcal{Z}(S_1+r\cos(V+w\cdot t)) \right ] = c_d(\alpha)\,,
\end{align}
for $\nu$-almost every $(r,w)$. Le $D \subset [0,1]^d$ be a subset of Lebesgue measure $1$ such that \eqref{mecke-zero} is verified for almost every $r>0$. Fix $w \in D$. Then we can choose a sequence $(r_n)_{n\geq 1}$ of elements of $\R_+^*$ such that $r_n \to +\infty$, and 
\begin{align*}
    \E\left [ \mathcal{Z}(S_1+r_n\cos(V+w \cdot t ))\right ] = c_d(\alpha) \,,
\end{align*}
for every integer $n\geq 1$. Denote by $h_{V,w}$ the function $t \mapsto \cos(V+w\cdot t)$. One has then
\begin{align*}
    \E\left [ \mathcal{Z}\left (\frac{S_1}{r_n}+h_{V,w} \right )\right ] = c_d(\alpha) \,,
\end{align*}
for every integer $n\geq 1$. Since $r_n$ goes to infinity, one gets
\begin{align*}
    \frac{S_1}{r_n}+h_{V,w} \xrightarrow[n\to +\infty]{\text{a.s., in $\mathscr{C}^1(\T^d)$}} h_{V,w}\, .
\end{align*}
Since $h_{V,w}$ has nondegenerate zeroes, we deduce the convergence of the associated nodal domains. Then by Fatou's lemma, we deduce
\begin{align}\label{min-cd}
    \E \left [ \mathcal{Z}(h_{V,w} )\right ] \leq \underset{n\to+\infty}{\liminf} \, \E \left [ \mathcal{Z}\left (h_{V,w} + \frac{S_1}{r_n} \right )\right ] = c_{d}(\alpha) \, .
\end{align}
Furthermore, using Kac--Rice's formula, we have
\begin{align*}
    \E \left [ \mathcal{Z}(h_{V,w} )\right ] = \frac{(2\pi)^d \|w\|}{\pi} \,.
\end{align*}
Taking the supremum over $w \in D$, we get
\begin{align*}
    \frac{(2\pi)^d\sqrt{d}}{\pi} \leq c_d(\alpha) \, ,
\end{align*}
which contradicts the bound from Lemma \ref{lemma:bound-calpha}. Consequently, we get $\mathcal{V}_d(\alpha)>0$, for every $\alpha \in (0,2)$.
\end{proof}
From Proposition \ref{prop:var-non-degenerate}, we deduce Theorem \ref{thm:variance-alpha}. 

\section*{Acknowledgements}

J.A., P.M. and G.P. warmly thank V.H.P. for his hospitality during their visit to the Vietnam Academy of Science and Technology in May 2026 where most of this work was carried out in May 2026. They also thank the International Center for Research and Postgraduate Training in Mathematics (ICRTM), Institute of Mathematics, Vietnam Academy of Science and Technology for funding their stay. Additionally, the authors would like to thank Giovanni Peccati for fruitful discussions about the variance. P.M. is a FRIA grantee of the Fonds de la Recherche Scientifique -- FNRS. This work was supported by the ANR grant LESSBIG, ANR-25-CE40-1607.

\section*{AI disclosure}

The authors did not use generative artificial intelligence in the development of the mathematical arguments, proofs, or results presented in this article which were mostly achieved during May 2026. AI-assisted tools were used only to support bibliographic searches and to produce the numerical simulations shown in Figures~\ref{fig:c_1} and~\ref{fig1:variance}.

\bibliographystyle{plain}

\bibliography{bibliography}

\appendix

\section{Adaptation of the proof of \cite[Theorem 2.1]{NNS2013}}\label{s:nns_proof}

In this section, we explain how to adapt Theorem 2.1 from \cite{NNS2013} to our setting of Rademacher trigonometric series. Rather than adapting the theorem to random trigonometric functions $f:\T^d \rightarrow \R$ in arbitrary dimension, we restrict ourselves to the case $d=1$ and then use an additional argument to deduce the desired logarithmic integrability. The most straightforward approach would be to consider functions $f:\T \rightarrow \mathbb{C}$ of the form \begin{align*}
 f(t) = \sum_{k=1}^{+\infty} \varepsilon_k \, a_k \cos(kt)+\eta_k \, b_k \sin(k t), \quad t \in \T\, , 
\end{align*} 
where $(\varepsilon_k)_{k\geq 1}$ and $(\eta_k)_{k\geq 1}$ are iid Rademacher random variables, while $(a_k)_{k\geq 1}$ and $(b_k)_{k\geq 1}$ are sequences of complex numbers. However, this approach leads to several difficulties arising from the differences between $\cos, \sin $ and the complex exponential $e^{i\theta}$. In particular, the latter has modulus one, whereas the former do not. 

To circumvent these difficulties, we introduce an additional random sequence and combine the resulting objects in a suitable way.

\subsection{The setting}
 Let us fix a probability space $(\Omega, \mathcal{P})$. Let $M$ be a positive integer. Let $\ell_1, \ldots, \ell_M$ be positive distinct integers and let $\theta_1, \ldots, \theta_M$ be real numbers. For every $k\in \{1,\ldots,M\}$, set 
\begin{align}\label{eq:modified.base.nns}
    \begin{cases}
        \varphi_{(k,0)}(\omega,x) & = \sqrt{2}\, \varepsilon_{k}(\omega)\bigl ((\tau_{k}(\omega)\cos (\ell_k x + \theta_k) + (1-\tau_{k}(\omega))\sin(\ell_k x + \theta_k)\bigr ) \, ,\vspace{2mm} \\ 
    \varphi_{(k,1)}(\omega,x) & = \sqrt{2}\, \eta_{k}(\omega)\bigl ((\tau_{k}(\omega)\sin (\ell_k x + \theta_k) + (1-\tau_{k}(\omega))\cos(\ell_k x + \theta_k) \bigr ) \, ,
    \end{cases}
\end{align}
where $(\varepsilon_k,\eta_k)_{1\leq k \leq M}$ are iid Rademacher random variables, $(\tau_k)_{k\geq 1}$ iid Bernoulli, defined on $(\Omega, \mathcal{P})$.

Denote by $\Lambda$ the set $\{1,\ldots,M\} \times \{0,1\}$. In the following, we will adapt Theorem 2.1 from \cite{NNS2013} for function $f:\T \rightarrow \mathbb{C}$ of the form  
\begin{align}\label{eq:rad_trig_series_gen}
    f = \sum_{\alpha \in \Lambda} a_\alpha \varphi_{\alpha} \, , \quad (a_\alpha)\in \ell^2(\Lambda) \,.
\end{align}

\subsection{The adapted theorem and extension of moments to multivariate functions}
 Before stating the result, let us settle some extra notations:
\begin{itemize}
\item denote by $(Q, \mu)$ the product measure space $(\Omega\times \T, \mathcal{P}\otimes m_1)$, where $m_1$ is the normalized Haar measure on $\T$ ;
\item denote by $\mathcal{F}$ the closed subspace of $L^2(Q)$ whose elements are the functions $f$ of the form \eqref{eq:rad_trig_series_gen}.
\end{itemize}
We will also use notations from \cite{NNS2013} without reminding it. Note that $(\varphi_\alpha)_{\alpha\in\Lambda}$ forms an orthonormal family of $L^2(Q)$. 

The following adaptation of \cite[Theorem 2.1]{NNS2013} holds.

\begin{theorem}[Extension of Theorem 2.1, \cite{NNS2013}]\label{thm:adaptation_nns}
For each $f\in \mathcal{F}$, and for each measurable set $E\subset Q$ of positive measure,
\begin{align}\label{ineq:adaptation_nns}
\int_{Q} |f|^2\, \dd \mu \; \le \; 
\exp \left( C\log^6 \left(\frac2{\mu (E)}\right) \right) \int_E |f|^2\, \dd \mu\, ,
\end{align}
where $C>0$ is an absolute constant.
\end{theorem}
Note that, in \cite[Theorem 2.1]{NNS2013}, they also consider random constants $b\in L^\infty (\Omega)$ with $\| b \|_\infty < \tfrac{1}{20} \| f \|_2$. Since we want to apply the result with $b=0$, we limited our approach to that case, but the fully adapted theorem should also hold, perhaps with a different constant than $\tfrac{1}{20}$.
From Theorem \ref{thm:adaptation_nns}, one can deduce the following desired corollary, for which we give a proof for sake of completeness.
\begin{corollary}[Corollary 2.2, \cite{NNS2013}]\label{cor:nns_log_moment}
    For each $f\in \mathcal{F}$ with $\| f \|_2 = 1$, and for each
$p\ge 1$, there exists an absolute constant $C>0$ such that
\begin{align*}
    \int_{Q} \bigl| \log |f| \bigr|^p\, \dd \mu \; \le \;  (Cp)^{6 p}\, .
\end{align*}
\end{corollary}
\begin{proof}
    Let $f$ be an element of $\mathcal{F}$ such that $\| f \|_2 =1$. Fix $\lambda>0$ and define the set 
    \begin{align*}
        E_\lambda := \left \lbrace (\omega,t)\in Q \;  /\;  |f(\omega,t)| \leq e^{-\lambda} \right \rbrace.
    \end{align*}
    Then, by Theorem \ref{thm:adaptation_nns}, one has
    \begin{align}\label{aux:proof_cor_nns}
        1 = \int_{Q} |f|^2 \dd \mu \;  \leq \; \exp \left ( C \log^6 \left ( \frac{2}{\mu(E_\lambda)} \right ) \right ) \int_{E_\lambda} |f|^2 \dd \mu  \leq \exp \left ( C \log^6 \left ( \frac{2}{\mu(E_\lambda)} \right ) \right ) e^{-2\lambda},
    \end{align}
    where the last inequality is obtained using the definition of $E_\lambda$. Then \eqref{aux:proof_cor_nns} leads to
    \begin{align*}
        \mu(E_\lambda) \; \leq \; 2 e^{-\left (\frac{2\lambda}{C} \right )^{1/6}}\, ,
    \end{align*}
    hence
    \begin{align*}
        \int_{Q} \bigl | \log |f| \bigr |^p \, \dd \mu \; \leq \; p \int_0^{+\infty} \lambda^{p-1} \mu (E_\lambda)\, \dd \lambda \; \leq \; 2p\int_0^{+\infty} \lambda^{p-1} e^{-\left (\frac{2\lambda}{C} \right )^{1/6}}\, \dd \lambda = \frac{2C^{p}}{2^{p}} \, \Gamma(6p+1) \, ,
    \end{align*}
    using the change of variable $t = \left (\tfrac{2\lambda}{C} \right )^{1/6}$, where $\Gamma$ is the gamma function. The bound $(Cp)^{6p}$ follows from the classical Stirling's formula, where $C$ may vary.
\end{proof}

We now prove that Corollary \ref{cor:nns_log_moment} also holds for the multivariate counterpart of $\mathcal{F}$ (denoted $\mathcal{F}_d$, namely, for functions $f:\T^d \rightarrow \mathbb{C}$ of the form \begin{align*} 
f(\omega,x) = \sum_{k\in \Lambda_d} a_k\, \varphi_{(k,0)}(\omega,x) + b_k \, \varphi_{(k,1)}(\omega, x) \, , \quad (\omega,x )\in \Omega \times \T^d\, , \quad (a_k)\in \ell^2(\Lambda_d)\,,
\end{align*} 
where $\Lambda_d \subset \N_{\geq 1}^d$ is a finite set and $\varphi_{(k,0)},\varphi_{(k,1)}$ are defined as in \eqref{eq:modified.base.nns}. More precisely, we fix a family $(\ell_k)_{k\in\Lambda_d}$ of distinct positive integers and a family $(\theta_k)_{k\in\Lambda_d}$ of real numbers, and set
\begin{align*}
    \begin{cases}
        \varphi_{(k,0)}(\omega,x) & = \sqrt{2}\, \varepsilon_{k}(\omega)\bigl ((\tau_{k}(\omega)\cos (\ell_k \cdot x + \theta_k) + (1-\tau_{k}(\omega))\sin(\ell_k \cdot x + \theta_k)\bigr ) \, ,\vspace{2mm} \\ 
    \varphi_{(k,1)}(\omega,x) & = \sqrt{2}\, \eta_{k}(\omega)\bigl ((\tau_{k}(\omega)\sin (\ell_k \cdot x + \theta_k) + (1-\tau_{k}(\omega))\cos(\ell_k \cdot x + \theta_k) \bigr ) \, ,
    \end{cases}
\end{align*}
where $(\varepsilon_k,\eta_k)_{k\in\Lambda_d}$ are iid Rademacher random variables and $(\tau_k)_{k\in\Lambda_d}$ iid Bernoulli of parameter $\tfrac{1}{2}$, defined on $(\Omega, \mathcal{P})$. Denoting $\Lambda^{01}_d$ the set $\Lambda_d \times \{0,1\}$, observe that the family $(\varphi_{\alpha})_{\alpha\in\Lambda^{01}_d}$ is also orthonormal in $L^2(Q_d,\mu_d)$, where $(Q_d,\mu_d)$ denoted the product probability space $(\Omega \times \T^d, \mathcal{P}\otimes m_d)$ and $m_d$ is the normalized Haar measure on $\T^d$. 

Applying Corollary \ref{cor:nns_log_moment} to the sections $(\omega,x_1) \mapsto f(\omega,x)$ yields the following multivariate extension.

\begin{proposition}\label{prop:log_moment_d}
Let $f$ be an element of $\mathcal{F}_d$ such that $\|f\|_2 = 1$. Then there exist an absolute constant $C>0$ such that, for every integer $p\geq 1$,
    \begin{align*}
         \int_{Q_d} \bigl |\log|f| \bigr |^p \, \dd \mu_d \; \leq \;(Cp)^{6p} \, . 
    \end{align*}
\end{proposition}
\begin{proof}
    The case $d=1$ is handled previously. For $d\geq 2$, let $N$ be an integer such that
    \begin{align*}
        N > \underset{\substack{k \in \Lambda_d \\ 1\leq j \leq d}}{\max} (\ell_k)_j \, .
    \end{align*}
    Such an integer exists since $\Lambda$ is finite. Then set 
    \begin{align*}
        u_B := (1,B,\ldots,B^{d-1})\, , \qquad \ell_k^B := \ell_k \cdot u_B \, .
    \end{align*}
     The $(\ell_k^B)_{k\in\Lambda}$ are vectors of positive integers and distinct. The change of variables 
    \begin{align*}
        x_1 = t\, , \quad x_j = y_j + B^{j-1} t \quad (\text{mod } 2\pi) \,, \quad 2 \leq j \leq d \, ,
    \end{align*}
    is a an automorphism. Indeed, define
    \begin{align*}
        \Phi_B:\begin{pmatrix}
        \, \T \times \T^{d-1} & \longrightarrow & \T^d \, \\
        \, (t,y) & \longmapsto & (t, y_2 + Bt, \ldots, y_d + B^{d-1}t) \, 
        \end{pmatrix} \, ,
    \end{align*}
    where each coordinate of $\Phi_B$ is understood modulo $2\pi$. Its inverse is given by
    \begin{align*}
        \Phi^{-1}(x_1,\ldots, x_d) = (x_1,x_2-Bx_1,\ldots,x_d -B^{d-1}x_1)\,.
    \end{align*}
    Both expressions define linear continuous applications, hence the claim. In particular, $\Phi_B$ preserves the Haar measure $m_d$. For $k \in \Lambda$, one has 
    \begin{align*}
        \ell_k\cdot \Phi_B(t,y) = (\ell_k)_1 t + \sum_{j=2}^d (\ell_k)_j(y_j+B^{j-1}t) = \ell_k^Bt + \sum_{j=2}^d (\ell_k)_j y_j \, .
    \end{align*}
    Hence,
    \begin{align*}
        \cos ( \ell_k \cdot \Phi_B(t,y)+\theta_k ) = \cos\left (\ell_k^Bt + \theta_k + \sum_{j=2}^d (\ell_k)_j y_j \right ) = \cos( \ell_k^B t + \theta_{k,y}) \, .
    \end{align*}
    where $\theta_{k,y} :=\sum_{j=2}^d (\ell_k)_j y_j$. Therefore, $t\mapsto f(\omega,\Phi_B(t,y))$ is exactly of the form \eqref{eq:rad_trig_series_gen}, for every $y \in \T^{d-1}$, and 
    \begin{align*}
        \int_\T |f(\omega,\Phi_B(t,y))|^2\, m_1(\dd t) = \sum_{k\in \Lambda} |a_k|^2 + |b_k|^2 =1\, .
    \end{align*}
    Using Corollary \ref{cor:nns_log_moment}, we get
    \begin{align*}
        \int_{Q_d} \bigl | \log | f(\omega,x)| \bigr |^p\, \mu_d(\dd x) = \E \left [ \int_{\T^{d-1}} \int_\T \bigl | \log | f(\omega,\Phi_B(t,y)| \bigr |^p \, m_1(\dd t) \, m_{d-1}(\dd y) \right  ] \leq (Cp)^{6p} \, .
    \end{align*}
\end{proof}

\subsection{Overview of the proof of \cite[Theorem 2.1]{NNS2013} and adaptation}
In this section, we outline the modifications required to adapt the proof of \cite[Theorem 2.1]{NNS2013} to our setting and thereby establish Theorem \ref{thm:adaptation_nns}.

The strategy of \cite{NNS2013} is the study of a related extremal problem (see \cite[Section 2.9]{NNS2013}). Let \(\mu\in(0,1)\), and define \(D(\mu)\in(1,+\infty]\) as the smallest constant such that
\begin{align}
    \int_{Q} |f|^2 \,\dd\mu
    \;\leq\;
    D(\mu)\int_E |f|^2\,\dd\mu,
\end{align}
for every measurable set $E\subset Q$ satisfying $\mu(E)\geq \mu$, every $f\in \mathcal{F}$. The goal is then to derive an appropriate upper bound for $D(\mu)$.

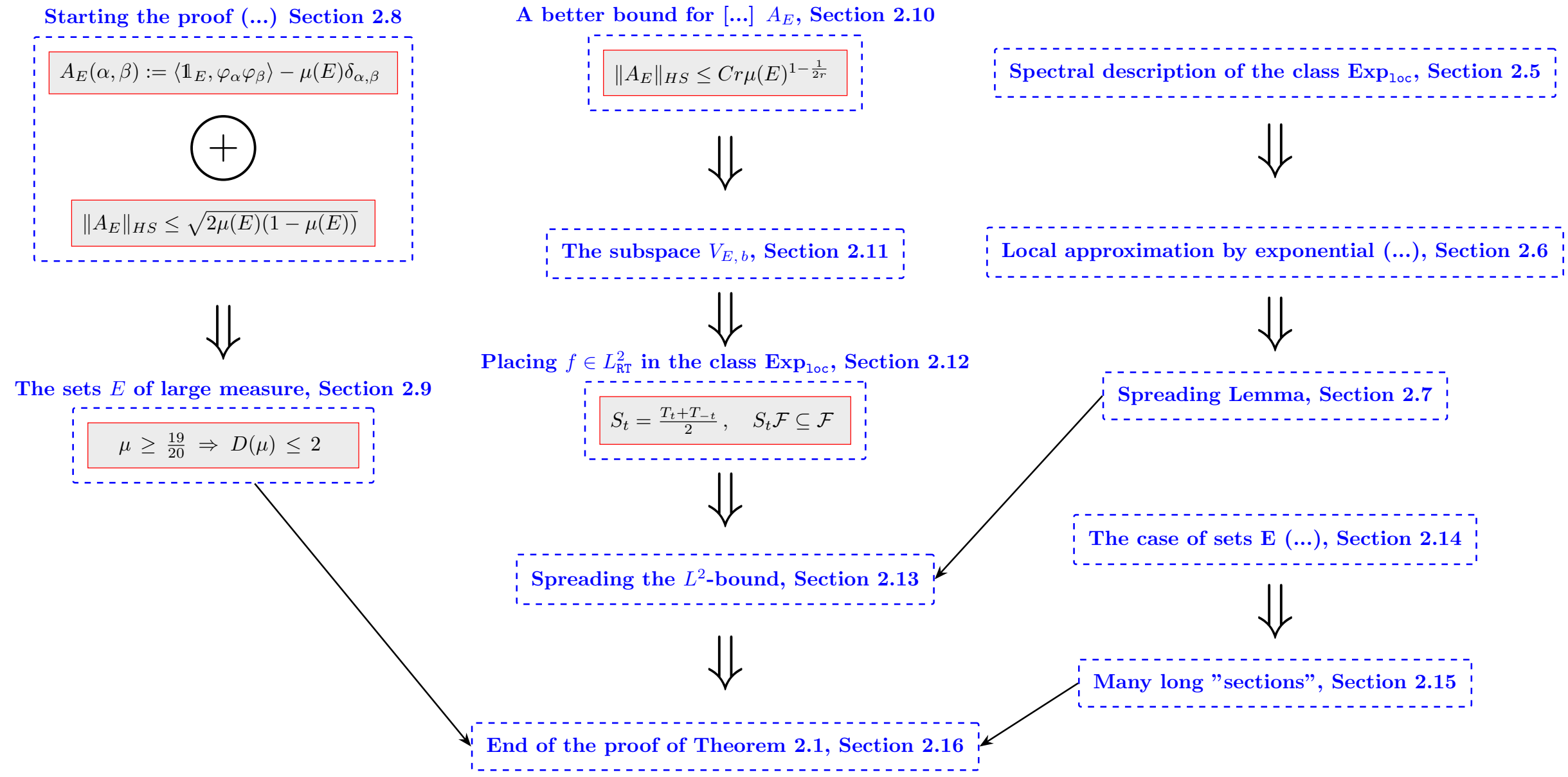
\begin{figure}[ht]
\centering
\resizebox{1.011\textwidth}{!}{
\begin{tikzpicture}[
    >=Stealth,
    every node/.style={font=\small},
    result/.style={
        draw,
        rectangle,
        fill=gray!15,
        align=center,
        inner sep=5pt
    },
    sectionbox/.style={
        draw=blue,
        dashed,
        thick,
        inner sep=7pt,
        rounded corners=1pt
    },
    implication/.style={
        ->,
        thick
    }
]

%%%%%%%%%%%%%%%%%%%%%%%%%%%%%%%%%%%%%%%%%%%%%%%%%%%%
%% LEFT COLUMN
%%%%%%%%%%%%%%%%%%%%%%%%%%%%%%%%%%%%%%%%%%%%%%%%%%%%

\node[result,draw = red] (rel1)
{
$A_E(\alpha,\beta) := \langle \one_E, \varphi_\alpha\varphi_\beta \rangle-\mu(E)\delta_{\alpha,\beta}$
};

\node[result, below=1.8cm of rel1, draw = red]
(AE1)
{
$\| A_E \|_{HS} \leq  \sqrt{2\mu(E)(1-\mu(E))}$
};

\node[circle, draw, fill=white,very thick]
(plus)
at ($(rel1)!0.5!(AE1)$)
{{\scalebox{2}{+}}};

\node[sectionbox,
fit=(rel1)(AE1),
label={[blue]above:
{\bf Starting the proof (...) Section 2.8}}
](section28) {};

\node[result, below=3.0cm of AE1, draw=red]
(D1)
{
$\quad \mu\, \geq \, \tfrac{19}{20} \; \Rightarrow \; D(\mu) \, \leq \, 2 \quad $
};

\node[sectionbox,
fit=(D1),
label={[blue]above:
{\bf The sets $E$ of large measure, Section 2.9}}
](section29) {};
\node
(merge)
at ($(section28)!0.5!(section29)+(0,-0.6)$)
{{\scalebox{3}{$\Downarrow$}}};

%%%%%%%%%%%%%%%%%%%%%%%%%%%%%%%%%%%%%%%%%%%%%%%%%%%%
%% MIDDLE COLUMN
%%%%%%%%%%%%%%%%%%%%%%%%%%%%%%%%%%%%%%%%%%%%%%%%%%%%

\node[result,right = 3.5cm of rel1, draw = red] (boundAE)
{
$\|A_E\|_{HS}  \leq C r\mu(E)^{1-\frac{1}{2r}}$
};

\node[sectionbox, fit = (boundAE), label={[blue]above: {\bf A better bound for [...] $A_E$, Section 2.10}}] (section210) {};

\node[sectionbox,below = 2cm of section210
] (section211)
{\textcolor{blue}{\bf The subspace $V_{E,\, b}$, Section 2.11}};

\node at ($(section210)!0.5!(section211)$)
{\scalebox{3}{$\Downarrow$}};

\node[result,below = 2cm of section211, draw = red] (placing)
{
$S_t = \frac{T_{t}+T_{-t}}{2}\, ,\quad S_t \mathcal{F} \subseteq \mathcal{F}$
};

\node[sectionbox,fit =(placing),label={[blue]above:{\bf Placing $f \in L^2_{\tt RT}$ in the class $\text{Exp}_{\tt loc}$, Section 2.12} }
] (section212)
{};

\node at ($(section211)!0.5!(section212)+(0,0.3)$)
{\scalebox{3}{$\Downarrow$}};

\node[sectionbox,
below=1.6cm of section212
] (section213)
{\textcolor{blue}{\bf Spreading the $L^2$-bound, Section 2.13}};

\node at ($(section212)!0.5!(section213)$)
{\scalebox{3}{$\Downarrow$}};

%%%%%%%%%%%%%%%%%%%%%%%%%%%%%%%%%%%%%%%%%%%%%%%%%%%%
%% RIGHT COLUMN
%%%%%%%%%%%%%%%%%%%%%%%%%%%%%%%%%%%%%%%%%%%%%%%%%%%%

\node[sectionbox,
right=2.5cm of boundAE
] (section25)
{\textcolor{blue}{\bf Spectral description of the class $\text{Exp}_{\tt loc}$, Section 2.5}};

\node[sectionbox, below = 2.2c mof section25
] (section26) {\textcolor{blue}{\bf Local approximation by exponential (...), Section 2.6}};

\node at ($(section25)!0.5!(section26)+(0,0.2)$)
{\scalebox{3}{$\Downarrow$}};

\node[sectionbox,
below=1.6cm of section26
] (section27)
{\textcolor{blue}{\bf Spreading Lemma, Section 2.7}};

\node at ($(section26)!0.5!(section27)$)
{\scalebox{3}{$\Downarrow$}};

\node[sectionbox,
below=1.6cm of section27
] (section214)
{\textcolor{blue}{\bf The case of sets E (...), Section 2.14}};

\node[sectionbox,
below=1.6cm of section214
] (section215)
{\textcolor{blue}{\bf Many long "sections", Section 2.15}};

\node at ($(section214)!0.5!(section215)$)
{\scalebox{3}{$\Downarrow$}};

\draw[implication] (section27.west)--(section213.east);

%%%%%%%%%%%%%%%%%%%%%%%%%%%%%%%%%%%%%%%%%%%%%%%%%%%%
%% FINAL RESULT
%%%%%%%%%%%%%%%%%%%%%%%%%%%%%%%%%%%%%%%%%%%%%%%%%%%%

\node[sectionbox,below=2cm of section213
] (section216) {\textcolor{blue}{\bf End of the proof of Theorem 2.1, Section 2.16}};

\node at ($(section213)!0.5!(section216)$)
{\scalebox{3}{$\Downarrow$}};

\draw[implication] (section215.west)--(section216.east);
\draw[implication] (section29)--(section216.west);

\end{tikzpicture}
}
\caption{Synthetic plan of the adaptation of \cite[Theorem 2.1]{NNS2013}}
\label{fig1:adaptation}
\end{figure}

In order to prove Theorem \ref{thm:adaptation_nns}, three ingredients require modifications. These adaptations are developed in the following subsections. For the reader's convenience, Figure \ref{fig1:adaptation} provides a schematic overview of the structure of the original proof and highlights the additional arguments needed.

\subsubsection{Adapted Section 2.8 \& 2.10: other bounds for the operator $A_E$}
In this section, we define the "new" operator $A_E$ exactly as in \cite[Section 2.8]{NNS2013} and derive modified bounds on the Hilbert-Schmidt operator norm of $A_E$. 

\medskip

Let $f$ be an element of $\mathcal{F}$. Write 
\begin{align*}
    f = \sum_{\alpha \in \Lambda} a_\alpha \, \varphi_\alpha, \quad (a_\alpha) \in \ell^2(\Lambda).
\end{align*}
Let $E \subset Q$ be a measurable set of positive measure. Then
\begin{align*}
    \int_E |f|^2 \, \dd \mu &  =  \int_E \left ( \sum_{\alpha, \beta \in \Lambda} a_\alpha \overline{a}_\beta \varphi_\alpha \varphi_\beta  \right ) \, \dd \mu = \sum_{\alpha, \beta \in \Lambda} a_\alpha \overline{a}_\beta \int_E \varphi_\alpha \varphi_\beta \, \dd \mu  \\
    & = \mu(E) \|f\|_2^2 + \langle A_E(f), f\rangle  \, ,
\end{align*}
where $A_E$ is the bounded self-adjoint operator on $\mathcal{F}$ whose matrix $( A_E(\alpha,\beta) )_{\alpha,\beta\in\Lambda}$ in the orthonormal basis $(\varphi_\alpha)$ is given by
\begin{align*}
    A_E(\alpha,\beta) := \langle \one_E, \varphi_\alpha\varphi_\beta \rangle-\mu(E)\delta_{\alpha,\beta} \, .
\end{align*}
Then, in \cite{NNS2013}, they use the fact that their basis $(\varphi_\alpha)$ satisfies that the family $(\varphi_\alpha \overline{\varphi}_\beta)_{\alpha\neq \beta}$ forms an orthonormal system in $L^2(Q)$. Then with the Bessel inequality, they get
\begin{align*}
    \| A_E \|_{HS}:= \left ( \sum_{\alpha,\beta} |A_E(\alpha,\beta)|^2 \right )^{\frac{1}{2}} \leq \sqrt{\mu(E)-\mu(E)^2}\,,
\end{align*}
which is crucial to bound $D(\mu)$ for high values of $\mu$ in Section 2.9 (the "better bound" of Section 2.10 is only better for lower values of $\mu$).
Inspired by their idea, we prove instead the following:
\begin{lemma}
    Let $E \subseteq Q$ be a measurable set of positive measure. Then
    \begin{align}\label{ineq:new_AE_bound}
        \|A_E\|_{HS}\; \leq \; \sqrt{2\mu(E)(1-\mu(E))} \, .
    \end{align}
\end{lemma}
\begin{proof}
    Denote by $h$ the function $\one_E-\mu(E)$. One has $\|h\|_2^2 = \mu(E)(1-\mu(E))$ and, since $\int_Q \varphi_{\alpha} \varphi_\beta \, \dd \mu = \delta_{\alpha,\beta}$, we have
    \begin{align*}
        \forall (\alpha,\beta)\in \Lambda^2, \quad A_E(\alpha,\beta) = \int_Q h\varphi_\alpha \varphi_\beta \, \dd \mu = \langle h,\varphi_\alpha\varphi_\beta \rangle\, .
    \end{align*}
    Now, define
    \begin{align*}
        \begin{cases}
            \phi_{k,l}^{a,b}  := \varphi_{(k,a)}\varphi_{(l,b)} \, , \quad k<l\, , \quad a,b \in \{0,1\} \, , \vspace{2mm}\\
        \psi_k  := \varphi_{(k,0)}\varphi_{(k,1)} = \varepsilon_k \eta_k \sin(2\ell_k x + 2\theta_k) \vspace{2mm}\, ,\\
        \rho_k  := \varphi_{(k,0)}^2-1 = (2\tau_k-1) \cos(2\ell_k x + 2\theta_k)\,.
        \end{cases}
    \end{align*}
    Then, we have
    \begin{align*}
        \|A_E\|_{HS}^2 = \sum_{\alpha,\beta} |\langle h,\varphi_\alpha\varphi_\beta \rangle |^2 = 2\sum_{\substack{1\leq k<l \leq M \\ a,b \in \{0,1\}}} |\langle h,\phi_{k,l}^{a,b}\rangle|^2 + 2 \sum_{k=1}^M |\langle h,\psi_{k}\rangle|^2 + 2 \sum_{k=1}^M |\langle h,\rho_{k}\rangle|^2 \, .
    \end{align*}
    Notice that the family
    \begin{align*}
        \{\phi_{k,l}^{a,b} \}_{\substack{1 \leq k<l \leq M\\ a,b \in \{0,1\}}} \; \cup \; \{ \sqrt{2} \psi_k \}_{1\leq k\leq M} \; \cup \;  \{ 2 \rho_k \}_{1\leq k\leq M} 
    \end{align*}
    is orthonormal in $L^2(Q,\mu)$. Hence, using Bessel's inequality, we deduce
    \begin{align*}
        \|A_E\|_{HS}^2 \leq 2 \| h\|_2^2 = 2\mu(E)(1-\mu(E)) \, ,
    \end{align*}
    thus concluding the proof.
\end{proof}
Adapting the proof of \cite[Section 2.10]{NNS2013} to account for our different definition of the operator $A_E$, we obtain the same bound.
\begin{lemma}
    There exists $C>0$ such that 
    \begin{align*}
        \|A_E\|_{HS}  \leq C r\mu(E)^{1-\frac{1}{2r}}\,,
    \end{align*}
    for every $r \geq 1$.
\end{lemma}
\begin{proof}
    By duality and Hölder's inequality, one has
    \begin{align*}
        \|A_E\|_{HS} & = \sup \left \{ \sum_{\alpha,\beta} A_E(\alpha,\beta)g_{\alpha,\beta} \; ; \; (g_{\alpha,\beta})\in \ell^2 \, , \,\sum_{\alpha,\beta} |g_{\alpha,\beta}|^2 \leq 1 \right \} \\
        & \leq \mu(E)^{1-\frac{1}{2r}} \sup \left \{ \|g_h\|_{2r} \; ; (g_{\alpha,\beta})\in \ell^2 \, , \,\sum_{\alpha,\beta} |g_{\alpha,\beta}|^2 \leq 1 \right  \} \,,
    \end{align*}
    where, for $g = \sum_{\alpha,\beta} g_{\alpha,\beta}\varphi_\alpha \varphi_\beta$, $g_h := \sum_{\alpha,\beta} g_{\alpha,\beta} (\varphi_\alpha \varphi_\beta - \delta_{\alpha,\beta})$.
    Fix $g \in \operatorname{Span}\{ \varphi_\alpha\varphi_\beta \, ; \, \alpha,\beta \in \Lambda \}$. Then
    \begin{align*}
        g_h & = \sum_{\alpha \neq \beta} g_{\alpha,\beta \varphi_\alpha \varphi_\beta} + \sum_{\alpha \in \Lambda} g_{\alpha,\alpha} (\varphi^2_{\alpha}-1) \,.
    \end{align*}
    On one side, using the bilinear Khinchin's inequality \cite[Section 2.3.3]{NNS2013}, we get that there exists an absolute constant $C_1>0$ such that
    \begin{align}\label{ineq:khinchin_bili}
     \int_Q \left | \sum_{\alpha \neq \beta} g_{\alpha,\beta} \varphi_\alpha \varphi_\beta\right |^{2r} \, \dd \mu & \leq (C_1 r)^{2r} \int_\T \left ( \sum_{\alpha \neq \beta} |g_{\alpha,\beta} \varphi_\alpha \varphi_\beta|^{2} \right )^{r}  \, \dd m_1 \nonumber \\
     & \leq 4^r (C_1 r)^{2r} \left ( \sum_{\alpha \neq \beta} |g_{\alpha,\beta} |^{2} \right )^r \leq (2C_1 r)^{2r} \, .
    \end{align}
    On the other side, since 
    \begin{align*}
        \varphi^2_{\alpha}(\omega,x)-1 = (-1)^{\alpha_2} (2\tau_k(\omega)-1)\cos(2\ell_k x + 2\theta_k) \, ,
    \end{align*}
    we deduce 
    \begin{align*}
        \sum_{\alpha \in \Lambda} g_{\alpha,\alpha} (\varphi^2_{\alpha}-1) = \sum_{k=1}^M (g_{(k,0)}-g_{(k,1)})(2\tau_k-1)\cos{(2\ell_k x +2\theta_k)}\, ,
    \end{align*}
    Then, since $(2\tau_k-1)_{k\geq 1}$ are i.i.d. and follow a Rademacher distribution, applying Khinchin's inequality \cite[Section 2.3.2]{NNS2013}, we obtain that there exists an absolute constant $C_2 >0$ such that
    \begin{eqnarray}\label{ineq:khinchin_1}
        && \int_Q \left | \sum_{k=1}^M (g_{(k,0)}-g_{(k,1)})(2\tau_k-1)\cos(2\ell_k x +2\theta_k) \right |^{2r} \, \dd \mu \nonumber \\
        && \leq (C_2r)^{r} \int_\T \left ( \sum_{k=1}^M |(g_{(k,0)}-g_{(k,1)})(2\tau_k-1)\cos(2\ell_k x +2\theta_k)|^{2} \right )^{r} \, \dd m_1 \nonumber \\
        &&\leq (2C_2r)^{r} \left ( \sum_{k=1}^M |g_{(k,0)}|^2 + |g_{(k,1)}|^2 \right )^{r} \leq (2C_2r)^{r}\left ( \sum_{\alpha,\beta \in \Lambda} |g_{\alpha,\beta}|^2 \right )^{r} \leq (2C_2r)^{r}\,.
    \end{eqnarray}
    Combining \eqref{ineq:khinchin_bili} and \eqref{ineq:khinchin_1}, we get
    \begin{align*}
       \|g_h\|_{2r} \leq  2C_1 r+(2C_2r)^{\frac{1}{2}} \, ,
    \end{align*}
    which yields then the result since $r\geq 1$.
\end{proof}

\subsubsection{Adapted Section 2.9: upper bound for $D(\mu)$ for $\mu \geq \tfrac{19}{20}$}\label{sss:adaptation_29}
In this section, due to the bound on $\|A_E\|_{HS}$, we derive an upper bound for $D(\mu)$ when $\mu \geq \tfrac{19}{20}$, using the same method as in \cite[Section 2.9]{NNS2013}. 

\medskip

\noindent Let $b$ be an element of $L^\infty(\Omega)$ such that $\|b\|_\infty < \tfrac{1}{20}\|f\|_2$. Using \eqref{ineq:new_AE_bound}, one gets
\begin{eqnarray*}
     && \int_E |f-b|^2 \, \dd \mu  \geq   \mu(E) \,\| f \|_2^2 + \langle A_E (f), f \rangle -2 \operatorname{Re} \langle f, \one_E b \rangle \\
     &&\geq \mu(E)\, \| f \|_2^2 - \|A\|_{\tt op} \| f \|_2^2-2 \|b\|_\infty\|f\|_2\\
     && \geq  \mu(E)\, \| f \|_2^2 - \sqrt{2\mu(E)(1-\mu(E))}\, \|f\|_2^2-\frac{1}{10}\|f\|_2^2  =   \left ( \mu(E)-\sqrt{2\mu(E)(1-\mu(E))}-\frac{1}{10} \right )\|f\|_2^2,
\end{eqnarray*}
where $\|A\|_{\tt op}$ is the standard operator norm of $A$ and where we used the fact that $\|A\|_{\tt op} \leq \|A\|_{HS}$. Then, fix $\mu \in (\tfrac{19}{20},1)$ and suppose $\mu(E) \geq \mu$. We get
\begin{align*}
    \int_E |f-b|^2 \, \dd \mu_d \geq \left ( \mu-\sqrt{2\mu(1-\mu)}-\frac{1}{10} \right )\|f\|_2^2.
\end{align*}
Since the function $h:\mu \mapsto \mu-\sqrt{2\mu(1-\mu)}-\tfrac{1}{10}$ is increasing, $h(\tfrac{8+\sqrt{37}}{15}) = \tfrac{1}{2}$ and $\tfrac{19}{20} > \tfrac{8+\sqrt{37}}{15}$, we get
\begin{align*}
     \int_E |f-b|^2 \, \dd \mu \geq h\left (\frac{19}{20}\right )\|f\|_2^2 > \frac{1}{2} \|f\|_2^2.
\end{align*}
Therefore, we deduce $D(\mu) <2$.

\subsubsection{Adapted Section 2.12: average translation operator}
In this section, we adapt the proof of \cite[Section 2.12]{NNS2013}. For $t \in \T$, define 
\begin{align*}
    (T_tf)(\omega,x) = f(\omega,x+t) \,.
\end{align*}
Then, $T_t$ is an isometry of $L^2(Q,\mu)$. However, it does not map $\mathcal{F}$ into $\mathcal{F}$, as it sends $L^2_{\tt RF}$ into $L^2_{\tt RF}$. Hence, we consider the average translation
\begin{align*}
     S_t := \frac{T_t+T_{-t}}{2} \, .
\end{align*}
In particular, one has 
\begin{align*}
    \forall k \in \{ 1,\ldots, M\}, \; \forall a \in \{0,1\}, \quad S_t\varphi_{(k,a)} = \cos(\ell_k t ) \varphi_{(k,a)} \,.
\end{align*}
This follows from the classical formulas
\begin{align*}
    \frac{\cos(z+u)+\cos(z-u)}{2} = \cos(z)\cos(u) \, , \quad \frac{\sin(z+u)+\sin(z-u)}{2} = \sin(z) \cos(u) \, .
\end{align*}
Therefore, $S_t$ sends $\mathcal{F}$ into $\mathcal{F}$, and we get the following adapted result. Note that, in the proof we use the result from \cite[Section 2.11]{NNS2013}: since it is of spectral nature, it still holds in our context, replacing $L^2_{\tt RF}$ by $\mathcal{F}$.
\begin{lemma}[Section 2.12, \cite{NNS2013}]
    Let $E\subseteq Q$ be a measurable set of positive measure and let $p\geq 1$ be an integer. Set
    \begin{align}\label{eq:N.def}
        N := \left [ \frac{C_3p^22^{\frac{1}{p}}}{\mu(E)^{\frac{1}{p}}} \right ] \, .
    \end{align}
    for $C_3 >0$ big enough. Let $t_0$ be a positive number such that, for all $t \in (0,t_0]$,
    \begin{align*}
        \mu \left ( \bigcap_{j=-N}^N (E-jt) \right ) \geq \frac{1}{2} \mu(E) \, .
    \end{align*}
    Then, for all $f \in \mathcal{F}$,
    \begin{align*}
        f \in \mathrm{Exp_{\tt loc}}(2N,t_0,\kappa, L^2(\Omega))\, , \quad \kappa^2 = \frac{4(2N+1)}{\mu(E)}\int_E |f|^2 \, \dd \mu \, .
    \end{align*}
    \end{lemma}
    \begin{proof}
        Let $t$ be an element of $(0,t_0)$ and denote
        \begin{align*}
            E_t = \bigcap_{j=-N}^N (E-jt)  \, .
        \end{align*}
        By \cite[Section~2.11]{NNS2013}, there exists a subspace $V_{E_t}\subseteq \mathcal{F}$ such that 
        \begin{align}\label{ineq:dimension}
            \dim V_{E_t} \leq \left [ \frac{C'p^2}{\mu(E_t)^{\frac{1}{p}}} \right ] \leq \left [ \frac{C'p^22^{\frac{1}{p}}}{\mu(E)^{\frac{1}{p}}} \right ] < N \, ,
        \end{align}
        whenever $C_3 > C'$. Consider now the application
        \begin{align*}
            J:\begin{pmatrix}
                \, \mathbb{C}^{N+1} & \longrightarrow & \mathcal{F} \, \\
                \, (a_0,\ldots, a_N) & \longmapsto & P_{V_{E_t}} \left ( \sum_{j=0}^N a_j S_{jt}f \right ) \, 
            \end{pmatrix} \, ,
        \end{align*}
        where $P_{V_{E_t}}$ is the orthogonal projection onto $V_{E_t}$. Then $J$ is linear, and by \eqref{ineq:dimension}, we deduce that its kernel is non trivial, hence there exists $(a_0, \ldots, a_N) \in \mathbb{C}^{N+1}$ such that $\sum_{j=0}^N |a_j|^2 = 1$ and 
        \begin{align*}
            F =\sum_{j=0}^N a_j S_{jt} f \in V_{E_t}^{\perp} \, .
        \end{align*}
        Since $S_{jt} \mathcal{F} \subseteq \mathcal{F}$, we deduce that $F  \in \mathcal{F} \ominus V_{E_t}$. Then, by developing the $S_{jt}$, we get
        \begin{align*}
            F = \sum_{j=-N}^N c_j T_{jt} f\, , 
        \end{align*}
        where $c_0 = a_0$ and $c_j = c_{-j} = \tfrac{a_j}{2}$ for $j\geq 1$. The Cauchy-Schwarz inequality yields
        \begin{align*}
            \int_{E_t} |F|^2 \, \dd \mu \leq \left ( \sum_{j=-N}^N |c_j|^2 \right )\left ( \sum_{j=-N}^N \int_{E_t} |T_{jt}f|^2 \, \dd \mu \right ) \, .
        \end{align*}
        Now, one has
        \begin{align*}
            \int_{E_t} |T_{jt}f|^2 \, \dd \mu =  \int_{E_t} |f(\omega,x+jt)|^2 \, \mu(\dd \omega,\dd x) \leq \int_E |f|^2 \, \dd \mu \, ,
        \end{align*}
        since, for every $x\in E_{t}$, $x+jt \in E$. Furthermore, one has
        \begin{align*}
           \nu :=  \sum_{j=-N}^N |c_j|^2 = |a_0|^2 + \frac{1}{2} \sum_{j=1}^N |a_j|^2 \in \left [\tfrac{1}{2}, 1 \right ] \, ,
        \end{align*}
        hence 
        \begin{align*}
            \int_{E_t} |F|^2 \, \dd \mu \leq \nu (2N+1) \int_{E} |f|^2 \, \dd \mu\, .
        \end{align*}
        Now, since $F \in \mathcal{F} \ominus V_{E_t}$, \cite[Section 2.11]{NNS2013} yields
        \begin{align*}
            \|F\|_2^2 \leq \frac{2}{\mu(E_t)} \int_{E_t} |F|^2 \, \dd \mu \leq \frac{2\nu(2N+1)}{\mu(E_t)}  \int_{E} |f|^2 \, \dd \mu \leq  \frac{4\nu(2N+1)}{\mu(E)}  \int_{E} |f|^2 \, \dd \mu \,.
        \end{align*}
        Now, set $F' := \nu^{-\frac{1}{2}} T_{Nt}F$. Then, by isometry,
        \begin{align*}
            \| F'\|_{2}^2 \leq \frac{4(2N+1)}{\mu(E)}  \int_{E} |f|^2 \, \dd \mu < \frac{8(2N+1)}{\mu(E)}  \int_{E} |f|^2 \, \dd \mu = \kappa^2 \, ,
        \end{align*}
        thus concluding the proof.
    \end{proof}

\subsubsection{Adaptation for the rest of the sections}

In this section, we give the rest of the modifications required to carry out the proof. A key observation is that all remaining arguments are measure-theoretical and do not use the specific form of the new basis $(\varphi_\alpha)_{\alpha\in \Lambda}$. With the appropriate modifications, all the results from the rest of the sections of \cite{NNS2013} remain true for $\mathcal{F}$. 

Beside the original article \cite{NNS2013}, we also refer to \cite{Nazarov1993} for more understanding of the intuition at play in the proof of \cite[Theorem 2.1]{NNS2013}.

\section{Proofs from Section \ref{sec.stable}}\label{proofs-sec.stable}
For clarity and completeness, this section collects proofs of several results stated in Section \ref{sec.stable}. Although these results are classical, we include their proofs for the reader's convenience. Moreover, the various conventions used in the literature on stable distributions can lead to some confusion; we therefore rederive the results within the specific framework and conventions adopted here.

\subsection{Proof of Lemma \ref{lemma:funct_charac_stable}}
Denote by $T(x)$ the quantity $x^{-\alpha}\, L(x)$. By the characterization in Theorem \ref{thm:domain_stable}, $L$ is a slowly varying function.  By \cite[Theorem 8.1.10]{BGT1987}, one deduces 
\begin{align}\label{aux:DL_stable}
    1-\operatorname{Re}(\varphi(t)) \sim \ell_\alpha t^\alpha L(\tfrac{1}{t})\,, \quad t \to 0\,, \quad t>0\,,
\end{align}
Since $X$ is symmetric, $\varphi$ is real valued and symmetric. Hence $\operatorname{Re}(\varphi) = \varphi$ and \eqref{aux:DL_stable} holds replacing $t$ with $|t|$ and taking the limit as $t \to 0$. That concludes the proof.

\subsection{Proof of Proposition \ref{prop:domain-stable-square}}
Since $X$ is symmetric and in the domain of attraction of $S_\alpha(1,0,0)$. By Theorem \ref{thm:domain_stable}, the function 
\begin{align*}
L(x) := x^\alpha ( \P(X\leq -x)+1-\P(X\leq x) )
\end{align*} 
is slowly varying at infinity. One can show that $L(x) \sim x^\alpha\, \P(|X|> x)$, as $x\to +\infty$. Indeed, let us denote
\begin{align*}
U(x) := x^\alpha\, \P(|X|>x)\,, \quad \text{ and } \quad T(x) := x^{-\alpha}L(x)\,.
\end{align*} 
One has $L(x)-U(x) = x^\alpha\, \P(X=-x) = x^\alpha\, \P(X=x)$, by symmetry of $X$. Then it follows
\begin{align*}
0\leq \frac{L(x)-U(x)}{L(x)} = \frac{\P(X=x)}{T(x)} \leq \frac{\P((1-\ep)x < X\leq x)}{T(x)} \leq \frac{T((1-\ep)x)}{T(x)}-1 \,, 
\end{align*}
for any $\ep \in (0,1)$, where we used that
\begin{align*}
T(y)-T(x) = \P(y < X\leq x)+ \P(-x < X\leq -y) \geq  \P(y < X\leq x)\,.
\end{align*}
for any $x,y \in \R$. Since $L$ is slowly varying at infinity, $T$ is regularly varying at infinity with index $-\alpha$, hence
\begin{align*}
0 \leq \underset{x\to +\infty}{\limsup} \, \frac{L(x)-U(x)}{L(x)} \leq \underset{x\to +\infty}{\limsup} \left ( \frac{T((1-\ep)x)}{T(x)}-1 \right ) = (1-\ep)^{-\alpha}-1\,,
\end{align*}
for any $\varepsilon \in (0,1)$. Taking the limit when $\ep \to 0$ yields then the result.

Now, denoting $F_{X^2}$ the cdf of $X^2$, one has  
\begin{align*}
        x^{\frac{\alpha}{2}} \left ( F_{X^2}(-x)+1-F_{X^2}(x) \right ) =  x^{\frac{\alpha}{2}} \P( |X| >\sqrt{x} ) \sim L\left (\sqrt{x} \right ) \,, \quad \text{ as }x\to +\infty.
\end{align*}
Since $L$ is slowly varying, so is $x\mapsto L\left ( \sqrt{x} \right )$. Furthermore, one has 
\begin{align*}
\frac{F_{X^2}(-x)}{1-F_{X^2}(x)+F_{X^2}(-x)} = 0 \; \xrightarrow[x\to +\infty]{} \;  0\,,
\end{align*}
hence, by Theorem \ref{thm:domain_stable}, $X^2$ is in the domain of attraction of $S_{\frac{\alpha}{2}}(1,1,0)$.

\subsection{Proof of Lemma \ref{lemma:funct_charac_normal}}
By symmetry, one has $1-\varphi(t) = \E[1-\cos(tX)]$. Let us show that 
\begin{align*}
    \E\left [1-\cos\left ( \frac{X}{x} \right ) \right ] \underset{x \to +\infty}{\sim} \frac{L(x)}{2x^2} \, .
\end{align*}
Let $\varepsilon \in (0,1)$. Let us decompose the integral above with respect to the three regions 
\begin{align*}
    \{  |X| \leq  x \} \, , \quad  \{ \varepsilon x < |X| \leq  x \} \, ,\quad  \{ |X| >  x \}\, .
\end{align*}
More precisely, let us write 
\begin{align}\label{eq:three-integrals}
    \E\left [1-\cos\left ( \frac{X}{x} \right ) \right ] = I_1(x, \varepsilon) + I_{2}(x,\varepsilon) + I_3(x) \, ,
\end{align}
where 
\begin{align*}
    I_1(x, \varepsilon) &  :=  \E\left [\left ( 1-\cos\left ( \frac{X}{x} \right ) \right )\one_{\{ |X| \leq \varepsilon x \}}  \right ]\,, \quad 
    I_2(x,\varepsilon)  := \E\left [\left ( 1-\cos\left ( \frac{X}{x} \right ) \right )\one_{\{ \varepsilon x < |X| \leq  x \}} \right ] , \\
    I_3(x) & := \E\left [\left ( 1-\cos\left ( \frac{X}{x} \right ) \right )\one_{\{ |X| > x \}} \right ] \, .
\end{align*}
Denote by $\delta(\varepsilon)$ the quantity
\begin{align*}
    \underset{0<|u|\leq \varepsilon}{\sup} \left | \frac{2(1-\cos(u))}{u^2} -1 \right | \, .
\end{align*}
Then one has $\delta(\varepsilon) \xrightarrow[\varepsilon \to 0]{} 0$ and 
\begin{align*}
    \frac{1-\delta(\varepsilon)}{2} \frac{X^2}{x^2} \leq 1-\cos \left ( \frac{X}{x} \right ) \leq \frac{1+\delta(\varepsilon)}{2} \frac{X^2}{x^2} \, ,
\end{align*}
hence
\begin{align*}
    \frac{1-\delta(\varepsilon)}{2x^2} L(\varepsilon x) \leq I_1(x,\varepsilon)  \leq \frac{1+\delta(\varepsilon)}{2x^2} L(\varepsilon x)
\end{align*}
Using the inequality $1-\cos(u) \leq \tfrac{u^2}{2}$, one gets 
\begin{align*}
    I_2(x, \varepsilon) = \E\left [\left ( 1-\cos\left ( \frac{X}{x} \right ) \right )\one_{\{ \varepsilon x < |X| \leq  x \}} \right ] \leq \frac{1}{2 x^2} \,  \E\left [X^2\one_{\{ \varepsilon x < |X| \leq  x \}} \right ] = \frac{1}{2 x^2} \,( L(x)-L(\varepsilon x)  ) \, .
\end{align*}
We deduce 
\begin{align*}
   x^2 \frac{I_2(x, \varepsilon)}{L(x)} \leq \frac{1}{2} \left ( 1 - \frac{L(\varepsilon x)}{L(x)} \right ) \, ,
\end{align*}
that is $I_2(x, \varepsilon ) = o \left ( \tfrac{L(x)}{x^2} \right )$, as $x \to +\infty$ (note that the asymptotic depends on $\varepsilon$).
Finally, since $1-\cos(u) \leq 2$, one has
\begin{align*}
    I_3(x) \leq 2 \, \P(|X|>x) = \frac{2 L(x)}{x^2} \frac{x^2 \, \P(|X|>x)}{L(x)} \, .
\end{align*}
Since $X$ is in the domain of attraction of the standard normal distribution (see, e.g., \cite[Theorem 35.1]{GK1954}), one has
\begin{align*}
    \frac{x^2 \, \P(|X|>x)}{L(x)} \xrightarrow[x\to+\infty]{} 0 \, ,
\end{align*}
hence $I_3(x) = o \left (\tfrac{L(x)}{x^2} \right )$, as $x \to +\infty$. Dividing by $\tfrac{L(x)}{2x^2}$ in \eqref{eq:three-integrals} and taking the liminf (resp. limsup) when $x$ goes to $+\infty$, we obtain
\begin{align}\label{eq:limit-management}
  1-\delta(\varepsilon) \leq \underset{x \to +\infty}{\liminf} \, \frac{2 x^2}{L(x)} \, \E\left [1-\cos \left ( \frac{X}{x} \right ) \right ] \leq \underset{x \to +\infty}{\limsup} \, \frac{2 x^2}{L(x)} \, \E\left [1-\cos \left ( \frac{X}{x} \right ) \right ] \leq 1+\delta(\varepsilon) \, ,
\end{align}
for every $\varepsilon \in (0,1)$. Thus, by taking the limit in \eqref{eq:limit-management} as $\varepsilon$ goes to $0$, we deduce the result.

\subsection{Proof of Proposition \ref{prop:relative-stability-normal}}
 The Maller-Rogozin criterion for relative stability (see, e.g., \cite{Maller1978, Rogozin1976}) assures that $X^2$ is relatively stable, since we have
\begin{align*}
    \frac{x \, \P(X^2 > x)}{\E[X^2 \one_{\{X^2 <x\}}]} = \frac{(\sqrt{x})^2 \, \P\left (|X| > \sqrt{x} \right )}{L\left (\sqrt{x} \right )} \xrightarrow[x\to +\infty]{} 0 \, ,
\end{align*}
using the fact that $X$ belongs to the domain of attraction of the standard normal distribution. In the rest of the proof, we show that the choice $B_n = a_n^2$ is valid, by reproving the convergence \eqref{eq:relative-stability-x2} in that case.
Let $(a_n)_{n \geq 1}$ be as in \eqref{eq:domain-stable}. Without loss of generality, we suppose that $\forall n \in \N, \;a_n >0$. Write 
\begin{align*}
    \sum_{k=1}^n X_k^2 = \sum_{k=1}^n X_k^2 \one_{\{|X_k|\leq a_n \}} + \sum_{k=1}^n X_k^2 \one_{\{ |X_k|>a_n\}} = T_n + R_n \, .
\end{align*}
We will prove that
\begin{align}\label{eq:goal-proof-relative-stability}
    \frac{T_n}{a_n^2} \xrightarrow[n\to +\infty]{\P} 2 \, , \quad  \text{ and } \quad \frac{R_n}{a_n^2} \xrightarrow[n\to +\infty]{\P} 0 \, .
\end{align}
Thus, by Slutsky’s theorem—and since convergence in distribution to a constant is equivalent to convergence in probability—we obtain the desired convergence in probability for the sum.
First, one has 
\begin{align*}
    \frac{\E[T_n]}{a_n^2}  = \frac{n L(a_n)}{a_n^2} \xrightarrow[n \to +\infty]{} 2 \, ,
\end{align*}
by property of $(a_n)_{n\geq 1}$. To establish the first convergence in \eqref{eq:goal-proof-relative-stability}, by Slutsky's theorem, it suffices to show that 
\begin{align*}
    \frac{\operatorname{Var}(T_n)}{a_n^4} \xrightarrow[n \to +\infty]{} 0 \, .
\end{align*}
By independence of the $X_k^2$, we have the following bound
\begin{align*}
    \operatorname{Var}(T_n) & \leq n \operatorname{Var} [X^2\one_{\{|X|\leq a_n\}}] \leq n \,  \E [X^4\one_{\{|X|\leq a_n\}}]\, ,
\end{align*}
hence
\begin{align}\label{ineq:variance-bound-4th}
    \frac{\operatorname{Var} (T_n)}{a_n^4} \leq \frac{n L(a_n)}{a_n^2} \frac{\E[X^4 \one_{\{|X| \leq a_n\}}]}{a_n^2 L(a_n)} \, .
\end{align}
We have
\begin{align*}
    \E [X^4\one_{\{|X|\leq a_n\}}]  \leq 4 \left ( \int_0^{a_n} t^3 \,\P(|X|> t) \, \dd t -a_n^4\, \P(|X|>a_n) \right) \leq 4  \int_0^{a_n} t^3 \,\P(|X|> t) \, \dd t\, .
\end{align*}
Since $\underset{t \to +\infty}{\lim} \, \tfrac{t^2 \, \P(|X|>t)}{L(t)} = 0$, for $\varepsilon >0$, there exists $t_\varepsilon >0$ such that for all $t \geq t_\varepsilon$
\begin{align*}
    t^3 \, \P(|X|>t) \leq \varepsilon t L(t) \, .
\end{align*}
Since $L$ is slowly varying and locally bounded\footnote{For $x \in [-M,M]$, one has $\E[X^2\one_{\{|X|\leq x\}}] \leq M^2 \, \P(|X|\leq M)$, hence $L(x) \leq M^2$.}, by Karamata's theorem \cite[Theorem 1.5.11]{BGT1987}, one has
\begin{align*}
    \frac{\int_{t_\varepsilon}^x tL(t) \, \dd t }{x^2 L(x)} \xrightarrow[x \to +\infty]{} \frac{1}{2} \,.
\end{align*}
Furthermore, by \cite[Proposition 1.3.6]{BGT1987}, one has $\underset{x \to +\infty}{\lim} \, x^2 L(x) = +\infty$. 
In the end, we get
\begin{align}\label{eq:cutting-integral}
    \int_0^{a_n} t^3 \,\P(|X|> t) \, \dd t \leq \int_0^{t_{\varepsilon}} t^3 \,\P(|X|> t) \, \dd t + \varepsilon \int_{t_\varepsilon}^{a_n} t L(t) \, \dd t \,.
\end{align}
Then dividing by $a_n^2 L(a_n)$ in \eqref{eq:cutting-integral} and taking the limsup as $n$ goes to $+\infty$, one gets
\begin{align*}
    \underset{n}{\limsup} \, \frac{\E [X^4\one_{\{|X|\leq a_n\}}]}{a_n^2 L(a_n)} \leq 2 \varepsilon \, ,
\end{align*}
hence $\E [X^4\one_{\{|X|\leq a_n\}}] = o ( a_n^2 L(a_n))$, as $n\to +\infty$. Since by property of the sequence $(a_n)_{n\geq 1}$, letting $n$ go to $+\infty$ in \eqref{ineq:variance-bound-4th} yields
\begin{align*}
\frac{\operatorname{Var} (T_n)}{a_n^4} \xrightarrow[n\to +\infty]{} 0 \, ,
\end{align*}
as desired. Finally, for the last convergence in \eqref{eq:goal-proof-relative-stability}, one has 
\begin{align*}
    \{ R_n \neq 0 \} = \{ \underset{1\leq k \leq n}{\max } \, |X_k| > a_n\} \, ,
\end{align*}
hence
\begin{align*}
    \P(R_n \neq 0) \leq n \P(|X|>a_n) = \frac{n L(a_n)}{a_n^2} \frac{a_n^2 \P(|X|>a_n)}{L(a_n)} \xrightarrow[n\to +\infty]{} 0\,,
\end{align*}
and 
\begin{align*}
    \frac{R_n}{a_n^2} \xrightarrow[n \to +\infty]{\P} 0 \, .
\end{align*}
This concludes the proof.
\end{document}